\documentclass[11pt]{article}
\usepackage[T1]{fontenc}
\usepackage{lmodern,amsmath,amssymb,amsthm,mathtools,booktabs,longtable,array,graphicx,verbatim,xurl,fvextra}
\usepackage[margin=1in]{geometry}
\usepackage{microtype,needspace,float}
\usepackage{mathrsfs,framed}
\usepackage{etoolbox}
\makeatletter
\patchcmd{\@part}{\thepart\hspace{1em}}{\protect\numberline{\thepart}}{}{\PackageError{manuscript}{Contents part numbering failed}{}}
\makeatother
\makeatletter
\patchcmd{\l@section}{1.5em}{2.2em}{}{
  \PackageError{manuscript}{Could not widen contents section numbers}{}
}
\renewcommand{\l@subsection}{\@dottedtocline{2}{1.5em}{3.8em}}
\makeatother
\usepackage[pdfusetitle,colorlinks=true,linkcolor=black,citecolor=blue,urlcolor=blue]{hyperref}
\usepackage{bookmark}
\ExplSyntaxOn
\NewDocumentCommand{\HeadingRef}{m}{
  \tl_set:Ne \l_tmpa_tl {\getrefnumber{#1}}
  \regex_match:nVTF {\A[A-Z]} \l_tmpa_tl {Appendix}{Section}
  \nobreakspace\ref{#1}
}
\ExplSyntaxOff
\input{sections/result-refs}
\apptocmd{\thebibliography}{\addcontentsline{toc}{section}{\refname}}{}{%
  \PackageError{manuscript}{Could not index the references}{}}
\newtheorem{theorem}{Theorem}[section]
\newtheorem{proposition}[theorem]{Proposition}
\newtheorem{lemma}[theorem]{Lemma}
\newtheorem{corollary}[theorem]{Corollary}
\theoremstyle{definition}\newtheorem{definition}[theorem]{Definition}
\theoremstyle{remark}
\theoremstyle{definition}
\newtheorem{mathematicalalgorithm}{Algorithm}[section]
\newcommand{\Q}{\mathbb Q}\newcommand{\R}{\mathbb R}\newcommand{\Z}{\mathbb Z}\newcommand{\F}{\mathbb F}
\newcommand{\tr}{\operatorname{tr}}\newcommand{\diag}{\operatorname{diag}}
\newcommand{\covol}{\operatorname{covol}}\newcommand{\conv}{\operatorname{conv}}
\newcommand{\Sym}{\operatorname{Sym}}\newcommand{\Aut}{\operatorname{Aut}}
\newcommand{\rank}{\operatorname{rank}}
\DeclarePairedDelimiter{\abs}{\lvert}{\rvert}
\author{Avi Mehra\\University of California, Berkeley}
\title{Extremal Geometry of {Narain} Lattices}
\date{}
\newcommand{\SpectraGraphRecognition}{Theorem~4.1}

\begin{document}
\maketitle
\begin{abstract}
We bound the scalar gap among current-algebra primaries of a charge-$c$ Narain theory by
$2\Delta_{\mathrm{sc}}\le(\gamma'_c)^2$, where $\gamma'_c$ is the
rank-$c$ Berg\'e--Martinet constant. At charges five through eight the
optimal scalar gaps are $1,4/3,3/2,2$, attained uniquely up to compatible
isometry by the diagonal $D_5,E_6,E_7,E_8$ gluings, respectively.
At charge five the spectral and scalar gaps coincide on every Narain lattice.

We prove $\gamma'_9\le46/25$. By counting short vectors in a lattice and its
dual we obtain Fourier upper bounds for $\gamma'_n$ in ranks $13$--$23$ and
$25$--$48$. At charges eight and ten
our direct lattice parity bounds improve the converted packing estimates and lie strictly below the optimized radial
spinless bootstrap bound with strict vacuum sign.

At each fixed charge $c\ge2$, all local maxima of the spectral gap can
be enumerated up to compatible isometry by a terminating algorithm.
We classify the maxima with integral underlying Euclidean lattice in
charges two through twelve. Charge five is the first at which changing the split
form on a fixed Euclidean lattice can destroy local maximality.

For a random Narain lattice at high charge, the short antipodal pairs,
ordered by the volume of the ball reaching each pair, have a Poisson law
of intensity $1/2$ on $[0,c/50]$ up to exponentially small error in total
variation.

\end{abstract}
\section*{Introduction}
\addcontentsline{toc}{section}{Introduction}

A Narain lattice of charge $c$ is a full-rank lattice in
$\R^c\oplus\R^c$ that is even and unimodular for the split form
$Q((x,y),(x',y'))=x\cdot x'-y\cdot y'$. The energy of a lattice vector
is half its squared Euclidean length. Minimizing over all nonzero
vectors gives the spectral gap $\Delta_1$. Restricting to nonzero vectors with $Q(v,v)=0$
gives the scalar gap $\Delta_{\mathrm{sc}}$. We write $M(c)$ and $S(c)$
for the suprema of these gaps over all Narain lattices of charge $c$.
For $c$ compact free bosons, these energies are the scaling dimensions
of primaries for the abelian left and right current algebras
(\HeadingRef{sec:energy-spin-convention}), which also explains how including
oscillator descendants changes the two gaps.

\paragraph{Isotropic exchange and equality.}
Twice the scalar gap is Bavard's isotropic Hermite invariant
\cite{Bavard2007}. To bound it, choose a rank-$c$ isotropic
sublattice $I$ of least covolume. Write $I^*$ for its Euclidean dual in its span and $\lambda_1$ for shortest nonzero length.
For a primitive $w\in I^*$, retain $I\cap w^\perp$ and adjoin a null
lattice lift of $w$. This gives another rank-$c$ isotropic sublattice
with the same base. Its layer spacing is $\|w\|$ in place of
$1/\|w\|$, so minimality of the covolume forces $\|w\|\ge1$.
Since every vector of $I$ is null,
\[
 2\Delta_{\mathrm{sc}}\le\lambda_1(I)^2
 \le\lambda_1(I)^2\lambda_1(I^*)^2\le(\gamma'_c)^2,
\]
where $\gamma'_c$ is the largest dual minimum product
$\lambda_1(A)\lambda_1(A^*)$ in rank $c$ (\ResultRef{thm:berge-martinet-narain}).
At equality $I$ attains this product and its dual minimum is one.
Exchange along a shortest dual vector therefore preserves least covolume.

At charge five, Poor and Yuen's $\gamma'_5=\sqrt2$ gives
$\Delta_{\mathrm{sc}}\le1$ \cite{PoorYuen2006}. Evenness makes the spin $s(v)=Q(v,v)/2$ integral,
and the energy is at least $|s(v)|$, so the spectral and scalar gaps coincide
on every charge-five lattice. The diagonal $D_5$ gluing was already known
to attain one \cite[Table~1]{AJCHT}. Combining unit exchanges with the Euclidean equality classification
identifies it as the unique optimizer up to independent orthogonal changes
of left and right coordinates
(\ResultPair{thm:c5-global-gap}{thm:c5-unique-optimizer}).
The same argument with the Euclidean equality cases in ranks six through eight identifies the diagonal $E_6,E_7,E_8$
gluings as the unique scalar optimizers, with scalar gaps $4/3,3/2,2$.
All three have spectral gap one (\ResultRef{prop:scalar-gap-six-seven}).
Table~\ref{tab:low-charge-gap-optima} gives values or bounds for $M(c)$ and $S(c)$ through
charge twenty-four. A relevant scalar primary ($\Delta<2$) exists in every
theory through charge seven and again at charge nine. At charge eight
the unique exception is the diagonal $E_8$ theory.
The spinless bootstrap pools all spins. For a crossing equation restricted
to scalar primaries, see \cite{BenjaminChang2022}.

\paragraph{Fourier bounds for the dual minimum product.}
Martinet's $\gamma'_9<2$ already implies $S(9)<2=S(8)$, the first decrease
in the optimal scalar gap \cite[after Problem~4.4]{MartinetProblems}.
Using the rank-nine perfect-form census, we obtain $\gamma'_9\le46/25$, answering the upper-bound question
in Problem~4.5 (\ResultRef{prop:dual-gap-nine}).
In even rank $n=2c$, bounds on $\gamma'_n$ also give spectral bounds:
the full lattice is isometric to its dual, so $2M(c)\le\gamma'_{2c}$.

Zubrilina's packing certificates \cite{Zubrilina2026}, together with
the dual measures of Cohn and Triantafillou \cite{CohnTriantafillou},
already give parity bounds strictly below the spinless threshold $R_n$ in
ranks $12$, $16$, and $20$. Here $R_n$ uses radial Fourier tests strictly
negative at the origin (\ResultRef{cor:dual-packing-lp}). Our direct parity
bounds improve the converted packing bounds in ranks $16$ and $20$.
A weighted count couples different lengths within a parity class in rank
$16$ (\ResultRef{thm:c7-spinning-bound}). Joint shell counts improve both
bounds further, using an additional packing constraint in rank $16$ and
parity alone in rank $20$ (\ResultRef{cor:refined-dual-bounds}).

Integral spin gives a separate comparison. Applying the spinning criterion
of Afkhami-Jeddi et al.\ \cite[\S2.2]{AJCHT} gives spectral bounds below
the spinless threshold $R_{2c}/2$ at charges $6,8,10,12$ (\ResultRef{prop:c6-spinning-bound}).
Combining parity with integral spin recovers every spinning certificate and
every radial parity certificate at the same cutoff in every charge
(\ResultRef{prop:parity-integral-spin}). Whether the combined criterion
ever improves on the unrestricted spinning threshold remains open.

\paragraph{Local maxima.}\phantomsection\label{sec:earlier-work}
Fix the split form and write each shortest vector as $v=(x,y)$ in the
left and right momentum spaces. The lattice is a local maximum exactly
when the matrices $xy^T$ span $\operatorname{Mat}_c(\R)$
and admit a linear relation with all coefficients positive
(\ResultRef{thm:criterion}). This is the real orthogonal case of
the geometric Voronoi criterion of Akrout and Bavard \cite{Akrout2002,Bavard}.
The Narain criterion implies that every local maximum with $c\ge2$ has an orthogonally indecomposable
Euclidean lattice (\ResultRef{thm:indecomp}). The reduction bounds
in \HeadingRef{sec:finite-maxima} give a terminating exact enumeration
of the local-maximum classes in each such signature.

For the even split type in signature $(2,2)$, Bavard proved that the
Hermite maximum is $4/3$ and unique up to isometry
\cite[Proposition~4.24]{BavardIsodual}, giving $M(2)=2/3$.
Mehra, Weinfeld, and Badiu proved strict local maximality
of the diagonal $A_2$ gluing \cite{Original2020}, and Chu and Jung proved
uniqueness up to
$O(2)\times O(2)$ \cite[Theorems~1 and~6]{ChuJung}.
At charge three, Chu and Jung identified the local maxima with rank-four
$2$-extreme lattices, exhibited the exterior squares of $A_4$ and $D_4$,
and proved global optimality of the latter \cite{ChuJung}. The rank-four
classification \cite[Theorem~1.1]{RankFourMinimumPlanes}, building on Coulangeon \cite{Coulangeon}, gives exactly these
two local maxima, of gaps $3/(2\sqrt5)$ and $3/4$ (\ResultRef{thm:rankfour}).
They also exhaust the locally maximal shapes among Euclidean lattices admitting a Narain structure
(\ResultPair{cor:forget-split-form}{thm:low-rank-signed-fibers}).

\Needspace{10\baselineskip}
\paragraph{Dependence on the split form.}
On a fixed Euclidean lattice the spectral gap is fixed, but the split form
determines which deformations are allowed. A Euclidean shape locally maximizes the gap among Narain shapes exactly
when every compatible split form on it gives a local maximum
(\ResultRef{cor:forget-split-form}). Charge five is the first at which the
choice can change the answer (\ResultRef{thm:first-mixed-stability}).
On the diagonal $\mathrm{SU}(6)_1$ lattice, both structures have gap $5/6$ and give spin zero
to all $36$ shortest pairs, yet only one is locally maximal
(\ResultRef{stgen:thm:main}).
For integral underlying Euclidean lattices we classify the local maxima
in charges two through twelve and, in every charge $c\ge2$, those of
squared minimum at most two
(\ResultRef{thm:integral}). For every $c\ge4$ we classify, up to vertex relabeling, the binary graph
presentations giving local maxima in the full Narain moduli space (\ResultRef{thm:graphs}).

\paragraph{Comparison with Euclidean packing.}
The golden lattice is the Narain shape closest to the Leech lattice,
at squared-length distortion $\varphi$. It also uniquely maximizes the
spectral gap, with value $4/\sqrt5$, among Narain shapes at distortion below $\sqrt{2+\sqrt3}$
(\ResultRef{thm:c12-golden-neighborhood}).
Gluings of Leech lattice sections give lower
bounds for both gaps, and every compatible structure on Nebe's $P_{48n}$ gives a strict
local maximum of gap three at charge twenty-four (\ResultRef{prop:rank48-narain}).
For the invariant probability measure in high charge, the volumes of
centered balls reaching the short antipodal pairs admit a Poisson
approximation on $[0,c/50]$ (\ResultRef{cor:arithmetic-packing-poisson}).
A separate estimate gives exponentially small relative error in the
empty-ball probability up to volume $c/16$, yielding packing density
at least $(c/16)2^{-2c}$ for sufficiently large $c$ (\ResultRef{thm:arithmetic-packing}).
Among lattices admitting a faithful Euclidean isometric action of the
alternating group in even rank $n$, the ratio of the optimal Euclidean
and Narain packing densities is asymptotic to $\sqrt n/2$
(\ResultRef{thm:alternating-packing}).

\paragraph{Related papers.}
This is the second paper in a series on extremal and spectral problems for lattices.
The first paper classifies the rank-four lattices that locally maximize
the normalized least area of a rank-two sublattice \cite{RankFourMinimumPlanes}.
The third paper \cite{NarainSpectraStructures} studies prescribed spin, spectral
recovery, and further constructions of compatible structures.

\clearpage
\makeatletter
\begingroup
\defcounter{tocdepth}{1}
\renewcommand*\l@section{\addvspace{.42\baselineskip}\@dottedtocline{1}{0pt}{2.2em}}
\renewcommand*\@dotsep{6}
\patchcmd{\l@part}{2.25em}{1.4em}{}{\PackageError{manuscript}{Contents part spacing failed}{}}
\patchcmd{\l@part}{3em}{2.2em}{}{\PackageError{manuscript}{Contents part alignment failed}{}}
\tableofcontents
\endgroup
\makeatother
\clearpage

\part{Local maxima of the spectral gap}\label{part:foundations}
\section{Narain lattices and compatible forms}
Fix a positive integer $c$. Let $V=\R^c\oplus\R^c$ be the sum of the
left and right momentum spaces, with $v=(x,y)$ and $w=(x',y')$.
The Euclidean and
split forms are
\[
 E(v,w)=x\cdot x'+y\cdot y',\qquad Q(v,w)=x\cdot x'-y\cdot y'.
\]
We also write $E(v,w)=\langle v,w\rangle$. In the standard bases of the left
and right momentum spaces, $Q$ has matrix $J_c=\diag(I_c,-I_c)$ \cite[Appendix~B]{AJCHT}.
A vector $v$ is null if $Q(v,v)=0$. A sublattice $I$ is totally
isotropic if $Q(u,v)=0$ for all $u,v\in I$.

\begin{definition}
A \emph{Narain lattice} is a full-rank lattice $\Lambda\subset\R^c\oplus\R^c$ which is integral, even, and unimodular for $Q$. Thus $Q(v,w)\in\Z$ and $Q(v,v)\in2\Z$ for $v,w\in\Lambda$, and its dual for $Q$ is itself:
\[
 \{u\in\R^c\oplus\R^c:Q(u,v)\in\Z\text{ for every }v\in\Lambda\}
 =\Lambda.
\]
\end{definition}
The Euclidean covolume is one: for a lattice
basis matrix $B$, the matrix of the split form $K=B^TJ_cB$ is unimodular,
so $\abs{\det B}^2=\abs{\det K}=1$.

\subsection{Energy, spin, and the gap convention}\label{sec:energy-spin-convention}
For $v=(x,y)\in\Lambda$, define its energy and spin by
\[
 \Delta(v)=\tfrac12(\abs{x}^2+\abs{y}^2),\qquad
 s(v)=\tfrac12(\abs{x}^2-\abs{y}^2).
\]
Thus $\abs{s(v)}\le\Delta(v)$, and $s(v)=Q(v,v)/2$ is integral since $Q$ is even.
The \emph{spectral gap} and the \emph{scalar gap} are respectively
\[
 \Delta_1(\Lambda)=\min_{0\ne v\in\Lambda}\Delta(v),\qquad
 \Delta_{\mathrm{sc}}(\Lambda)=\min_{\substack{0\ne v\in\Lambda\\s(v)=0}}\Delta(v).
\]
Since every vector of nonzero spin has energy at least one, the gaps agree
whenever $\Delta_{\mathrm{sc}}\le1$.

In the associated conformal field theory, $v=(x,y)$ labels a primary
for the $U(1)^c\times U(1)^c$ current algebra, with left and right
weights $h=\abs{x}^2/2$ and $\bar h=\abs{y}^2/2$. Thus its scaling dimension
and spin are $h+\bar h=\Delta(v)$ and $h-\bar h=s(v)$.
The vector $v=0$ labels the vacuum, so $\Delta_1$ is the least dimension
of a nonvacuum primary for this algebra
\cite[\S2.3, equation~(2.23) and footnote~4]{AJCHT}.

This convention also applies at points of enhanced symmetry.
Including oscillator descendants gives least nonvacuum dimension
$\min(\Delta_1,1)$, since oscillator levels are integral and level-one
currents occur in the vacuum sector.
The least nonvacuum spin-zero dimension including descendants is
$\min(\Delta_{\mathrm{sc}},2)$. A left and a right vacuum current give dimension two.
To cancel a primary spin $s\ne0$ costs at least $|s|$ oscillator levels,
so the resulting scalar has dimension at least $\Delta(v)+|s|\ge2$.

\Needspace{10\baselineskip}
\subsection{Lattice bases and compatible structures}\label{sec:lattice-bases}
To study deformations we fix the integral split form and vary the Euclidean
metric. In Part~\ref{part:compatible-structures} we fix the Euclidean lattice
and vary its compatible split form.

For a lattice basis matrix $B$, write $v=Bz$ with $z\in\Z^{2c}$.
The Euclidean and split Gram matrices are
\[
 H=B^TB,\qquad K=B^TJ_cB.
\]
The energy and spin of $v$ are $z^THz/2$ and $z^TKz/2$, respectively.
The two forms satisfy the compatibility identity $HK^{-1}H=K$.
Two pairs describe compatibly isometric lattices exactly when they
differ by an integral change of basis, which sends $(H,K)$ to
$(U^THU,U^TKU)$ for $U\in\mathrm{GL}_{2c}(\Z)$.

By the classification of even indefinite unimodular lattices
\cite[Corollary~2.4.3]{PetersSterk}, the split lattice of signature $(c,c)$ is an orthogonal sum
of $c$ integral hyperbolic planes. In their basis $e_1,\ldots,e_c,f_1,\ldots,f_c$,
the Gram matrix and lattice coordinates are
\[
 K=\begin{pmatrix}0&I_c\\I_c&0\end{pmatrix},
 \qquad z=(m,n)\in\Z^c\oplus\Z^c.
\]
Thus the spin is $m\cdot n$. We may fix this integral matrix $K$ and vary
the positive definite symmetric metric $H$ subject to $HKH=K$.
Every positive definite symmetric solution occurs: $S=H^{1/2}$ satisfies
$KSK=S^{-1}$, so $B=OS$ realizes $(H,K)$ for any orthogonal $O$ with
$O^TJ_cO=K$. The integral changes of basis preserving $K$ are the
$U\in\mathrm{GL}_{2c}(\Z)$ with $U^TKU=K$.

In physical coordinates, $O(c,c)$ preserves $J_c$. Its orthogonal
subgroup $O(c)\times O(c)$ acts separately on the two eigenspaces
and preserves lengths.

On a fixed Euclidean lattice $(L,E)$ of rank $2c$, a \emph{compatible
Narain structure} is an $E$-orthogonal involution $J$ such that
$Q(v,w)=E(v,Jw)$ is even, integral, and unimodular on $L$ and has
signature $(c,c)$. In the lattice basis above, $J$ has matrix $H^{-1}K$.
Its $+1$ and $-1$ eigenspaces are the left and right momentum spaces.
Since $Q(u,v)=E(Ju,v)$, unimodularity gives $JL=L^*$, where $L^*$ is
the Euclidean dual. In particular, $J$ preserves $L$ precisely when
$L=L^*$.

Two such involutions define equivalent structures exactly when they are
conjugate by a Euclidean isometry of $L$. Interchanging the two momentum
spaces replaces $J$ by $-J$ and reverses spin. Unless stated otherwise,
we identify these two structures only when they are conjugate.

\section{Local optimality and reconstruction from shortest vectors}\label{sec:narain-deformations}
\subsection{The local optimality criterion}
In a continuously varying lattice basis $B(t)$ the integral matrix
$B(t)^TJ_cB(t)$ is constant, so the local deformations lie in $O(c,c)$.
Modulo $O(c)\times O(c)$ they are
\[
 \Lambda_A=e^{P(A)}\Lambda,\qquad
 P(A)=\begin{pmatrix}0&A\\A^T&0\end{pmatrix},\qquad
 \Delta_1(A)=\tfrac12\lambda_1(\Lambda_A)^2,
\]
with $A\in\operatorname{Mat}_c(\R)$ near zero and $\lambda_1$ the
shortest length. Indeed, the positive factor $S$ in the polar decomposition
satisfies $J_cSJ_c=S^{-1}$, so $\log S$ is symmetric and off-diagonal.
Conversely every $e^{P(A)}$ preserves $J_c$.

Let $\mathcal M$ contain one vector $v=(x,y)$ from each shortest pair
$\{v,-v\}$. Put $T_v=xy^T$, so $T_{-v}=T_v$.

\phantomsection\label{def:narain-relative-perfection-eutaxy}
A Narain lattice is \emph{relatively perfect} if the matrices $T_v$ span
$\operatorname{Mat}_c(\R)$ and \emph{relatively eutactic} if there are
weights $a_v>0$ for all $v\in\mathcal M$ such that $\sum_v a_vT_v=0$.
In these coordinates Bavard's geometric Voronoi criterion for orthogonal
lattices, attributed there to Akrout \cite{Akrout2002}, takes the following
form \cite[\S\S1.1--1.2 and Examples~2.11]{Bavard}.

\begin{theorem}[Relative Voronoi criterion]\label{thm:criterion}
A Narain lattice is a local maximum of $\Delta_1$ if and only if it is relatively perfect and relatively eutactic.
Equivalently, zero lies in the interior of
\[
 \conv\{T_v:v\in\mathcal M\}
\]
in the whole vector space $\operatorname{Mat}_c(\R)$. At every such maximum
the shortest vectors span $\R^{2c}$, and the maximum is strict and isolated
among local maxima modulo $O(c)\times O(c)$. Every sufficiently small deformation
lowers the gap by at least $\alpha\|A\|_F$ for some fixed $\alpha>0$.
\end{theorem}
\phantomsection\label{obs:strictness-2020}Strictness was observed in
\cite{Original2020}.

\begin{proof}
The first variation of the energy of $v=(x,y)$ is
\[
 \left.\frac{d}{dt}\right|_{t=0}\tfrac12\|e^{tP(A)}v\|^2
 =2x^TAy=2\langle T_v,A\rangle_F.
\]
Bavard's criterion gives the interior condition, and
\cite[Corollary~1.7]{Bavard} gives isolation. A positive balance is equivalent to zero lying in the relative interior
of the hull. When the hull contains zero, its affine span is the linear
span of the tensors. Thus relative perfection makes this interior
full-dimensional.

If the hull contains the Frobenius ball of radius $r$ about zero, then
$\min_v\langle T_v,A\rangle_F\le-r\|A\|_F$. Expanding the energies of
the finitely many shortest pairs gives
$\Delta_1(A)\le\Delta_1(0)-2r\|A\|_F+O(\|A\|_F^2)$.

The balance makes $\sum_v a_v vv^T$ block diagonal. Both blocks are
positive definite since the tensors span all matrices and hence their
components span each momentum space. Thus the shortest vectors span
$\R^{2c}$ \cite[Thm.~7.6]{BergeMartinet1995}.
\end{proof}

\begin{corollary}[Local maxima among admissible Euclidean shapes]
\label{cor:forget-split-form}
Among covolume-one Euclidean shapes admitting a Narain structure,
a shape locally maximizes the gap if and only if every compatible
realization does. Each such maximum is strict and isolated among local maxima.
\end{corollary}
\begin{proof}
Forgetting the split form is continuous and preserves the gap, so a local
maximum among shapes is locally maximal for every compatible split form.
Conversely, suppose every realization of $H$ is locally maximal.
Represent shapes approaching $[H]$ by Gram matrices $H_j\to H$ and choose
compatible split forms $K_j$. Their integer entries satisfy
$\abs{(K_j)_{ab}}\le\sqrt{(H_j)_{aa}(H_j)_{bb}}$, so a subsequence has
$K_j=K$. Passing to the limit in $KH_j^{-1}K=H_j$ gives $KH^{-1}K=H$.
For this fixed $K$, \ResultRef{thm:criterion} makes $H$ a strict,
isolated local maximum. This rules out both a sequence of other shapes
with gap at least that of $H$ and a sequence of other local maxima,
by the forward implication.
\end{proof}

\begin{corollary}[Fewest shortest pairs at a local maximum]
\label{cor:fewest-shortest-pairs}
Let $N(c)$ be the least number of pairs $\{v,-v\}$ of shortest
vectors among locally maximal Narain lattices of signature $(c,c)$.
Then $N(c)\ge c^2+1$.
\end{corollary}
\begin{proof}
The matrices $T_v$ span a space of dimension $c^2$ and satisfy a
positive linear dependence by \ResultRef{thm:criterion}.
\end{proof}

\subsection{Reconstruction and tests from shortest vectors}
\begin{proposition}[Reconstruction from shortest vectors]
\label{prop:sparse-shortest-reconstruction}
Fix a real symmetric form $Q$ of signature $(p,q)$, with $p,q\ge1$, and a compatible Euclidean
inner product $H$. Take a finite spanning family of antipodal pairs
$\{v,-v\}$ of equal $H$-length. Write $v=(x_v,y_v)$ in the two eigenspaces
of $H^{-1}Q$. If $\sum_v a_v x_vy_v^T=0$ for some $a_v>0$ on every pair,
one can choose a subset $U$ of at most $pq+1$ pairs that recovers $H$ as the unique minimizer of
\[
 \min_{M=M^T,\ M\pm Q\succeq0}\ \max_{v\in U}v^TMv.
\]
Every reconstructing set contains at least $p+q$ pairs. At a Narain local
maximum ($p=q=c$), one may take shortest pairs, and the optimal value
is twice the gap. In this case, $2c$ pairs suffice if $J$ preserves the shortest
shell, in particular for integral unimodular Euclidean lattices.
\end{proposition}
\begin{proof}
In an $H$-orthonormal eigenbasis of $H^{-1}Q$, write
$Q=\operatorname{diag}(I_p,-I_q)$ and
$M-I=\left(\begin{smallmatrix}A&B\\ B^T&D\end{smallmatrix}\right)$.
The diagonal blocks of $M-Q$ and $M+Q$ give $A,D\succeq0$.
A positive semidefinite matrix annihilates every vector on which its
quadratic form vanishes. Applying this to $M-Q$ on $(\ker A,0)$
and $M+Q$ on $(0,\ker D)$ gives $B^T\ker A=B\ker D=0$.

To force $M=I$, impose $v^T(M-I)v\le0$ on the following pairs.
Let $X\subseteq\ker A$ and $Y\subseteq\ker D$ be the spans of the
components selected so far, initially zero. Project the tensor balance
to $X^\perp\otimes Y^\perp$ and drop the pairs in $X\oplus Y$.
The discarded tensors project to zero. If either span is proper,
at least one pair remains because the original vectors span the space.
Choose a minimal subset with a positive projected balance,
with weights $w_v>0$. Since $B^TX=BY=0$, these weights cancel the
mixed terms, giving
\[
 0\ge\sum_v w_v\,v^T(M-I)v
   =\sum_v w_v(x^TAx+y^TDy)\ge0 .
\]
Thus $Ax=Dy=0$ for each new pair. At least one span grows, and when
both are full we have $A=D=B=0$.

If the gains are $a,b\ge1$, then Carathéodory's theorem bounds the
minimal subset by $ab+1$, the projected tensors lying in a space of
dimension at most $ab$. The ratio $(ab+1)/(a+b)$ is nondecreasing in
each variable for $a,b\ge1$, so it is at most $(pq+1)/(p+q)$. A zero
projected tensor is selected alone and gains one dimension, also within
this bound. The total gain is $p+q$, giving at most $pq+1$ pairs.

If the selected vectors have a common nonzero normal $z$, then
$I+zz^T$ is feasible with the same lengths as $I$. Hence every
reconstructing set spans and has at least $p+q$ pairs.

At a local maximum, \ResultRef{thm:criterion} supplies the spanning
and balance hypotheses. If $J$ preserves the shortest shell, choose $c$
shortest pairs that extend both component spans at each step. For
nonzero normals $u,w$ to the two current spans, some shortest tensor
satisfies $u^T T_v w\ne0$ because the tensors span all matrices.
Adjoin the $J$-partners. Adding the inequalities for $v$ and $Jv$
gives $x^TAx+y^TDy\le0$, so the two component bases force $A=D=B=0$.
For integral unimodular $L$, $JL=L^*=L$ ensures shell invariance.
\end{proof}

\begin{proposition}[Reconstruction from the split Gram matrix]\label{prop:signed-shell-gram}
Let $x_i=(u_i,v_i)$ and suppose $\sum_i b_i u_i v_i^T=0$ with all
$b_i>0$. Put $Y_{ij}=Q(x_i,x_j)$. Among symmetric matrices
$G\succeq\pm Y$, the Euclidean Gram matrix uniquely minimizes
$\sum_i b_i G_{ii}$. If the $x_i$ have common squared length $\mu$,
it also uniquely minimizes $\max_i G_{ii}$, with minimum $\mu$.
This applies to the shortest pairs at a Narain local maximum by
\ResultRef{thm:criterion}.
\end{proposition}
\begin{proof}
Normalize $\sum_i b_i=1$, put $D=\operatorname{diag}(\sqrt{b_i})$, and
let $U,V$ have columns $\sqrt{b_i}u_i,\sqrt{b_i}v_i$. The balance
$UV^T=0$ gives $U^TU$ and $V^TV$ orthogonal ranges. Their difference
is $C=DYD$, so their sum is $\abs{C}$, the weighted Euclidean Gram matrix.

Writing $B=DGD$ reduces the problem to minimizing $\tr B$ subject to
$B\succeq\pm C$. For every unit eigenvector $Ce=\lambda e$ we have
$e^TBe\ge|\lambda|$. Summing over an orthonormal eigenbasis gives
$\tr B\ge\tr\abs{C}$, attained at $B=\abs{C}$. At equality the positive
semidefinite matrix $B-C$ or $B+C$, according to the sign of $\lambda$,
annihilates $e$ (either works at zero). Thus $Be=|\lambda|e$ on the
whole basis, proving uniqueness.

For equal lengths the Euclidean Gram matrix has every diagonal entry
$\mu$. Any feasible matrix with maximum diagonal at most $\mu$ also
has weighted mean at most $\mu$, so uniqueness for the mean gives the claim.
\end{proof}

\paragraph{Comparison with classical Voronoi theory.}
For a shortest vector $v$ of length $r$, put $R_v=vv^T/r^2$.
By Voronoi's criterion, a Euclidean lattice locally maximizes packing
density at fixed covolume if and only if the $R_v$ span $\Sym_n$
(perfection) and $I_n=\sum_v a_vR_v$ with all $a_v>0$
(eutaxy) \cite[Definition~2.1 and Theorem~2.2]{DutourSchurmannVallentin}.
Since $\tr R_v=1$, the weights sum to $n$. These conditions say that
$I_n/n$ is interior to $\conv\{R_v\}$ in the trace-one hyperplane,
by the convex-hull argument in the proof of \ResultRef{thm:criterion}.

The distinction between the two criteria comes from the allowed
deformations. Along $e^{tH}$ the squared-length derivative is
$2\langle vv^T,H\rangle$. At fixed covolume, $H$ is symmetric and
traceless, so only $R_v-I_n/n$ enters the test. For $H=P(A)$ the
derivative is $4\langle xy^T,A\rangle$, giving the Narain tensor $T_v$.

At $c=3$, let $\Pi_P$ be the orthogonal projector onto a minimum plane
of the corresponding rank-four lattice. Relative perfection means that
the centered projectors $\Pi_P-\tfrac12 I_4$ span the traceless symmetric
matrices. Relative eutaxy means that they admit a linear relation with
all coefficients positive \cite[Corollary~1.3]{RankFourMinimumPlanes}.

\paragraph{A finite test for a specified lattice.}\label{par:finite-lattice-test}
Both balance tests are linear feasibility problems. Put $M_v=R_v-I_n/n$
or $M_v=T_v$, respectively. By rescaling the weights, a strictly positive
balance exists exactly when $\sum_v a_vM_v=0$ has a solution with
$a_v\ge1$ for every $v$. Algorithm~\ref{alg:exact-maxima-enumeration}
uses the Narain test.

\begin{center}
\begin{tabular}{@{}lll@{}}
\toprule
 & Euclidean lattice & Narain realization\\
\midrule
Matrices tested & $R_v=vv^T/r^2$ & $T_v=xy^T$\\
Required rank & $n(n+1)/2$ & $c^2$\\
Positive balance & $\sum b_vR_v=I_n/n$ & $\sum a_vT_v=0$\\
Deformation dimension & $n(n+1)/2-1$ & $c^2$\\
\bottomrule
\end{tabular}
\end{center}
The scalar direction accounts for the extra dimension in the Euclidean
rank test. Since every Narain deformation preserves Euclidean covolume,
every compatible realization of a Euclidean local maximum is locally
maximal for the Narain gap.

In an integral basis $L=B\Z^n$ with $G=B^TB$, write $v=Bz$.
Conjugating the Euclidean balance by $B^{-1}$ and $B^{-T}$ gives
\[
 \sum_z b_z zz^T=\frac{r^2}{n}G^{-1}.
\]
The rank test likewise uses $zz^T$, so both tests are rational when $G$ is rational.

\begin{proposition}[An integer test for Euclidean extremality]\label{cor:signed-shell-extreme}
Let $\Lambda$ be a Narain lattice of rank $n=2c$ with shortest vectors
$\pm x_1,\ldots,\pm x_m$, and set $K_{ij}=Q(x_i,x_j)^2$.
Then $\Lambda$ locally maximizes packing density among all covolume-one
Euclidean lattices of rank $n$ if and only if $K$ has rank $n(n+1)/2$
and $Ka=\mathbf 1$ has a strictly positive solution.
\end{proposition}
\begin{proof}
Put $A_i=x_ix_i^T$ in Euclidean orthonormal coordinates. Then
$K_{ij}=\tr(A_iJA_jJ)$, so $K$ is the Gram matrix of the $A_i$
for the nondegenerate pairing $(A,B)\mapsto\tr(AJBJ)$ on $\Sym_n$.
It has rank $\dim\Sym_n$ exactly when the $A_i$ span, which is perfection.

Now assume they span and write $\mu=\|x_i\|^2$. Each $A_i$ pairs
to one with $I/\mu$. Thus $Ka=\mathbf1$ says that $\sum_j a_jA_j$
and $I/\mu$ have the same pairings with a spanning family, so they
are equal. A strictly positive solution is precisely eutaxy.
The claim follows from Voronoi's criterion
\cite[Definition~2.1 and Theorem~2.2]{DutourSchurmannVallentin}.
\end{proof}

On the square lattice $\Z^2$, the charge-one involution exchanges the two
shortest representatives $e_1,e_2$. Thus $K=\left(\begin{smallmatrix}0&1\\1&0\end{smallmatrix}\right)$
in \ResultRef{cor:signed-shell-extreme}. Its row sums are one, but its
rank is two, one short of the required three. Thus the square lattice
fails the Euclidean test, although it attains the largest Narain gap
at charge one (\ResultRef{thm:c1-elementary}).

\section{Shortest-shell constraints and indecomposability}\label{sec:indecomp}
Write $L=L_1\perp\cdots\perp L_r$ for a lattice direct sum whose nonzero
factors have mutually orthogonal real spans. In such a decomposition
every shortest vector lies in one factor, since a vector with two nonzero
components is longer than either component. If $r>1$, the matrices
$vv^T$ of the shortest vectors are all block diagonal, so Euclidean
perfection fails.
To show that an orthogonal splitting also rules out relative perfection for $c\ge2$,
we use the shortest vectors of both $L$ and $L^*$.

\begin{proposition}[Quadratic forms vanishing on the two shortest shells]
\label{prop:common-quadratic-defect}
If $(L,J)$ is relatively perfect, then $J$ commutes with every
symmetric operator whose quadratic form vanishes on the shortest vectors
of both $L$ and $L^*$.
\end{proposition}
\begin{proof}
Let $H$ be such an operator. Since $J$ takes the shortest vectors of $L$
to those of $L^*$, the quadratic form of $H-JHJ$ vanishes on the shortest
vectors of $L$. In orthonormal bases of the two eigenspaces of $J$,
this difference has only off-diagonal blocks. Its quadratic form is thus
$2x^TAy$ for some matrix $A$. By relative perfection, the matrices
$xy^T$ from shortest vectors span $\operatorname{Mat}_c(\R)$, so $A=0$.
Hence $H=JHJ$.
\end{proof}

If the squared minimum is less than two, the quadratic form of every
compatible involution $K$ vanishes on both shortest shells: on a shortest
vector $v$ of $L$, the even integer $v^TKv$ has absolute value less than
two, and $K$ carries this shell to the dual shell while preserving the form.
Thus if $(L,J)$ is relatively perfect, $J$ commutes with every such $K$.

\begin{theorem}[Separation and orthogonal indecomposability]\label{thm:indecomp}\label{stgen:lem:separated}
If $(L,J)$ is relatively perfect and $c\ge2$, then $L$ is orthogonally
indecomposable. More generally, for any orthogonal decomposition of the
ambient space into two or more nonzero summands, some shortest vector of
$L$ or $L^*$ has nonzero components in at least two of them. If $J$ permutes the summands,
one can take the vector in $L$.
\end{theorem}
\begin{proof}
Suppose both shortest shells lie in the union of the summands. Choose a
summand $W$ of least dimension and put $U=W^\perp$, so $\dim U\ge c\ge2$.
Fix a unit vector $w\in W$. For each unit $u\in U$, the quadratic form of
$H_u=uw^T+wu^T$ vanishes on $U\cup W$. By
\ResultRef{prop:common-quadratic-defect}, $J$ commutes with $H_u$
and hence preserves its image $\operatorname{span}(u,w)$.
These planes intersect in $\R w$, so $Jw=\varepsilon w$ for some
$\varepsilon\in\{1,-1\}$. Then $Ju=JH_uw=H_uJw=\varepsilon u$ for
every unit $u\in U$. This puts $U\oplus\R w$ in one eigenspace of $J$,
whose dimension is only $c$.

If $J$ permutes the summands, it preserves their union and exchanges
the two shortest shells, so $L$ itself has a shortest vector outside
the union. Finally, an orthogonal lattice splitting would split $L^*$
along the same spaces, putting every shortest vector of either lattice
in one summand.
\end{proof}
The restriction $c\ge2$ is necessary: for $c=1$, the Euclidean lattice $\Z^2$ with the compatible involution exchanging the two coordinate axes attains the maximal gap (\ResultRef{thm:c1-elementary}).

\begin{proposition}[The gap and the number of shortest pairs]\label{lem:finite-cusp}
At a Narain local maximum with $m$ pairs of opposite shortest vectors,
\[
  2\Delta_1=\mu\ge\sqrt{\frac{2d}{d+1}},\qquad
  d=\lceil m/c\rceil-1\ge c .
\]
The inequality is strict for $c\ge2$. At $c=1$, the square lattice attains equality.
\end{proposition}
\begin{proof}
By \ResultRef{cor:fewest-shortest-pairs}, $m\ge c^2+1$, so $d\ge c$.
Choose a real basis of $2c$ shortest vectors $w_i$ by
\ResultRef{thm:criterion}. Form the matrix $Q(w_i,v)$ over the $m$
shortest pairs. Its columns are nonzero and pairwise nonproportional,
so at most $2c$ are supported in a single row. Counting nonzero entries
gives a row $w$ meeting at least $\lceil(2m-2c)/(2c)\rceil=d$ pairs.

Orient any $d$ such pairs so that $Q(w,u_i)\ge1$. Since
$\|u_i-u_j\|^2\ge\mu$, we have $E(u_i,u_j)\le\mu/2$ for $i\ne j$.
Hence
\[
 d\le E\bigl(Jw,\textstyle\sum_i u_i\bigr)
 \le\sqrt\mu\,\bigl\|\textstyle\sum_i u_i\bigr\|
 \le\mu\sqrt{d(d+1)/2}.
\]
At equality, Cauchy--Schwarz puts $Jw$ in the span of the chosen
vectors, and $0,u_1,\ldots,u_d$ form a regular $d$-simplex with
shortest edges. Every edge is null since $Q$ is even and $\mu<2$.
Polarization makes their span $U$ isotropic, so $d\le c$. Thus $d=c$
and $JU=U^\perp$.

For any shortest $x$, label the simplex vertices $v$ by $Q(x,v)$.
If all labels agree, then $Jx\perp U$. Otherwise a label occurring
$k$ times differs across $k(d+1-k)\ge d$ edges. Apply the same
equality above to $x$ and $d$ of those edges to get $Jx\in U$.
Hence the shortest shell lies in $U\cup U^\perp$, which $J$ preserves.
This contradicts \ResultRef{stgen:lem:separated} for $c\ge2$.
The unit square has $d=\mu=1$.
\end{proof}

\section{Finiteness, algebraicity, and exact enumeration}\label{sec:finite-maxima}

\ResultRef{thm:criterion} gives perfection in Bavard's sense, so Bavard's
results imply attainment, finiteness up to isometry, and algebraicity
at each fixed charge \cite[Proposition~2.9, Corollary~2.12, and
Theorem~1(2b)]{Bavard}. Here we bound the algebraic degrees and give a
finite search for all locally maximal metrics.

Put $n=2c$ and let $K_0$ be the standard split matrix of
Section~\ref{sec:lattice-bases}. In this basis the compatible
metrics and their integral changes of basis are
\[
 X_{K_0}=\{G\in\Sym_n(\R):G>0,\ GK_0G=K_0\},\qquad
 \Gamma_{K_0}=\{U\in\mathrm{GL}_n(\Z):U^TK_0U=K_0\}.
\]
Each $G\in X_{K_0}$ has determinant one and squared minimum
$\mu(G)=\min_{z\in\Z^n\setminus\{0\}}z^TGz=2\Delta_1(G)$.
Compatible isometry classes are the orbits of $G\mapsto U^TGU$.

\subsection{Reduction and the finite set of maxima}
By \ResultRef{lem:finite-cusp}, every local maximum has squared minimum
at least one (also \cite[Theorem~1(1)]{Bavard}).

\begin{lemma}[Uniform Gram-matrix bounds]\label{lem:finite-reduction}
Fix the rank $n=2c$ and a real number $0<\delta\le1$.
Every compatible lattice with squared minimum $\mu\ge\delta$ admits an
integral basis in which its Euclidean Gram matrix lies in a common
compact set of positive definite matrices, and its integral pairing
matrix lies in a finite set. Both sets depend only on $n$ and $\delta$,
not on the lattice.
\end{lemma}
\begin{proof}
We obtain explicit bounds for the Euclidean Gram matrix $G$ and pairing
matrix $K$:
\begin{equation}\label{eq:finite-reduced-box}
 \begin{gathered}
 \det G=1,\qquad \delta\le G_{ii}\le C,\qquad \prod_i G_{ii}\le P,\\
 aI\le G\le LI,\qquad \abs{K_{ij}}\le C,\qquad GK^{-1}G=K,
 \end{gathered}
\end{equation}
where
\[
 P=2^{n(n-1)/2},\qquad C=P\delta^{-(n-1)},\qquad
 L=nC,\qquad a=\delta/(nP).
\]
We use Lenstra--Lenstra--Lov\'asz (LLL) reduction with parameter $3/4$,
so each squared Gram--Schmidt length is at least half the preceding one.
The product bound
\cite[Proposition~1.6, (1.8)]{LLL1982} gives $\prod_i G_{ii}\le P$,
since the covolume is one. Each $G_{ii}\ge\delta$, so $G_{ii}\le C$
and $\tr G\le L$. Hadamard's inequality for the principal cofactor gives
\[
 (G^{-1})_{ii}\le\prod_{j\ne i}G_{jj}\le P/G_{ii}.
\]
Thus $\tr G^{-1}\le nP/\delta$, giving the lower eigenvalue bound $a$.
Compatibility gives $\abs{K_{ij}}\le\sqrt{G_{ii}G_{jj}}\le C$.

In this basis every shortest vector $z$ lies in the box
\begin{equation}\label{eq:geometry-shortest-box}
 z_i^2\le\min\{P,\,2^{i-1}(6+(9/2)^{n-i})/7\}.
\end{equation}
Indeed, $z_i^2\le\mu(G^{-1})_{ii}\le G_{ii}(G^{-1})_{ii}\le P$.
For the other bound write $G=U^t\operatorname{diag}(d_j)U$ in
Gram--Schmidt coordinates. Here $d_j\ge2^{1-j}\mu$, and $U$ is unit
upper triangular with $|U_{ij}|\le1/2$ for $i<j$. In row $i$ of
$U^{-1}$, each entry after the diagonal is bounded in absolute value by
half the sum of the preceding absolute values, since $U^{-1}U=I$.
Thus $|(U^{-1})_{i,i+k}|\le\tfrac12(3/2)^{k-1}$ for $k\ge1$, giving
\[
 \mu(G^{-1})_{ii}=\sum_{j=i}^n \frac{\mu}{d_j}(U^{-1})_{ij}^2
 \le 2^{i-1}\left(1+\tfrac12\sum_{k=0}^{n-i-1}(9/2)^k\right)
 =2^{i-1}\frac{6+(9/2)^{n-i}}7 .
\]

The entry bound leaves only finitely many integral matrices $K$.
The spectral bounds place $G$ in a compact set of positive definite
matrices; for each fixed $K$, compatibility cuts out a closed subset.
\end{proof}

\begin{corollary}[Rational rank at a local maximum]\label{cor:local-energy-rank}\label{par:commuting-energy-rank}
At a Narain local maximum $(L,J)$, the rational span of the energies has
dimension at most $c(c+1)-1$. More generally, if $b$ compatible involutions
are linearly independent over $\Q$ and each commutes with $J$, the bound is
$c(c+1)-b$.
\end{corollary}
\begin{proof}
In an integral basis with Gram matrix $G$, the rational span of the energies
is the image of $\Phi_G(T)=\tr(GT)/2$ on rational symmetric matrices.
Indeed, $zz^T$ maps to the energy of $z$, and these matrices span by
polarization. Fix a shortest vector $z_0$. For each shortest $z$, the
difference $zz^T-z_0z_0^T$ lies in $\ker\Phi_G$. By
\ResultRef{thm:criterion}, their restrictions span the $c^2$-dimensional
cotangent space, so $c^2$ of them are independent on metric tangents.

Let $J_1,\ldots,J_b$ be the given involutions.
Their split Gram matrices $K_i=GJ_i$ have rational, linearly independent
inverses $K_i^{-1}=J_iG^{-1}$, with
$\tr(GK_i^{-1})=\tr J_i=0$. In a $G$-orthonormal eigenbasis of $J$ they
are block diagonal by commutation, so their span annihilates the off-diagonal
metric tangents and meets the span of the chosen differences trivially.
Rank--nullity gives the bound $\binom{2c+1}{2}-c^2-b=c(c+1)-b$. Taking
$J_1=J$ gives the first bound.
\end{proof}
When the squared minimum is less than two, every compatible involution
commutes with $J$ by \ResultRef{prop:common-quadratic-defect} and
the observation following it.

\begin{theorem}[Finiteness and algebraicity at fixed charge]\label{thm:finite-algebraic-maxima}
At each charge $c\ge2$ the gap attains its maximum and has only finitely
many local maxima up to compatible isometry. In any integral basis at
a local maximum, the Gram entries and their ratios generate fields of degrees
at most $2^s$ and $2^{s-1}$ over $\Q$, respectively, where $s$ is the
dimension of the rational span of the energies.
\end{theorem}
\begin{proof}
The standard metric has squared minimum one, and every local maximum
has $\mu\ge1$ by \ResultRef{lem:finite-cusp}. At this cutoff
\ResultRef{lem:finite-reduction} gives finitely many compact regions.
Continuity gives a global maximum there, and every local maximum occurs
among their finitely many split forms and candidate shortest shells.
Each local maximum is determined by its split form and a subset of
those pairs (\ResultRef{prop:sparse-shortest-reconstruction}).

The rational linear forms vanishing at $G$ have codimension $s$ by
polarization, so their common kernel $V\subseteq\Sym_n(\R)$ has
dimension $s$. The shortest squared-length differences are among
these forms, and they separate compatible tangents by
\ResultRef{thm:criterion}. For $F(M)=MK^{-1}M$, the kernel of
$DF_G$ is the compatible tangent space. Indeed, in a $G$-orthonormal
eigenbasis of $G^{-1}K$ the kernel consists of the off-diagonal
symmetric blocks. Thus $DF_G$ is injective on $V$.

For a shortest vector $z$, put $P=G/\mu$ in the rational affine slice
$M\in V$, $z^tMz=1$. The quadrics $F(M)\in\R K$ have differential
with trivial kernel on the slice at $P$. Indeed, $DF_P=DF_G/\mu$ is
injective on $V$, and $DF_P(P)=2K/\mu^2$, so only multiples of $P$
map into $\R K$. Choose $s-1$ of the quadrics with independent
differentials at $P$. This makes $P$ an isolated simple root of a
rational system in $s-1$ variables, hence algebraic.
B\'ezout counts at most $2^{s-1}$
isolated complex roots, including all conjugates of $P$
\cite[Theorem~I.2]{MondalBezout}. The entries of $P=G/(z^tGz)$
generate the ratio field of $G$, and $F(P)=K/\mu^2$ gives $\mu^2$
in that field. Adjoining $\mu$ at most doubles the degree.
\end{proof}

\subsection{Exact enumeration}\label{subsec:geometry-exact-enumeration}
For fixed $K$, \ResultRef{prop:sparse-shortest-reconstruction} reconstructs
each local maximum from at most $c^2+1$ shortest pairs. By
\ResultRef{cor:fewest-shortest-pairs} we can extend this set to exactly
$c^2+1$ shortest pairs: the added vectors have the same length at the
unique minimizer. Every shortest vector is primitive, since dividing out a
common factor shortens it. Thus a box containing $B$ primitive pairs
$\{z,-z\}$ gives at most $\binom{B}{c^2+1}$ subsets per $K$.

\begin{framed}
\Needspace{7\baselineskip}
\begin{mathematicalalgorithm}[Exact enumeration of local maxima]\label{alg:exact-maxima-enumeration}
\leavevmode
\begin{enumerate}
\item \textbf{List the split forms.}
Take $n=2c$ and $\delta=1$ in \ResultRef{lem:finite-reduction}. List
the even symmetric integral forms $K$ of signature $(c,c)$ with
$\abs{\det K}=1$ and $\abs{K_{ij}}\le C$.
\item \textbf{List the candidate shortest pairs.}
List the primitive sign pairs in the box \eqref{eq:geometry-shortest-box}.
\item \textbf{Reconstruct and test.}
For each $K$ and each subset of $c^2+1$ candidate pairs, solve
the program in \ResultRef{prop:sparse-shortest-reconstruction}.
Keep the unique minimizer, if it exists and satisfies \eqref{eq:finite-reduced-box}
with the given basis $3/4$-LLL-reduced. Write $G$ for this minimizer and find the minimum of $z^TGz$ over all
pairs from Step~2. If the minimizing pairs pass \ResultRef{thm:criterion},
record $(G,K)$ and half that minimum.
\item \textbf{Remove duplicates.}
Two records $(G,K)$ and $(G',K')$ are equivalent
exactly when some $U\in\operatorname{GL}_n(\Z)$ with
$\abs{U_{ij}}\le\sqrt{CP}$ satisfies $U^TGU=G'$ and $U^TKU=K'$.
\item \textbf{Output representatives.}
Return each retained $(G,K)$ with its gap. To express it in standard split
coordinates, search $V\in\operatorname{GL}_n(\Z)$ by increasing maximum
absolute entry until $V^TKV=K_0$. The same class is then represented by
$(V^TGV,K_0)$.

\end{enumerate}
\end{mathematicalalgorithm}
\end{framed}

\begin{proposition}[Completeness and termination of the enumeration]\label{prop:exact-maxima-enumeration}
For each integer $c\ge2$, Algorithm~\ref{alg:exact-maxima-enumeration}
terminates and lists every Narain local maximum exactly once up to compatible
isometry. For each class it gives the spectral gap and the matrices $(G,K)$ of the
Euclidean metric and split form in an integral basis, with $G$ algebraic.
\end{proposition}

\begin{proof}

For every local maximum, \ResultRef{lem:finite-reduction} supplies a basis
in which Step~1 lists its split form and Step~2 contains its entire shortest shell. By
\ResultRef{prop:sparse-shortest-reconstruction}, one of the subsets in
Step~3 recovers its metric. Conversely, Step~3 tests the complete shell
of each retained metric, so \ResultRef{thm:criterion} certifies every output.
Quantifier elimination over $\Q$ detects uniqueness and computes the
algebraic minimizer \cite{BasuSurvey}. In an algebraic orthonormal
eigenbasis of $G^{-1/2}KG^{-1/2}$ the tensor test is linear feasibility
over the real algebraic numbers.

For an isometry $U$ between two records, its $j$th column $u_j$ satisfies
$U_{ij}^2\le (u_j^TGu_j)(G^{-1})_{ii}\le G'_{jj}P/G_{ii}\le CP$.
Thus the bounded search finds every equivalence. If standard coordinates
are desired, Section~\ref{sec:lattice-bases} guarantees that the
search for $V$ terminates.
Integral congruence preserves the previously computed spectral gap.
\end{proof}

For the charge-two computation, we enumerate shortest frames directly. By
\ResultRef{thm:criterion}, every local maximum has a frame of four
independent shortest vectors. Hadamard's inequality bounds
the frame index by $\mu^2$, and Blichfeldt gives
$\mu^2\le24/\pi^2<3$ \cite{Blichfeldt1929}. Thus the index is at most two. Since $\mu<2$, the frame vectors are
null and their integral split pairings lie in $\{0,\pm1\}$.
Enumerating the pairing matrices and their integral embeddings left four
cases, listed in the charge-two enumeration in the computational archive. In each case, the pairings with the frame determine each
additional candidate shortest vector.

After equating the four frame lengths, we grouped the remaining
equal-length equations by the rational row space they generate.
At a local maximum the null frame vectors have
$\|x\|=\|y\|=\sqrt{\mu/2}$. Thus $xy^T$ recovers both factors up to
simultaneous sign, and distinct frame pairs give distinct tensors on the
Frobenius sphere of radius $\mu/2$. Any three are affinely independent,
since a line meets this sphere in at most two points. By \ResultRef{thm:criterion} two more shortest tensors
extend them to an affine basis of $\operatorname{Mat}_2(\R)$.
The four resulting length differences have independent differentials
on the compatible metrics and isolate the maximum. Thus after imposing
the three frame equalities, one or two additional equations suffice.
The four frames gave $9,9,16,6$ systems, respectively. Solving them
exactly gave $288$ real solutions counted across systems, of which $33$
were positive definite. Testing their full shortest shells and checking
integral isometries gave one class, of gap $2/3$.

\section{Spectral gaps and shortest vectors at low charge}
\subsection{The sharp gap bound at \texorpdfstring{$c=1$}{c=1}}
Mehra, Weinfeld, and Badiu proved the following bound in lattice coordinates
\cite{Original2020}.

\begin{theorem}\label{thm:c1-elementary}
Every $c=1$ Narain lattice has spectral gap $\Delta_1\le1/2$,
with equality if and only if its underlying Euclidean lattice is
isometric to the unit square lattice $\Z^2$.
\end{theorem}
\begin{proof}
An integral null basis $e,f$ with $Q(e,f)=1$ exists by
Section~\ref{sec:lattice-bases}. In physical coordinates the null
lines $y=\pm x$ are perpendicular. Covolume one therefore gives side lengths
$r$ and $r^{-1}$, so $2\Delta_1=\min(r^2,r^{-2})\le1$, with equality
precisely for the unit square. The basis $(1,1)/\sqrt2,(1,-1)/\sqrt2$
realizes equality.
\end{proof}

\subsection{The exterior square at charge three}\label{sec:rankfour}
\paragraph{The metric correspondence.}
On $\Lambda^2\Z^4$ the wedge product defines the split form $Q$ by
$x\wedge y=Q(x,y)\,e_1\wedge e_2\wedge e_3\wedge e_4$.
Write $e_{ij}=e_i\wedge e_j$. In the basis
$(e_{12},e_{13},e_{14},e_{34},-e_{24},e_{23})$, the matrix $J$ of $Q$
exchanges the first three basis vectors with the last three.
The real exterior-square isomorphism \cite[Lemma~7]{ChuJung} induces
a diffeomorphism $G\mapsto H=\Lambda^2G$ from positive rank-four Gram
matrices of determinant one onto the positive metrics satisfying $HJH=J$. In these coordinates
$JHJ=H^{-1}=\Lambda^2(G^{-1})$, so the integral isometry $J$ identifies
the exterior-square lattices of a rank-four lattice and its dual
\cite[\S A.3, (16)]{RankFourMinimumPlanes}.
The underlying Euclidean lattices
form Bavard's even split type $V^{\mathrm{II}}_{3,3}$
\cite[\S4.9, (61)]{BavardIsodual}.

\paragraph{Shortest vectors and minimum plane area.}
A primitive null integral bivector $x$ is decomposable and represents
the rational plane $\{u:u\wedge x=0\}$. A basis $u,v$ of its saturated
plane lattice extends to a rank-four lattice basis, so
$x=\pm u\wedge v$ and its length is the plane covolume
\cite{Coulangeon1997}.

Every nonnull integral bivector has squared length at least two, since
$Q$ is even and $x^THx\ge\abs{Q(x,x)}$. Rankin's bound gives a plane of
squared area at most $3/2$ at covolume one \cite{Rankin}. Shortest
bivectors are therefore null and are primitive by minimality. For a
covolume-one rank-four lattice $L$ this gives
\[
  2\Delta_1(\Lambda^2 L)
    =\min_{\substack{P\subset L\\ \rank P=2}}\covol(P)^2 .
\]

In $A_4$ and $D_4$, a plane basis has squared area $4ab-k^2$ for
integral $a,b,k$. This is positive and is $0$ or $3$ modulo $4$.
Adjacent simple roots attain $3$. Normalization to covolume one
divides squared areas by the original covolumes $\sqrt5$ and $2$,
giving $3/\sqrt5$ and $3/2$.

\begin{theorem}[Classification of local maxima at charge three]\label{thm:rankfour}
At $c=3$, there are exactly two Narain local maxima up to equivalence.
They are the normalized exterior squares of $A_4$ and $D_4$,
of gaps $3/(2\sqrt5)$ and $3/4$, respectively. The latter is the
unique global maximum.
\end{theorem}
\begin{proof}
Chu and Jung identify local gap maxima with rank-four $2$-extreme
lattices under the exterior-square correspondence and exhibit the
$A_4$ and $D_4$ maxima \cite[Corollary~9 and Theorems~2 and~11]{ChuJung}.
The rank-four classification leaves only the similarity classes
$A_4,A_4^*,D_4$ \cite[Theorem~1.1]{RankFourMinimumPlanes}.
Root reflections identify the two choices of orientation in each class,
and $JHJ=H^{-1}$ identifies the $A_4$ and $A_4^*$ classes, as Chu and
Jung observe after their Theorem~11.
The normalized areas above give the two gaps, with $D_4$ alone
attaining Rankin's bound.
\end{proof}

\paragraph{Shortest pairs in charges one through three.}
The least numbers of shortest pairs at a local maximum are
\[
 N(1)=2,\qquad N(2)=9,\qquad N(3)=10.
\]
The lower bound of \ResultRef{cor:fewest-shortest-pairs} is attained
by the square at charge one (\ResultRef{thm:c1-elementary}) and by
$\Lambda^2 A_4$ at charge three (\ResultRef{thm:rankfour}).
The diagonal $A_2$ gluing is locally maximal \cite{Original2020}
and unique up to equivalence \cite[Theorems~1 and~6]{ChuJung}.
Its shell \eqref{eq:an-shortest-shell} has nine pairs.

The exterior coefficients of a bivector in $\Lambda^2 A_4$
give an integral flow on the edges of the complete graph on five
vertices. Contraction with $\mathbf 1$ gives the net flow at each
vertex, which vanishes since $A_4\subset\mathbf 1^\perp$. The support
has no vertex of degree one and therefore contains a cycle. A
shortest bivector has squared length three, so its support is a
triangle with unit flow. Each triangle occurs as
$\pm(e_i-e_k)\wedge(e_j-e_k)$, giving ten pairs.

All ten pairs are needed in \ResultRef{prop:sparse-shortest-reconstruction}.
By \ResultRef{thm:criterion}, their tensors span nine dimensions and
have a positive relation. This generates the space of relations, so
every proper subset is independent. A tangent taking value $-1$ on
each tensor in such a subset shortens the corresponding vectors
simultaneously.

\subsection{Compatible structures in charges two and three}\label{sec:fixed-lattice-structures}\label{sec:low-rank-signed-fibers}

\begin{theorem}[Compatible involutions on a fixed low-rank lattice]
Let \label{thm:low-rank-signed-fibers}$(L,E)$ be a Euclidean lattice of rank four or six with a compatible
Narain involution $J$. Every compatible involution is conjugate to $J$
or $-J$ by a Euclidean lattice isometry. The Euclidean lattice determines the joint energy--spin spectrum
up to simultaneous reversal of all spins.
\end{theorem}

\begin{proof}
Let $K$ be another compatible involution. Both $J$ and $K$ exchange $L$ and $L^*$, so $A=JK$ preserves $L$. Write $Q=EJ$. We shall find, up to the sign of $K$, two
null lines exchanged by $J$ on which $A$ acts by the same scalar.
Applying that scalar to just one line will conjugate the two structures.

The lattice isometry $A$ has finite order. Since $JAJ=A^{-1}$,
conjugating $K$ by $A^s$ replaces $A$ by $A^{1-2s}$, so we may assume
its order is a power of two. The forms $QA^j$ are even, being pullbacks
of $Q$ or $QA$. Thus modulo two each $A$-orbit spans a totally isotropic
space (its pairings are $Q(x,A^j x)$), of dimension at most $c\le3$.
As $A$ is unipotent modulo two, $(A-I)^3/2$ therefore preserves $L$.
A primitive $2^s$-th root $\zeta$ of degree $d\ge4$ cannot be an
eigenvalue of $A$: the norm of $(\zeta-1)^3/2$ is $2^{3-d}$.
Hence $A^4=I$.

On the quarter-turn space $A^2=-I$, use $i=A$ and the symmetric Gaussian-bilinear form
$B=Q-iQA$. Its primitive lattice $N$ is even, and its dual is the
projection of $L$ by unimodularity (the real part of $B$ is $Q$).
For $x=(I-A^2)z/2$, self-adjointness of the projection gives
$2Q(x,A^jx)=Q(z,A^jz)-Q(z,A^{j+2}z)$. Both terms on the right are even.
Taking $j=0,1$ gives $B[x]\in\Z[i]$. This excludes Gaussian rank one: if $B[e]=b$ on a generator,
the dual generator has norm $1/b$, whereas $b$ is even. Rank three
would fill the whole lattice, making $B$ unimodular, impossible for an
odd-dimensional alternating form modulo $1-i$. The quarter-turn space
therefore has Gaussian rank two whenever it occurs.

The real eigenspaces of $A$ are balanced for $J$: both $J$ and $K$
have trace zero, also on the quarter-turn space where they anticommute
with $A$. Thus if $A\ne\pm I$, changing the sign of $K$ leaves $A$
equal to the identity off a single plane, real or Gaussian. Write $N$
for its lattice, $u=-1$ or $i$ for the action of $A$, and $B=Q$ in
the real case. We claim that the plane lattice splits along its null lines.

Indeed its dual $M$ is the projection of $L$, so $(u-1)M=(A-I)L\subseteq N$.
Modulo the prime $u-1$ the even binary form $B$ is alternating, of rank
zero or two. Thus either $N=M$ or $N=(u-1)M$. In the second case the unimodular form $B/(u-1)$ on $N$ has
value $(u-1)B[x]$ on $(u-1)x$. It is even: for $x\in M$ lifted by
$z\in L$, the components of $(u-1)B[x]$ are differences of even
$QA^j$-norms of $z$. In either case the unimodular form is hyperbolic.
Over $\Z$ it has determinant $-1$ by signature. Over $\Z[i]$ its unit
determinant is the negative of a square modulo two, hence is $\pm1$.
In both fields the negative determinant is a square, giving a null
line; a primitive null vector extends to a hyperbolic basis by
unimodularity and evenness.

Now $J$ exchanges the null lines, since it preserves nullity and
$Q(x,Jx)>0$ for $x\ne0$. They are therefore Euclidean orthogonal.
Multiplying one line by $u$ and fixing its complement preserves the Euclidean metric and pulls $Q$
back to $QA$, since $B$ pairs only opposite lines. It preserves $L$
because $M$ splits along the same lines and $(u-1)M\subseteq N$.
This gives the conjugacy, and hence the spectral assertion. The same
real-plane argument works in every rank when $J$ and $K$ agree off a
split plane.
\end{proof}

Consequently the two charge-three shapes in \ResultRef{thm:rankfour}
are precisely the local maxima among Euclidean shapes admitting a Narain
structure (\ResultRef{cor:forget-split-form}).

On the normalized exterior square of $A_4$, one can identify the forms
before taking isometry classes: the only compatible split pairings are
the two signs of the wedge pairing.
Indeed, let $Q$ be any compatible split form.
For roots $r,s$ the normalized squared length of $r\wedge s$ is at most
$4/\sqrt5<2$, so evenness and $|Q[v]|\le\|v\|^2$ give $Q[r\wedge s]=0$.
The roots of $A_4$ are perfect. Since $Q[x\wedge y]$ is quadratic
in each variable, applying perfection first in $x$ and then in $y$
gives $Q[x\wedge y]=0$ for all $x,y$. Polarization makes
$(x,y,z,w)\mapsto Q(x\wedge y,z\wedge w)$ alternating in all four
variables. It is therefore a multiple of the volume form, and
unimodularity makes the multiple $\pm1$.

\section{Diagonal root gluings and the \texorpdfstring{$A_c$}{Ac} local maxima}\label{sec:an-local-family}
Write $m(R)$ for the squared minimum of $R$ and $\Delta_{\mathrm{sc}}$ for the least energy of a nonzero null vector.
For an even positive-definite lattice $R$, define its diagonal gluing by
\[
 L(R)=\{(x,y)\in R^*\oplus R^*:x-y\in R\},\qquad
 Q((x,y),(x,y))=\|x\|^2-\|y\|^2.
\]
The shear $(r,y)\mapsto(r+y,y)$ takes $R\oplus R^*$ onto $L(R)$
and preserves covolume, so $L(R)$ has covolume one. Its split norm
$\|r\|^2+2\langle r,y\rangle$ is even. Thus $L(R)$ is a Narain lattice.

With one nonzero component, the least energy is $m(R)/2$, attained
by $(r,0)$ for a shortest $r\in R$. With two nonzero components it is
$m(R^*)$, attained by $(v,v)$ for a shortest $v\in R^*$. Since every
nonzero null vector has two nonzero components, this gives

\begin{equation}\label{eq:diagonal-gluing-gaps}
 \Delta_{\mathrm{sc}}(L(R))=m(R^*),\qquad
 \Delta_1(L(R))=\min\{m(R)/2,m(R^*)\}.
\end{equation}

Matching cosets of $A_c$ in its dual gives the family of level-one
$\mathrm{SU}(c+1)$ Wess--Zumino--Witten (WZW) models,
written $\mathrm{SU}(c+1)_1$, with the diagonal modular invariant
\cite[Sections~2.3 and~3]{Angelinos}.
The construction and its gap $c/(c+1)$ are classical.
At $c=2,3$ the diagonal family attains the global optima of Chu and Jung
\cite[Theorems~1 and~2]{ChuJung}. \ResultRef{thm:rankfour} also gives the
charge-three optimum.

\begin{proposition}[Strict local maximality of the diagonal $A_c$ construction]
For\label{prop:an-local-family} every integer $c\ge1$, let $A_c$ be the root lattice with roots of
squared length two. The diagonal gluing $\Lambda_c=L(A_c)$ is a strict Narain local maximum, modulo $O(c)\times O(c)$, with
spectral gap $\Delta_1(\Lambda_c)=c/(c+1)$.
\end{proposition}
\begin{proof}
Put $N=c+1$, $W=\{x\in\R^N:\sum_i x_i=0\}$, and
$A=A_c=W\cap\Z^N$. Its dual consists of the vectors in $W$ whose
coordinate differences are integers. Every dual vector can be written
\[
 x=z-\frac{k}{N}\mathbf1,\qquad z\in\Z^N,\quad \sum_i z_i=k,
 \qquad 0\le k<N.
\]
The residue $k$ indexes the $N$ cosets of $A$ in $A^*$.
Expanding the squared norm gives
\begin{equation}\label{eq:an-residue-defect}
 \|x\|^2=\frac{k(N-k)}N+D(z),\qquad
 D(z)=\sum_i z_i(z_i-1).
\end{equation}
Each product $z_i(z_i-1)$ is a nonnegative even integer, zero exactly
when $z_i\in\{0,1\}$.
Thus $x$ attains the coset minimum $k(N-k)/N$ exactly when $z$
is the indicator of a $k$-element subset.

The two components of a glued vector lie in the same coset. In coset
zero a nonzero pair has squared length at least two. Among the other
cosets the least squared length is $2(N-1)/N<2$, attained only for
$k=1,N-1$. The corresponding singletons and their complements give
the complete shortest shell
\begin{equation}\label{eq:an-shortest-shell}
 \{\pm(w_i,w_j):1\le i,j\le N\},\qquad
 w_i=e_i-\frac1N\mathbf1.
\end{equation}
The gap is therefore $(N-1)/N$. Since the $w_i$ span $W$, the matrices
$w_iw_j^T$ span $\operatorname{Hom}(W,W)$. Their sum is
$(\sum_i w_i)(\sum_j w_j)^T=0$. Grouping repeated antipodal pairs when
$N=2$ preserves positivity of the coefficients, so \ResultRef{thm:criterion}
gives strict local maximality.
\end{proof}
At $c=4$, \ResultRef{prop:an-local-family} gives a strict local
maximum with gap $4/5$, below the optimal gap $1$ attained by the
$E_8$ Narain lattice \cite{AJCHT,Viazovska}.

The $\mathrm{SU}(c+1)_1$ WZW construction fixes a compatible Narain
structure on each underlying Euclidean lattice. This structure need not
be unique up to equivalence: \ResultRef{stgen:prop:graph-forms} classifies
the compatible structures for $c\ge4$, and \ResultRef{stgen:thm:diagonal}
determines which are locally maximal;
\ResultRef{thm:first-mixed-stability} shows that changing the structure can
destroy local optimality on the same rank-ten Euclidean lattice.

\clearpage\part{Optimal spectral and scalar gaps}\label{part:global-bounds}
\section{Upper bounds and their equality cases}
\subsection{Gap bounds from isotropic sublattices}\label{sec:global-null-bounds}

A shortest vector in a maximal isotropic sublattice bounds both gaps.
Choosing the sublattice of least covolume lets us bound that vector by
the Berg\'e--Martinet constant.

For a positive definite $c$-dimensional Gram matrix
$A$, put
\[
 m(A)=\min_{0\ne n\in\Z^c}n^TAn,
 \qquad \gamma'_c=\sup_{A>0}\sqrt{m(A)m(A^{-1})}.
\]
This is the Berg\'e--Martinet constant; the definition fixes the
normalization used below \cite[p.~211]{SawataniWatanabeOkuda2010}.

For the full Narain lattice, $JL=L^*$ gives
$2\Delta_1(L)=\lambda_1(L)\lambda_1(L^*)\le\gamma'_{2c}$.
The scalar estimate below uses the same constant in rank $c$.

Bavard's isotropic Hermite invariant $\mu^0$ is the minimum squared length
of a nonzero null vector \cite[equation~(2)]{Bavard2007}; in our
normalization it is $2\Delta_{\mathrm{sc}}$. Bavard proves that this invariant tends
to zero at infinity on each orthogonal moduli space \cite[Corollary~2.2]{Bavard2007};
his explicit extremal classifications concern Lorentzian signature $(n,1)$.

\paragraph{Coordinates adapted to an isotropic sublattice.}
Let $I$ be primitive and maximal isotropic, with $W=\operatorname{span}I$.
Since $JW=W^\perp$, write each ambient vector as $u+Jw$, or $(u,w)$,
with $u,w\in W$. Its split pairing with $z\in I$ is $\langle w,z\rangle$.
On $L$ the second coordinate therefore ranges over $I^*$: primitivity
extends every integral functional on $I$ to $L$, and unimodularity
represents it by the split pairing. The kernel is $L\cap W=I$.

Lift a basis of $I^*$ to $L$. Its split Gram matrix has even diagonal,
so it is $C+C^t$ for an integral matrix $C$. Subtracting the columns of
$C$ in the dual basis of $I$ makes the lifts mutually orthogonal for
the split pairing and null. Their span is a graph $(Tw,w)$, and
$2\langle Tw,w\rangle=0$ gives $T^t=-T$. This gives the usual skew parametrization \cite[Appendix~B]{AJCHT},
\begin{equation}\label{eq:isotropic-skew-chart}
 L=\{(x+Tw,w):x\in I,\ w\in I^*\}.
\end{equation}

\begin{lemma}[Isotropic exchange]\label{lem:minimal-null-dual}
Let $I$ be a primitive rank-$c$ totally isotropic sublattice of a
charge-$c$ Narain lattice. For each primitive $w\in I^*$, exchanging
one generator of $I$ across $I\cap w^\perp$ gives a rank-$c$ totally
isotropic sublattice $I'$ with
\begin{equation}\label{eq:null-bm-swap}
 \covol(I')=\|w\|^2\covol(I).
\end{equation}
In particular, a least-covolume $I$ is primitive and its dual has
shortest length at least one.
\end{lemma}
\begin{proof}
The layers of $I$ parallel to $K=I\cap w^\perp$ are spaced
$1/\|w\|$ apart because $w$ takes all integer values on $I$.
Adjoin to $K$ a null lift of $w$ from \eqref{eq:isotropic-skew-chart}.
It pairs to zero with $K$, so the new lattice is totally isotropic.
Nullity makes the lift's first component perpendicular to $w$, hence
parallel to $\operatorname{span}K$. Its second component $w$ therefore
gives the new layer spacing $\|w\|$. The base $K$ is the same, so
the ratio of the spacings is the covolume ratio $\|w\|^2$.

Maximal isotropic sublattices exist by the standard split basis, and
their covolumes are lengths in the exterior lattice $\bigwedge^c L$,
so a minimum is attained. Neither saturation nor exchange can lower
that minimum. The first gives primitivity and the second gives
$\|w\|\ge1$ for every primitive dual vector.
\end{proof}

\begin{theorem}[Berg\'e--Martinet bound for Narain gaps]
\label{thm:berge-martinet-narain}
Every charge-$c$ Narain lattice $L$ satisfies
\[
 \Delta_1(L)\le\Delta_{\mathrm{sc}}(L)\le\frac{(\gamma'_c)^2}{2}.
\]
At equality in the scalar bound, every least-covolume rank-$c$ isotropic
sublattice has Gram matrix $A$ with $m(A)=(\gamma'_c)^2$ and $m(A^{-1})=1$.
\end{theorem}
\begin{proof}
Let $A$ be the Gram matrix of any such least-covolume sublattice.
All its vectors are null, and \ResultRef{lem:minimal-null-dual}
gives $m(A^{-1})\ge1$. Hence
\[
 2\Delta_1(L)\le 2\Delta_{\mathrm{sc}}(L)\le m(A)
 \le m(A)m(A^{-1})\le (\gamma'_c)^2.
\]
If $2\Delta_{\mathrm{sc}}(L)=(\gamma'_c)^2$, the last three inequalities are equalities.
Thus $A$ attains the Berg\'e--Martinet constant and every shortest dual
vector has length one. Exchanging along any such vector gives another
least-covolume sublattice by \eqref{eq:null-bm-swap}. It too is primitive
and has a Berg\'e--Martinet extremal shape at the same dual minimum.
\end{proof}

\subsection{Equality in the scalar bound at charges five through eight}
Table~1 of~\cite{AJCHT} lists the $\mathrm{SO}(10)_1$ WZW candidate
with gap one and a numerical spinning-bootstrap bound of $1.0963$.
The scalar bound puts a null vector at energy at most one on every
charge-five lattice. At equality we must recover the whole compatible
lattice from its least-covolume sublattices. We compare the squared
lengths in the duals before and after a unit exchange to determine the
skew map $T$ modulo $I$.

\begin{theorem}[Equality of the gaps through charge five]\label{thm:c5-global-gap}
Every Narain lattice of charge $1\le c\le5$ satisfies $\Delta_1=\Delta_{\mathrm{sc}}$.
At charge five the common optimum is
\[
 M(5)=S(5)=1.
\]
\end{theorem}
\begin{proof}
For $c\le5$, the known values give $\gamma'_c\le\sqrt2$
\cite[\S3]{SawataniWatanabeOkuda2010}, so \ResultRef{thm:berge-martinet-narain}
gives $\Delta_{\mathrm{sc}}\le1$. Every vector of nonzero spin has energy at least one.
Hence $\Delta_1=\Delta_{\mathrm{sc}}$, as Bavard already observed for $c\le4$
\cite[Section~1.1, after (4)]{Bavard2007}.

The even coordinate-sum lattice $D_5$ has squared minimum two, and its
dual $\Z^5\cup(\Z+\tfrac12)^5$ has squared minimum one: $e_1$ has
norm one and a half-integral vector has squared norm at least $5/4$.
Thus $L(D_5)$ attains both gaps by \eqref{eq:diagonal-gluing-gaps}.

\end{proof}

Fix a primitive maximal isotropic sublattice $I$ and use coordinates
\eqref{eq:isotropic-skew-chart}. For a primitive unit vector $y\in I^*$, the exchange of
\ResultRef{lem:minimal-null-dual} keeps $K=I\cap y^\perp$ and adjoins $(Ty,y)$.
Write $I_y=(K\times\{0\})+\Z(Ty,y)$ for the resulting lattice.

\begin{lemma}[Dual lengths after an isotropic exchange]\label{lem:isotropic-height-one}
Suppose the squared lengths in $I^*$ and $I_y^*$ belong to a common
set in which distinct values differ by more than $1/4$. Then
\begin{equation}\label{eq:isotropic-height-one}
 Ty\equiv y\quad\text{or}\quad Ty\equiv-y\pmod I .
\end{equation}
Among any three dual unit vectors satisfying this congruence, some pair
has integral doubled inner product.
\end{lemma}
\begin{proof}
Project $z\in I^*$ onto $\operatorname{span}K$, and call its projection $p$.
Above $p$ the old dual has heights $\langle z,y\rangle+\Z$, since $y$
is a primitive unit vector. The new dual has heights $-\langle z,Ty\rangle+\Z$:
$p$ already pairs integrally with $K$, and a lift of height $t$ pairs
with the new generator $(Ty,y)$ as $\langle z,Ty\rangle+t$.
In either fiber the nearest lift lies within height $1/2$ of the base.
By Pythagoras both squared lengths lie in
$[\|p\|^2,\|p\|^2+1/4]$, so the spacing hypothesis forces equal
absolute heights. Hence $\langle z,Ty\rangle\equiv\pm\langle z,y\rangle\pmod\Z$.

The two signs define subgroups covering $I^*$, so one holds throughout:
a group cannot be the union of two proper subgroups. Duality gives
\eqref{eq:isotropic-height-one}. Among three unit vectors two have the
same sign; for that pair, skewness of $T$ makes twice their inner
product zero modulo $\Z$.
\end{proof}

\begin{lemma}[Recognition of diagonal root-lattice gluings]\label{lem:root-gluing-test}
Let $R$ be an irreducible simply laced root lattice of rank at least two,
with roots of squared length two. Write $L$ in the coordinates
$(I,T)$ of \eqref{eq:isotropic-skew-chart}. Suppose $R\subseteq M\subseteq R^*$,
$d=m(M)>1$, and $I^*=M/\sqrt d$. If every unit vector of $I^*$
satisfies \eqref{eq:isotropic-height-one}, then $d=2$.
If moreover $M=R$, then $L\cong L(R)$.
\end{lemma}
\begin{proof}
The roots give $d\le2$. Suppose $d<2$ and choose a shortest $q\in M$.
Some adjacent simple roots span an $A_2$ plane onto which $q$ has
nonzero projection, since these planes span $R\otimes\mathbb R$.
The product of their reflections preserves $M$ and rotates this plane
through $120^\circ$. The three images of $q$ in its orbit differ by
nonzero $A_2$ vectors of squared length at most $3d<6$, hence of
squared length two. After rescaling to unit length their doubled inner
products all equal $2-2/d\in(0,1)$, contrary to
\ResultRef{lem:isotropic-height-one}.

If $M=R$, the scaled roots generate $I^*=R/\sqrt2$ and their doubles
lie in $I=\sqrt2 R^*$. Hence either sign in \eqref{eq:isotropic-height-one}
gives $Tw\equiv-w\pmod I$ on generators, and therefore on all of $I^*$.
In left and right coordinates, \eqref{eq:isotropic-skew-chart} now gives
$(x/\sqrt2,x/\sqrt2-\sqrt2 w)$ for $x\in I$ and $w\in I^*$.
These are exactly the pairs in $R^*\times R^*$ whose difference lies
in $R$, as required.
\end{proof}

\begin{theorem}[The unique charge-five optimizer]\label{thm:c5-unique-optimizer}
A Narain lattice of signature $(5,5)$ has gap one if and only if it lies
in the $O(5)\times O(5)$-orbit of $L(D_5)$.
\end{theorem}
\begin{proof}
By \ResultRef{thm:c5-global-gap}, $L(D_5)$ has gap one.
Conversely, at gap one every least-covolume maximal isotropic sublattice
$I$ attains the Bergé--Martinet bound with $m(I)=2$ and $m(I^*)=1$
(\ResultRef{thm:berge-martinet-narain}). Poor and Yuen's classification \cite{PoorYuen2006} gives the four
possibilities listed in \cite[\S6.4.C]{MartinetComplements}, normalized below.
Here $A_5^k$ is the index-$k$ extension of $A_5$ in $A_5^*$.
The last column follows from evenness of $D_5$ and \eqref{eq:an-residue-defect}.
\[
\begin{array}{c|c|c}
 I^* & \det\operatorname{Gram}(I) & \text{grid containing squared lengths in }I^* \\ \hline
 D_5^* & 4 & \Z\cup(\Z+\tfrac14) \\
 D_5/\sqrt2 & 8 & \Z \\
 A_5^3/\sqrt{4/3} & 512/81 & \tfrac12\Z \\
 A_5^2/\sqrt{3/2} & 81/16 & \tfrac13\Z
\end{array}
\]
A unit exchange produces another minimizing sublattice with the same
covolume. Its Gram determinant is the square of this covolume, and the
four determinants are distinct. Thus both duals belong to the same row. In the last three rows the squared lengths are spaced
by more than $1/4$, so \ResultRef{lem:isotropic-height-one} gives the sign
congruence. \ResultRef{lem:root-gluing-test} then identifies $L(D_5)$
in the second row and excludes the two $A_5$ rows.

It remains to exclude $I=D_5$. Exchange along $e_i$ gives another
$D_5$, so $Te_i$ pairs integrally with $D_4=D_5\cap e_i^\perp$
and $1+\|Te_i\|^2$ is even. Since
$D_4^*=\Z^4\cup(\Z+\tfrac12)^4$, the off-diagonal entries in each
column of $T$ are all integral or all half-integral. Skewness makes
the choice common to all columns. In the integral case each column
sum is odd, but the five sums add to zero.

In the half-integral case choose $w\in\{\pm\tfrac12\}^5\subset D_5^*$ to
minimize the number of nonintegral coordinates of $Tw$. All coordinates
of $Tw$ lie in $\tfrac12\Z$, and $(2w)^tTw=0$ makes that number even.
Flipping two signs of $w$ changes the integrality of exactly those
two coordinates of $Tw$, since $T$ has zero diagonal and half-integral
off-diagonal entries. Thus $Tw$ is integral. The same orthogonality
identity now gives even coordinate sum, so $Tw\in D_5$.
By \eqref{eq:isotropic-skew-chart}, $(0,w)\in L$ has squared length
$5/4<2$, a contradiction.
\end{proof}

\paragraph{The exceptional root lattices.}

The $E_6$ and $E_7$ level-one WZW spectra already exhibit scalars of
dimensions $4/3$ and $3/2$ \cite[\S4.2]{BaeLeeSong2017} and abelian
current-algebra primaries of dimension one \cite[\S3.1]{AJCHT}.
Collier, Lin, and Yin identified the $E_8$ level-one model at scalar
dimension two on their numerical Virasoro bootstrap curve
\cite[\S3.2]{CollierLinYin2018}. To determine which Narain lattices attain
the scalar optimum, observe that the exceptional root lattices
$R=E_6,E_7,E_8$ attain the Berg\'e--Martinet constant, so their diagonal
gluings attain the scalar bound of \ResultRef{thm:berge-martinet-narain}.
The two gaps can now differ. A root in one component has energy one,
while a shortest spin-zero vector $(w,w)$ has energy $m(R^*)>1$.

\begin{proposition}[Unique scalar-gap maximizers at $c=6,7,8$]
\label{prop:scalar-gap-six-seven}
The optimal scalar gaps are $S(6)=4/3$, $S(7)=3/2$, and $S(8)=2$.
In each case the diagonal $L(E_c)$ is the unique maximizer up to
Narain isometry and has spectral gap one.
\end{proposition}
\begin{proof}
Put $R=E_c$ and $d=m(R^*)=4/3,3/2,2$ in ranks $6,7,8$, respectively.
Poor and Yuen give $(\gamma'_c)^2=2d$ for $c=6,7$
\cite{PoorYuen2006,MartinetComplements}. In rank eight, $\gamma'_8\le\gamma_8=2$
and the self-dual $E_8$ attains two \cite[Theorem~11.7]{CohnKumarLeech}.
Thus \ResultRef{thm:berge-martinet-narain} gives $S(c)\le d$.
The diagonal $L(R)$ attains $d$ with spectral gap one
by \eqref{eq:diagonal-gluing-gaps}.

At equality, the same theorem makes the dual of every least-covolume
maximal isotropic sublattice $I$ a Bergé--Martinet maximizer of minimum
one. Thus $I^*\cong R/\sqrt2$ or $R^*/\sqrt d$: in ranks six and seven
these are the normalized equality cases listed in
\cite[\S6.4.C]{MartinetComplements}. In rank eight the two coincide,
since both Hermite invariants must attain $\gamma_8=2$ and $E_8$ is the
unique Hermite maximizer \cite[Theorem~11.7]{CohnKumarLeech}.

The squared lengths in $R/\sqrt2$ are integral. Put $N=[R^*:R]=3,2,1$,
respectively. For $w\in R^*$, duality gives $N\|w\|^2=\langle Nw,w\rangle\in\Z$,
and evenness gives $N^2\|w\|^2\in2\Z$, since $Nw\in R$.
Substituting the three values of $d$ shows that $\|w\|^2/d$ belongs to
$\tfrac12\Z$, $\tfrac13\Z$, or $\Z$, respectively. In each rank the same
grid contains the integral squared lengths of $R/\sqrt2$. A unit exchange
preserves least covolume by \eqref{eq:null-bm-swap}, so the squared lengths
before and after exchange lie in a common grid of spacing greater than $1/4$, as required by
\ResultRef{lem:isotropic-height-one}. \ResultRef{lem:root-gluing-test} now excludes $R^*/\sqrt d$ for $d<2$
and identifies $L$ with $L(R)$ in every rank.
\end{proof}

For $c=6,7,8$, equality $M(c)=S(c)$ would make a spectral-gap maximizer
(\ResultRef{thm:finite-algebraic-maxima}) a scalar maximizer as well.
The unique scalar maximizer has spectral gap $1<S(c)$, so $M(c)<S(c)$.

\subsection{Reflections and Euclidean perfection}
\begin{lemma}[Mirror bound]\label{lem:mirror-gap}
For every $c\ge1$, if a Euclidean hyperplane reflection preserves the
underlying lattice $L$ of a Narain lattice, then $\Delta_1(L)\le1$.
\end{lemma}
\begin{proof}
The nonzero differences $x-Sx$ for $x\in L$ lie on the normal line and
belong to $L$. If $v$ generates $L$ on that line, then
$x-Sx=\langle x,2v/\|v\|^2\rangle v\in\Z v$, so $2v/\|v\|^2\in L^*$.
The two normals have length product two. Since $L^*=JL$,
$2\Delta_1(L)=\lambda_1(L)\lambda_1(L^*)\le2$.
\end{proof}

\begin{proposition}[Mirrors at a Euclidean perfect shape]\label{prop:perfect-mirror}
Suppose the underlying Euclidean lattice of a Narain lattice $L$ is
perfect. Then some shortest vector has nonzero spin, and $\Delta_1(L)\ge1$.
Equality holds if and only if a Euclidean hyperplane reflection preserves $L$.
\end{proposition}
\begin{proof}
By perfection, no nonzero quadratic form vanishes on every shortest vector.
Applying this to the split form gives a shortest $v$ of nonzero integral
spin, so $\Delta_1(L)\ge\abs{s(v)}\ge1$. At gap one, equality in
$\abs{\langle v,Jv\rangle}\le\|v\|^2$ gives $Jv=\pm v$. Hence
$v\in L^*$ and $\|v\|^2=2$, so reflection in $v^\perp$ preserves $L$:
it sends $x$ to $x-\langle x,v\rangle v$. The converse follows from
\ResultRef{lem:mirror-gap}.
\end{proof}

At a Euclidean packing maximum, eutaxy gives $\sum_v a_v vv^T=I$ on
the shortest shell, with $a_v>0$. Thus $2\sum_v a_v s(v)=\tr J=0$.
Perfection gives a nonzero spin, so both signs occur. At gap one the
two signs give normals in opposite eigenspaces of $J$, hence perpendicular mirrors.

\begin{corollary}[Perfect shapes through charge five]\label{cor:perfect-shape-charge-five}
Up to similarity, the only Euclidean perfect lattices in even ranks
through ten admitting a Narain structure are $E_8$ and $D_{10}^+$.
\end{corollary}
\begin{proof}
\ResultRef{prop:perfect-mirror} requires gap at least one.
Table~\ref{tab:low-charge-gap-optima} therefore excludes charges one through
three. In rank eight, $L^*=JL$ gives covolume one, so the squared minimum
at least two forces Hermite equality and the shape $E_8$
\cite[Theorem~11.7]{CohnKumarLeech}.
At charge five, \ResultPair{thm:c5-global-gap}{thm:c5-unique-optimizer}
force the diagonal $D_5$ gluing. In $L(D_c)$ the two coordinate blocks
are either both integral or both half-integral. Subtract the common
all-half vector in the latter case. The condition $x-y\in D_c$ then says
that the total coordinate sum is even. Thus $L(D_c)=D_{2c}^+$, giving
$D_8^+=E_8$ for $c=4$ and $D_{10}^+$ for $c=5$. Their shortest shells contain the full-rank
$D_{2c}$ roots, which imply perfection (\ResultRef{lem:dn-root-shell}).
\end{proof}

Thus $E_8$ is the only one of Riener's $2{,}408$ rank-eight Euclidean
extreme shapes admitting a Narain structure \cite{RienerExtremeEight}.

\begin{corollary}[Spherical designs in Narain shells]\label{cor:c7-not-strongly-perfect}
If a nonzero shell of squared radius $\mu$ in a rank-$n$ Narain lattice
is a spherical $4$-design with $N$ vectors, then
\[
 \mu^2\ge \frac{n+2}{3}+\frac{4n}{N}.
\]
In particular, no charge-seven Narain lattice is strongly perfect.
\end{corollary}
\begin{proof}
Use the moment argument of \cite[Lemma~2.9]{NebeVenkov14}, retaining
the two terms from each antipodal pair. For independent uniform shell
vectors $x,v$, put $t=\langle x,Jv\rangle$ and $q=\langle v,Jv\rangle$.
Since $Jv\in L^*$, $t$ is integral and $t^4-t^2\ge0$.
When $x=\pm v$, evenness of $q$ gives $t^4-t^2\ge3q^2$.
These two choices have conditional probability $2/N$. Thus the design
moments give
\[
 \frac{\mu^2}{n}\left(\frac{3\mu^2}{n+2}-1\right)
 =\mathbb E(t^4-t^2)\ge\frac{6}{N}\mathbb E(q^2)
 =\frac{12\mu^2}{N(n+2)},
\]
where the last equality uses $\tr J=0$ and $J^2=I$. Rearranging gives the bound.
In rank fourteen, Nebe and Venkov prove that every dual strongly perfect
lattice satisfies $m(L)m(L^*)=16/3$ \cite[Theorem~4.1]{NebeVenkov14}.
Since $L^*=JL$ is isometric to $L$, strong perfection would therefore
give $m(L)^2=16/3$, contradicting the strict bound on its shortest shell.
\end{proof}

\subsection{Computing the scalar optimum and bounding it at charge 24}
\begin{proposition}[Computing the optimal scalar gap]\label{prop:effective-scalar-optimum}
Given $c\ge1$, one can compute the optimal scalar gap $S(c)$ and one
maximizing pair $(G,K)$, with $S(c)$ and the entries of $G$ real
algebraic. For each of finitely many integral split forms $K$, one can
also compute the semialgebraic set of maximizing metrics $G$ in its
compact region \eqref{eq:finite-reduced-box}. Together
these sets represent every maximizer up to compatible isometry, and a
finite list of integral basis changes tests equivalence of representatives.
\end{proposition}
\begin{proof}
Since $(G,K)=(I,K_0)$ in the integral hyperbolic basis has scalar gap $1/2$, it suffices to consider
$\Delta_{\mathrm{sc}}\ge1/2$. A nonzero vector of spin zero has energy at least
$\Delta_{\mathrm{sc}}$ by definition. A vector of nonzero spin has energy at least
$\abs{s(v)}\ge1$, since spin is integral (Section~\ref{sec:energy-spin-convention}).
Thus every nonzero vector has squared length $\|v\|^2=2\Delta(v)\ge1$.
Use \ResultRef{lem:finite-reduction} with $\delta=1$ to enumerate the
bounded integral symmetric matrices $K$. Retain those with even diagonal,
$|\det K|=1$, and signature $(c,c)$, and discard any for which the compact
region \eqref{eq:finite-reduced-box} is empty.

The null vectors are the integral solutions of $z^tKz=0$, independently
of $G$. Enumeration finds a nonzero solution $w$ because $K$ has a
standard split basis (Section~\ref{sec:lattice-bases}). Since $aI\le G\le LI$, any
vector with $a\|z\|^2>L\|w\|^2$ is longer than $w$ for every $G$ in the set.
Hence
\[
  2\Delta_{\mathrm{sc}}(G)=\min_{z\in F} z^tGz,\qquad
  F=\{0\ne z\in\Z^{2c}: z^tKz=0,\ a\|z\|^2\le L\|w\|^2\}.
\]

This finite minimum is continuous, so the maximum is attained.
Quantifier elimination computes the largest $t$ for which some $G$ in
one of the sets satisfies $z^tGz\ge2t$ for every $z\in F$.
This value is $S(c)$, and algebraic sampling gives a maximizing $G$
\cite[Theorems~2.16 and~2.27]{BasuSurvey}. At $t=S(c)$ the same inequalities cut out the maximizing set for each
$K$. To compare two representatives, test $U^tGU=G'$ and $U^tKU=K'$
for integral unimodular $U$. Each column $u_j$ of an isometry satisfies
$a\|u_j\|^2\le G'_{jj}\le L$, so the list of basis changes is finite.
\end{proof}

\begin{corollary}[Strict scalar bound at charge twenty-four]\label{cor:scalar-leech-strict}
The optimal scalar gap satisfies $4\le S(24)<8$.
\end{corollary}
\begin{proof}
The diagonal gluing of the Leech lattice $\Lambda$ has scalar gap four
by \eqref{eq:diagonal-gluing-gaps}. The rank-$24$ Hermite bound is four,
with equality only for $\Lambda$ up to similarity
\cite[Theorem~9.3]{CohnKumarLeech}. Applying it to a lattice and its dual
gives the same bound and equality class for $\gamma'_{24}$, since
$\Lambda$ is self-dual. Thus \ResultRef{thm:berge-martinet-narain} gives
$S(24)\le8$. By \ResultRef{prop:effective-scalar-optimum} the maximum is
attained, so it suffices to rule out a lattice of scalar gap eight.

Suppose such a lattice exists. By equality in \ResultRef{thm:berge-martinet-narain},
every least-covolume maximal isotropic sublattice $I$ has dual similar to
$\Lambda$ with squared minimum one, hence $I^*\cong\Lambda/2$.
Exchange along a dual unit vector preserves covolume by \eqref{eq:null-bm-swap},
so the exchanged sublattice has the same dual shape and scale.
Both duals therefore have squared lengths in $\tfrac12\Z$.
By \eqref{eq:isotropic-height-one}, each shortest pair $\{\pm x\}$ of
$\Lambda$ acquires a sign from the exchange congruence for $x/2$.
Skewness gives $\langle x,y\rangle/2\in\Z$ for pairs of the same sign.
Modulo two, each sign class thus spans a totally isotropic subspace.
Even unimodularity makes the pairing symplectic, so each such subspace
has dimension at most twelve. Distinct shortest
pairs have distinct residues, since otherwise their half-sum and
half-difference would be nonzero lattice vectors of total squared length
four. The two subspaces therefore cannot contain all $98{,}280$ shortest
pairs \cite[p.~1022]{CohnKumarLeech}, since together they have at most
$2\cdot2^{12}$ residues.
\end{proof}

Table~\ref{tab:low-charge-gap-optima} uses rank $2c$ of Table~\ref{tab:fourier-census-bounds}
for spectral upper bounds derived from the Berg\'e--Martinet constant and
rank $c$ for the corresponding scalar upper bounds (\S\ref{sec:global-null-bounds}).
\newcommand{\DeclareFourierCutoff}[2]{\expandafter\gdef\csname FourierCutoff#1\endcsname{#2}}
\newcommand{\FourierCutoff}[1]{\csname FourierCutoff#1\endcsname}
\ExplSyntaxOn
\cs_new:Npn \bm_print_scaled:nn #1#2
  {
    \int_div_truncate:nn {#1}{#2}.
    \exp_args:Ne \tl_tail:n {\int_eval:n {#2 + \int_mod:nn {#1}{#2}}}
  }
\newcommand{\SpectralCutoff}[1]
  {\bm_print_scaled:nn {\fp_eval:n {ceil(10000*\FourierCutoff{#1}/(4*3.14159265358))}}{10000}}
\newcommand{\ScalarCutoff}[2]
  {\bm_print_scaled:nn {\fp_eval:n {ceil(#2*\FourierCutoff{#1}^2/(8*3.14159265358^2))}}{#2}}
\ExplSyntaxOff
\DeclareFourierCutoff{14}{16.60888318}
\DeclareFourierCutoff{15}{17.42192213}
\DeclareFourierCutoff{16}{18.12310901}
\DeclareFourierCutoff{17}{19.08704897}
\DeclareFourierCutoff{18}{19.93496708}
\DeclareFourierCutoff{19}{20.74787453}
\DeclareFourierCutoff{20}{21.5696067}
\DeclareFourierCutoff{21}{22.46011864}
\DeclareFourierCutoff{22}{23.37260564}
\DeclareFourierCutoff{23}{24.24777530}
\DeclareFourierCutoff{25}{25.7231}
\DeclareFourierCutoff{26}{26.32923292}
\DeclareFourierCutoff{27}{26.96803}
\DeclareFourierCutoff{28}{27.61808}
\DeclareFourierCutoff{29}{28.31018}
\DeclareFourierCutoff{30}{29.01088}
\DeclareFourierCutoff{31}{29.76015}
\DeclareFourierCutoff{32}{30.4834536}
\DeclareFourierCutoff{33}{31.3316}
\DeclareFourierCutoff{34}{32.1171}
\DeclareFourierCutoff{35}{32.8821}
\DeclareFourierCutoff{36}{33.69276}
\DeclareFourierCutoff{37}{34.3281}
\DeclareFourierCutoff{38}{34.983785}
\DeclareFourierCutoff{39}{35.6702}
\DeclareFourierCutoff{40}{36.40944}
\DeclareFourierCutoff{41}{37.21855}
\DeclareFourierCutoff{42}{38.154835}
\DeclareFourierCutoff{43}{38.95731}
\DeclareFourierCutoff{44}{39.66875}
\DeclareFourierCutoff{45}{40.29355}
\DeclareFourierCutoff{46}{40.90516}
\DeclareFourierCutoff{47}{41.53521}
\DeclareFourierCutoff{48}{42.18749}

\begin{table}[H]
\centering\small
\caption{Values and bounds for the optimal Narain gaps for current-algebra primaries at charges $1$--$24$}
\label{tab:low-charge-gap-optima}
\smallskip
\renewcommand{\arraystretch}{1.04}
\begin{tabular*}{\linewidth}{@{}p{.045\linewidth}@{}p{.27\linewidth}@{}p{.225\linewidth}@{}>{\raggedright\arraybackslash}p{.46\linewidth}@{}}
\toprule
$c$ & Spectral gap $M(c)$ & Scalar gap $S(c)$ & Lower-bound source ($M$ / $S$)\\
\midrule
1 & $1/2$ & $1/2$ & Square lattice (\ResultRef{thm:c1-elementary})\\
2 & $2/3$ & $2/3$ & $L(A_2)$ \cite{Original2020}, \eqref{eq:diagonal-gluing-gaps}\\
3 & $3/4$ & $3/4$ & $L(A_3)$ \cite[Table~1]{AJCHT}, \eqref{eq:diagonal-gluing-gaps}\\
4 & $1$ & $1$ & $L(D_4)$ \cite[Table~1]{AJCHT}, \eqref{eq:diagonal-gluing-gaps}\\
5 & $1$ & $1$ & $L(D_5)$ \cite[Table~1]{AJCHT}, \eqref{eq:diagonal-gluing-gaps}\\
\addlinespace
6 & $2/\sqrt3$ & $4/3$ & Coxeter--Todd \cite{AJCHT} / $L(E_6)$ (\ResultRef{prop:scalar-gap-six-seven})\\
7 & $\bigl[2/\sqrt3,\,\FourierCutoff{14}/(4\pi)\bigr)$ & $3/2$ & Septacode \cite[\S6.2]{DymarskySharon} / $L(E_7)$ (\ResultRef{prop:scalar-gap-six-seven})\\
8 & $\bigl[\sqrt2,\,\SpectralCutoff{16}\bigr)$ & $2$ & Barnes--Wall \cite{AJCHT} / $L(E_8)$ (\ResultRef{prop:scalar-gap-six-seven})\\
\addlinespace
9 & $\bigl(1,\,1.5838\bigr)$ & $(1,\,1058/625]$ & \ResultRef{cor:reflection-free-gap-optimizers}\\
10 & $(g_{10},\,1.7125)$ & $(g_{10},\,u_{10}^2/2)$ & Deformed $L(D_5)^2$ (\hyperref[par:doubled-five]{\S\ref*{subsec:charge-addition}})\\
11 & $\bigl(1,\,1.835\bigr)$ & $(1,\,u_{11}^2/2)$ & \ResultRef{cor:reflection-free-gap-optimizers}\\
12 & $[4/\sqrt5,\,1.9638)$ & $[4/\sqrt5,\,8/3]$ & Golden lattice \cite{NebeGolden} (\ResultRef{prop:c12-golden-lower})\\
\addlinespace
13 & $(1.5013,\,2.083996)$ & $(1.5013,\,\tfrac12(4/\sqrt3)^{24/11})$ & Quinary cyclic lattice (\hyperref[par:gluing-lower-bounds]{\S\ref*{subsec:explicit-gap-lattices}})\\
14 & $(4/3,\,\SpectralCutoff{28})$ & $(3/2,\,\ScalarCutoff{14}{10000})$ & Doubling charge $7$ / $7+7$ (\ResultRef{prop:strict-gap-addition})\\
15 & $[3/2,\,\SpectralCutoff{30})$ & $(3/2,\,\ScalarCutoff{15}{10000})$ & $L(\Lambda_{15})$ \cite{MartinetLeechSections}, \eqref{eq:diagonal-gluing-gaps} / $7+8$ (\ResultRef{prop:strict-gap-addition})\\
16 & $[2,\,\SpectralCutoff{32})$ & $[2,\,\ScalarCutoff{16}{10000})$ & $L(\Lambda_{16})$ \cite{MartinetLeechSections}, \eqref{eq:diagonal-gluing-gaps}\\
17 & $(1.6524,\,\SpectralCutoff{34})$ & $(1.6524,\,\ScalarCutoff{17}{10000})$ & Deformed $L(L_{17d})$ \cite{MartinetLeechSections} (\hyperref[par:oriented-lower-bounds]{\S\ref*{subsec:explicit-gap-lattices}})\\
18 & $[2,\,\SpectralCutoff{36})$ & $[2,\,\ScalarCutoff{18}{100000})$ & $L(K'_{18})$ \cite{MartinetLeechSections}, \eqref{eq:diagonal-gluing-gaps}\\
19 & $(1.8423,\,\SpectralCutoff{38})$ & $(1.8423,\,\ScalarCutoff{19}{10000})$ & Cyclic lattice modulo four (\hyperref[par:gluing-lower-bounds]{\S\ref*{subsec:explicit-gap-lattices}})\\
20 & $[2,\,\SpectralCutoff{40})$ & $[2,\,\ScalarCutoff{20}{10000})$ & $L(\Lambda_{20})$ \cite{MartinetLeechSections}, \eqref{eq:diagonal-gluing-gaps}\\
21 & $[3/\sqrt2,\,\SpectralCutoff{42})$ & $[9/4,\,\ScalarCutoff{21}{10000})$ & Deformation (\ResultRef{prop:explicit-metric-bounds}) / $L(K'_{21})$ \cite{MartinetLeechSections}\\
22 & $(2000/\sqrt{847119},\,\SpectralCutoff{44})$ & $[8/3,\,\ScalarCutoff{22}{10000})$ & Deformation (\hyperref[par:oriented-lower-bounds]{\S\ref*{subsec:explicit-gap-lattices}}) / $L(\Lambda_{22})$ \cite{MartinetLeechSections}\\
23 & $(15/(2\sqrt{11}),\,\SpectralCutoff{46})$ & $[3,\,\ScalarCutoff{23}{10000})$ & Deformation (\hyperref[par:oriented-lower-bounds]{\S\ref*{subsec:explicit-gap-lattices}}) / $L(\Lambda_{23})$ \cite{MartinetLeechSections}\\
24 & $[3,\,\SpectralCutoff{48})$ & $[4,\,8)$ & $P_{48n}$ \cite{NebeRankFortyEight} (\ResultRef{prop:rank48-narain}) / $L(\Lambda_{24})$ \eqref{eq:diagonal-gluing-gaps}\\
\bottomrule
\end{tabular*}\par\smallskip
\begin{minipage}{\linewidth}\footnotesize
Decimal endpoints are rounded outward. Here $g_{10}=4655/\sqrt{14045904}$,
and $u_{10},u_{11}$ are the rank-ten and rank-eleven upper endpoints in
Table~\ref{tab:fourier-census-bounds}. A single source supplies both lower
bounds unless two are separated by a slash. Undeformed gluings use
\eqref{eq:diagonal-gluing-gaps}; $\Lambda_{23}=\Lambda_{24}\cap v^\perp$ for
a shortest Leech vector $v$.

\smallskip
\textit{Spectral upper bounds.}
At $c=1$--$5$ use $M(c)\le S(c)$ (also \ResultRef{thm:c5-global-gap} at $c=5$);
at $c=6$ use the rank-twelve Hermite bound \cite[Thm.~17]{GeraudStewartNaccache2026};
at $c=9$--$13$ use integral spin (\ResultRef{prop:c6-spinning-bound}).
All remaining rows use the rank-$2c$ Fourier bound (\ResultRef{cor:refined-dual-bounds}).

\smallskip
\textit{Scalar upper bounds.}
For $c=1$--$5$ and $9$--$23$ apply \ResultRef{thm:berge-martinet-narain}
to rank $c$ of Table~\ref{tab:fourier-census-bounds}, which credits the individual bounds.
Charges $6$--$8$ use \ResultRef{prop:scalar-gap-six-seven}, and charge $24$
uses \ResultRef{cor:scalar-leech-strict}.
\end{minipage}
\end{table}

Martinet recorded $\gamma'_9<2$ \cite[\S4.2, after Problem~4.4]{MartinetProblems},
so \ResultRef{thm:berge-martinet-narain} gives the first decrease,
$S(9)<S(8)=2$. The census sharpens this to $S(9)\le1058/625$
(\ResultRef{prop:dual-gap-nine}).

\section{Fourier and census bounds for the Berg\'e--Martinet constant}
\label{sec:seven-global-bound}
Martinet's Problem~4.4 concerns improvements to the Hermite bound on $\gamma'_n$
\cite[\S4.2, Problem~4.4]{MartinetProblems}. The Cohn--Elkies linear programming bound applies to all Euclidean sphere
packings. Its radial auxiliary function $h$ satisfies $h(v)\le0$ beyond
the separation radius and $\widehat h\ge0$ everywhere
\cite[Theorem~3.2]{CohnElkies2003}. With $h(0)=\widehat h(0)=1$, the
difference $f=h-\widehat h$ satisfies $\widehat f=-f$, $f(0)=0$, and the
same sign condition beyond that radius. Hartman, Maz\'a\v c, and Rastelli
identified the radial Fourier eigenfunction problem in dimension $2c$ with
the spinless $\mathrm U(1)^c$ modular bootstrap \cite{HartmanMazacRastelli}.
Afkhami-Jeddi, Cohn, Hartman, de Laat, and Tajdini studied this problem
numerically and discuss Cohn and Elkies's conjecture that an optimal
eigenfunction lifts to a packing auxiliary function at the same radius
\cite[Sections~2.2--2.4]{AJCHdLT}.

\ResultRef{prop:dual-profile-bounds} uses shell counts from both lattices of a dual pair and recovers every strict bound of the parity criterion (\ResultRef{prop:radial-berge-martinet}) in ranks $n\ge2$.

\subsection{Fourier bounds from parity classes}
Our starting point is Cohn and Elkies's isodual-lattice argument
\cite[Proposition~7.1]{CohnElkies2003}. A radial function with
$\widehat f=-f$ sums to zero on an isodual lattice. For a general dual
pair $L,L^*$, Poisson summation prevents both sums from being negative.
We choose $f(0)<0$ so that the origin can offset positive values of $f$
at squared lengths between the proposed minimum $d$ and $4d$.
To bound their sum in each nonzero class modulo $2L$, we use Zubrilina's count of short pairs \cite[\S2, (6)--(8)]{Zubrilina2026}
based on Martinet's inequality \cite[Theorem~1.3]{MartinetModTwo}.

\begin{theorem}[Fourier bound for the Bergé--Martinet constant]\label{prop:radial-berge-martinet}
Fix $d>0$. Let $f$ be a real Schwartz function on $\R^n$ with
$\widehat f=-f$ and $f(v)\le0$ for $\|v\|^2\ge4d$.
Suppose that for every rank-$n$ lattice $L$ of squared minimum at least
$d$ and each nonzero coset $C$ of $2L$ in $L$,
\[
 \sum_{\{v,-v\}\subset C}\max\{f(v),0\}\le B,
\]
where each antipodal pair is counted once. Then
\begin{equation}\label{eq:parity-poisson-bound}
 f(0)+2(2^n-1)B<0\quad\Longrightarrow\quad\gamma'_n<d.
\end{equation}
\end{theorem}
\begin{proof}
Write $S(L)=\sum_{v\in L}f(v)$. If $L$ has squared minimum at least $d$,
the nonzero vectors in $2L$ have squared length at least $4d$.
Since $f(-v)=\widehat{\widehat f}(v)=f(v)$, the positive terms in each
of the $2^n-1$ other cosets sum to at most $2B$. Consequently
\[
 S(L)\le f(0)+2(2^n-1)B<0.
\]
If $\gamma'_n\ge d$, scale a maximizing lattice so that both $L$ and
$L^*$ have squared minimum $\gamma'_n$ \cite[\S3, after (3.1)]{BangertKatz2004}.
Both sums are then negative, contradicting Poisson summation
$S(L)=-S(L^*)/\covol(L)$.
\end{proof}

To bound $B$, \ResultRef{lem:monotone-parity-weight} counts pairs up to each length cutoff
in one parity class. \ResultRef{thm:weighted-parity-class} also constrains how many
pairs at different lengths can occur together.

If $x,y$ represent distinct antipodal pairs in the same coset of $2L$,
then $(x+y)/2$ and $(x-y)/2$ are nonzero lattice vectors, each of squared
length at least $d$. With $u=\|x\|^2/d$ and $v=\|y\|^2/d$, the parallelogram
identity gives
\[
 \frac{d}{2}(u+v)=\left\|\frac{x+y}{2}\right\|^2+
 \left\|\frac{x-y}{2}\right\|^2\ge 2d,
 \qquad\text{so }u+v\ge4.
\]
Expanding the two squared lengths separately bounds the inner product of the
unit directions $p_x,p_y$:
\[
 |\langle p_x,p_y\rangle|\le q(u,v),\qquad q(u,v)=\frac{u+v-4}{2\sqrt{uv}}.
\]
On $[1,4]^2$, $q$ increases in both variables:
its $u$-derivative has the sign of $u-v+4$.

\begin{lemma}[Cumulative count in a parity class]\label{lem:monotone-parity-weight}
Let $L$ have rank $n\ge2$ and squared minimum at least $d>0$.
In a nonzero coset of $2L$, let $N(t)$ count antipodal pairs of squared
length at most $td$. For $t<2$ we have $N(t)\le1$. For $2\le t\le4$,
put $r=1-2/t$. If $nr^2<1$, then
\[
 N(t)\le\left\lfloor\frac{n(1-r^2)}{1-nr^2}\right\rfloor .
\]
If the shortest pair has squared length $sd$, every other pair has
squared length at least $(4-s)d$. If $2\le t\le4$, $nr^2<1$, and $N(t)\ge2$, set
$a=(1-nr^2)/(n-1)$ and $b=(1-nq(s,t)^2)/(n-1)$. Then
\[
 N(t)-1\le\frac{1+a}{a+b^2}.
\]
\end{lemma}
\begin{proof}
The half-sum inequality $u+v\ge4$ gives the assertions about a short pair.
For $t\ge2$, distinct unit directions counted by $k=N(t)$ have absolute
inner product at most $q(t,t)=r$. The Welch bound
$k^2/n\le k+k(k-1)r^2$ gives the stated count
\cite[Theorem~1.3]{MartinetModTwo}, \cite{Welch1974},
\cite[\S2, (6)--(8)]{Zubrilina2026}.

For the refinement, associate to each unit direction $p$ the matrix
$P_p=(pp^t-I/n)/\sqrt{1-1/n}$ of Frobenius norm one. The bound $q(t,t)=r$
gives $\langle P_p,P_{p'}\rangle\le-a$ for distinct directions.
For the shortest direction, $q(s,t)$ gives the sharper bound $-b\le-a<0$.
The average of the other $m=N(t)-1$ matrices has squared norm at most
$[1-(m-1)a]/m$ and inner product at most $-b$ with the shortest direction's
matrix. Hence $b^2\le[1-(m-1)a]/m$ by Cauchy--Schwarz.
\end{proof}

\noindent\textit{A direct bound for $B$.} A nonincreasing majorant $H$ of the positive part of $f$ suffices if $H(u)=0$ for $u\ge 2n/(n-1)$. Below this cutoff the lemma counts
at most $n$ pairs. With $z=\min\{s,2\}$, the shortest contributes at most
$H(z)$ and each other pair at most $H(4-z)$. Thus one may take
$B=\sup_{1\le z\le2}[H(z)+(n-1)H(4-z)]$.

The next lemma extends the equal-length Welch bound by weighting each pair
according to its own length.

\begin{lemma}[Weighted count near squared length $2d$]\label{thm:weighted-parity-class}
Let $L$ be a rank-$n$ lattice of squared minimum at least $d>0$, with
$n\ge2$. In a nonzero class modulo $2L$, count each pair $\{v,-v\}$ once
and write $u=\|v\|^2/d$. Then
\[
 \sum_{1<u\le\sqrt8} W_n(u)\le n,\qquad
 W_n(u)=\max\left\{0,1-\frac{(n-1)(u-2)^2}{4(u-1)}\right\}.
\]
In ranks $n\ge12$ the bound holds over all $u>1$. Equality is possible
in every rank.
\end{lemma}
\begin{proof}
Take the pairs of positive weight with $1<u_i\le\sqrt8$, and let $p_i$
be their unit directions. Write $r_i=1-2/u_i$. The half-sum bound gives,
for $i\ne j$,
\[
 \langle p_i,p_j\rangle^2\le q(u_i,u_j)^2\le (r_i^2+r_j^2)/2,
\]
since the last inequality clears to $(u_i-u_j)^2(8-u_i u_j)\ge0$.

Apply the Welch bound with weights $b_i=(1-r_i^2)^{-1}$. For
$A=\sum_i b_i p_ip_i^t$ and $B=\tr A=\sum_i b_i$, expanding
$\tr(A^2)$ and using the pairwise bound gives
\[
 \frac{B^2}{n}\le\tr(A^2)
 \le B\sum_i b_i r_i^2+\sum_i b_i^2(1-r_i^2)
 =B\left(1+\sum_i b_i r_i^2\right).
\]
If $B>0$, division gives
$\sum_i W_n(u_i)=\sum_i b_i(1-nr_i^2)\le n$, as claimed.

For $n\ge12$ and $u\ge\sqrt8$ we have $1-2/u\ge1-1/\sqrt2>1/\sqrt n$,
so the remaining weights vanish. In $D_n$ with $d=2$, the $n$ pairs
$\{\pm2e_i\}$ each have weight one. They share a nonzero coset modulo
$2D_n$ because $e_i-e_j\in D_n$ and $e_i\notin D_n$, giving equality.
\end{proof}

To find the following certificates, we used linear programming to choose the
odd Laguerre coefficients of $f$ and an upper bound for $f$ on each length
interval. The search enforces these bounds at sampled radii and uses the
parity counts to bound the total contribution from one class.

\begin{corollary}[Fourier bounds in ranks thirteen through twenty-three]\label{thm:c7-spinning-bound}
For the values in the table, $\gamma'_n<C_n/(2\pi)$ and $S(n)<C_n^2/(8\pi^2)$.
\begin{center}
\small\setlength{\tabcolsep}{4.4pt}\renewcommand{\arraystretch}{1.25}
\begin{tabular}{@{}l*{11}{r}@{}}
\toprule
$n$ &13&14&15&16&17&18&19&20&21&22&23\\
$C_n$ &15.825&16.61&17.425&18.26&19.1037&19.958&20.77&21.59&22.49&23.43&24.34\\
\bottomrule
\end{tabular}
\end{center}
In even rank $M(n/2)<C_n/(4\pi)$.
\end{corollary}
\begin{proof}
All eleven certificates bound $B$ by counting pairs below successive length
cutoffs in each parity class as in \ResultRef{lem:monotone-parity-weight}.
In ranks $14$--$18$ the certificates also use the weighted count of
\ResultRef{thm:weighted-parity-class}. At $d=C_n/(2\pi)$ the certificates verify the tail sign and
$f(0)+2(2^n-1)B<0$ for their Fourier-odd tests, so
\ResultRef{prop:radial-berge-martinet} gives $\gamma'_n<d$ and the gap
bounds follow from \ResultRef{thm:berge-martinet-narain} and $L^*=JL$.
\end{proof}

Scale the rank-$16$ test and its interval heights together so that
$f(0)=-2(2^{16}-1)$. The required budget is then $B<1$. With these
heights fixed,
\ResultRef{lem:monotone-parity-weight} alone gives $B\approx1.023325$.
Adding \ResultRef{thm:weighted-parity-class} lowers this to $B\approx0.998929$,
which satisfies the strict inequality in \ResultRef{prop:radial-berge-martinet}.

\newcommand{\RankNineCensus}{Martinet observed that $\gamma'_9<2$ and asked for an explicit upper bound
below two \cite[\S4.2, discussion after Problem~4.4 and Problem~4.5]{MartinetProblems}.
At $d=2$, no radial Fourier test in \ResultRef{prop:radial-berge-martinet}
whose positive part is supported on squared lengths below six satisfies the criterion.
Indeed, write $p(s)=\max\{f(x),0\}$ for $\|x\|^2=s$ and let $B$ be a uniform
bound on its sum over antipodal pairs in a nonzero class modulo $2L$.
Scaling $D_9$ so that a root has squared length $s\ge2$ gives $p(s)\le B$.
For $s\ge4$, scale it instead so that the nine pairs $\{\pm2e_i\}$ have
squared length $s$. They lie in one nonzero class and the lattice minimum
is $s/2\ge2$, so $9p(s)\le B$.

By formal self-duality of $D_9^+$, its average pair sum of $f$ vanishes
\cite[\S VI]{CohnKumarSchuermann2009}. The integer differences below squared
length six have multiplicities $144$ at two and $2034$ at four.
The half-integral differences contribute $256$ at $9/4$ and $2304$ at
$17/4$ after averaging. Thus
\[
 -f(0)\le 400B+4338B/9=882B,
\]
whereas \ResultRef{prop:radial-berge-martinet} requires
$-f(0)>2(2^9-1)B=1022B$.

\begin{proposition}[A census bound in rank nine]\label{prop:dual-gap-nine}
The rank-nine Berg\'e--Martinet constant and the scalar gap satisfy
\[
             \gamma'_9\le\frac{46}{25},\qquad S(9)\le\frac{1058}{625}.
\]
\end{proposition}
\begin{proof}
Suppose a dual pair has minimum product greater than $g=46/25$.
Choose the member with larger Hermite invariant and scale its Gram
matrix $Q$ so that $m(Q)=4$. Its dual has Gram matrix $X=Q^{-1}$,
so the product of the two shortest lengths is $2\sqrt{m(X)}>g$.
Hence $m(X)>g^2/4$. The same product is the geometric mean of the two
Hermite invariants, so the larger one, $4/(\det Q)^{1/9}$, also exceeds
$g$. Thus $\det Q<(4/g)^9$. Write $v=g^2/4$ and $T=(4/g)^9$ for these
two thresholds.

By the census reduction there is a perfect form $P$ of minimum four
with $\tr(XP)\le9$ \cite[Prop.~7]{GeraudStewartNaccache2026}.
For any positive definite $B$ with $\tr(XB)\le9$, AM--GM on the
eigenvalues of $X^{1/2}BX^{1/2}$ gives $\det B\le\det Q<T$.
In particular $\det P<T$. In the rank-nine classification
\cite{DutourSikiricVanWoerden2025}, choose an integral basis in which $P=4G/m(G)$ for the catalog representative $G$, transforming $Q$ by the same congruence and $X=Q^{-1}$ contragrediently. The census screens $P_0=4G/\min_i G_{ii}\preceq P$,
so $\det P_0<T=(50/23)^9$, below the rank-eleven screening cutoff $1136.02\ldots$.
Thus the published list includes every possible case
\cite[\S\S6.1--6.2]{GeraudStewartNaccache2026}.

Our finite check excludes all but three forms by determinant witnesses.
Starting from $P_0$, add nonnegative multiples of $vP_0-9zz^T$ for
nonzero integral $z$. Each addition can only decrease the trace against
$X$, since $X[z]>v$ and $\tr(XP_0)\le9$. A positive definite result
with determinant at least $T$ therefore excludes the form.
The exceptions are the three distinguished forms of
\cite[\S\S5.4--5.5]{GeraudStewartNaccache2026}.
For $P_K$, the exact decomposition $P_K=\sum_{j=1}^{11}z_jz_j^T$ with
$0\ne z_j\in\mathbb Z^9$ gives $9\ge\tr(XP_K)\ge11m(X)>11v>9$.

For the simplex and laminated forms write $P=2C^TC$ and
$Y=C^{-T}QC^{-1}/2=\left(\begin{smallmatrix}A&b\\ b^T&t\end{smallmatrix}\right)$,
with $A$ of size eight. Each nonzero vector of $C\mathbb Z^9$ has
$Y$-squared length at least two. For the simplex form the nine contacts
$u_j=(h_j,\sqrt{10}/3)$ satisfy $\sum_j h_j=0$ and
$\sum_j h_jh_j^T=I_8$. For the laminated form the contacts are
$e_i\pm e_9$, $1\le i\le8$ \cite[\S5.5]{GeraudStewartNaccache2026}.
Thus the two forms require, respectively,
\[
 \sum_{j=1}^9 Y[u_j]=\tr A+10t\ge18,\qquad
 \sum_{i=1}^8\min_{\pm}Y[e_i\pm e_9]=\tr A+8t-2\|b\|_1\ge16.
\]
In these coordinates the constraints are $Y>0$, $\det P\det Y<T$,
$\tr(Y^{-1})\le9$, and $Y^{-1}[C^{-T}z]>2v$ for every nonzero integral $z$.
On this domain rational
interval bounds give upper bounds $17.964$ and $15.999881$ for these
sums, respectively.

This rules out a dual minimum product above $g$.
By \ResultRef{thm:berge-martinet-narain}, $S(9)\le g^2/2$.
\end{proof}

}
\subsection{Fourier bounds with shell counts}
Fix $d>0$ in rank $n\ge2$ and partition $[1,R)$ into intervals
$I_1,\ldots,I_k$, with $R>1$. Suppose $L$ and $L^*$ both have squared
minimum $d$. For $K=L,L^*$, let $N_i(K)$ count antipodal pairs
$\{x,-x\}$ in $K$ with $\|x\|^2/d\in I_i$. Their weighted average,
divided by the number of nonzero parity classes, is
\[
 m_i=\frac{N_i(L)+V^{-1}N_i(L^*)}{(1+V^{-1})(2^n-1)},
 \qquad V=\operatorname{covol}(L).
\]
Let $\mathcal P$ contain all such count vectors. Constraints on $\mathcal P$
incorporate information about both lattices into the Fourier bound.

\begin{theorem}[Fourier criterion with shell counts]\label{prop:dual-profile-bounds}
Let $f$ be a real radial Schwartz function on $\R^n$ with $\widehat f=-f$.
Choose $h_i$ so that $f(x)\le h_i$ when $\|x\|^2/d\in I_i$, and suppose
$f(x)\le0$ when $\|x\|^2/d\ge R$. Then
\[
 f(0)+2(2^n-1)\sup_{m\in\mathcal P}\sum_i h_i m_i<0
 \quad\Longrightarrow\quad \gamma'_n<d.
\]
For every $n\ge2$ and every cutoff $d$ certified by
\ResultRef{prop:radial-berge-martinet}, there exist a partition, interval
heights, and a set $\mathcal P$ containing all admissible count vectors for
which the radialized test satisfies the displayed strict inequality.

A lattice-sum inequality from a packing proof gives a bound on the joint shell counts of $L$ and $L^*$.
Suppose a radial Schwartz function $g$, a nonnegative radial function $b$,
and a constant $A$ satisfy
\[
 \sum_{x\in K}g(x)+\sum_{0\ne x\in K}b(x)\le A
 \qquad(K=L,L^*)
\]
for every rank-$n$ lattice $L$ for which both $L$ and its dual $L^*$ have squared minimum $d$.
If $\widehat g+b$ has lower bound $a_i$ on interval
$I_i$ in the variable $\|x\|^2/d$ and is nonnegative beyond the partition,
then every realizable count vector satisfies $2(2^n-1)\sum_i a_i m_i\le A-\widehat g(0)$.
\end{theorem}
\begin{proof}
Suppose $\gamma'_n\ge d$. The minimum product attains its maximum and tends
to zero along thin rectangular lattices. By continuity on the connected space
of lattice shapes, some lattice has product $d$. Rescale it so that it and
its dual both have squared minimum $d$. For this pair put
\[
 \mathcal A(h)=\frac{\sum_{x\in L}h(x)+V^{-1}\sum_{y\in L^*}h(y)}{1+V^{-1}}.
\]
Poisson summation gives $\mathcal A(h)=\mathcal A(\widehat h)$, so
$\mathcal A(f)=0$. Bounding $f$ on each interval and on the tail gives
$0\le f(0)+2(2^n-1)\sum_i h_im_i$, contradicting the strict hypothesis.

Given a test from \ResultRef{prop:radial-berge-martinet} at cutoff $d$,
average over rotations. Convexity of the positive part preserves its
parity bound $B$, and the tail remains nonpositive. Partition $[1,4)$ so the radial positive part varies by at most
$\varepsilon$ on each interval and use its suprema as heights $h_i$.
In either lattice $K$, the counted vectors have length below $2\sqrt d$.
They lie outside $2K$ and are distinct modulo $4K$, since their pairwise
distances are below $4\sqrt d$. There are thus at most $4^n$ of them, giving
\[
 2(2^n-1)\sum_i h_i m_i\le 2(2^n-1)B+4^n\varepsilon .
\]
Take this half-space as $\mathcal P$. For sufficiently small
$\varepsilon$, the strict inequality at the origin survives at the same $d$.

For the additional constraint, average the packing estimates with the
same weights and replace $\mathcal A(g)$ by $\mathcal A(\widehat g)$.
The origin contributes $\widehat g(0)$. On the remaining vectors
$\widehat g+b$ contributes at least $2(2^n-1)\sum_i a_i m_i$,
since each counted pair contributes twice and the tail is nonnegative.
\end{proof}

For example, take the rank-$18$ packing test at $C=2\pi d=\FourierCutoff{18}$,
with $b=0$ and $\widehat g(0)=1$. Write $m(I)$ for the sum of the $m_i$
over bins in $I$, in the variable $\|x\|^2/d$. The stored lower heights for
$2(2^{18}-1)\widehat g$ exceed $0.14$ on $[1.2,1.3)$ and $0.029$ on
$[1.3,1.4)$, and the transform is nonnegative elsewhere on $[1,\infty)$.
With the packing-density input $P=0.01020979021930188741773$ from
\cite{KravatskiyPackingBounds}, the preceding theorem gives
\[
 0.14\,m([1.2,1.3))+0.029\,m([1.3,1.4))
 \le P\,9!\,(8/C)^9-1 < 0.000116 .
\]
Indeed, the two packing densities have product $D^2$ for
$D=(C/8)^9/9!$ and are each at most $P$. Each is therefore at least
$D^2/P>0.01020$, above the density threshold $0.009904$ sufficient for
the packing test's spatial-sum bound $A=P/D$. The rank-$18$ computation
uses the unrounded lower bounds on all intervals.

\begin{corollary}[Certified shell-count bounds]\label{cor:refined-dual-bounds}
In ranks $14$ through $23$ and every rank from $25$ through $48$,
the Berg\'e--Martinet constant is strictly below the upper endpoint in
Table~\ref{tab:fourier-census-bounds}.
\end{corollary}
\begin{proof}
At each tabulated cutoff the shell-count certificates
verify the interval bounds, tail sign, and strict inequality of
\ResultRef{prop:dual-profile-bounds}, using parity counts alone in ranks
$14$, $15$, and $19$--$21$ and the additional packing estimates of
\cite{Zubrilina2026,KravatskiyPackingBounds} elsewhere.
\end{proof}

\paragraph{Finding the test functions.}
At each trial cutoff the shell constraints have the form $Am\le b$,
$m\ge0$. For interval heights $h$, any $y\ge0$ with $A^ty\ge h$ gives
$h^tm\le b^ty$. We minimize this last bound for the previous test, then
try linear combinations of earlier tests with $f(0)=-1$. Coefficients
summing to one preserve the normalization, and interval bounds for
both signs of each test allow signed combinations. If these fail, we fit
new odd Laguerre coefficients. Only the rationalized test, its verified
interval and tail bounds, and the strict inequality of
\ResultRef{prop:dual-profile-bounds} enter the proof.

\subsection{The rank-nine census}
Martinet observed that $\gamma'_9<2$ and asked for an explicit upper bound
below two \cite[\S4.2, discussion after Problem~4.4 and Problem~4.5]{MartinetProblems}.
At $d=2$, no radial Fourier test in \ResultRef{prop:radial-berge-martinet}
whose positive part is supported on squared lengths below six satisfies the criterion.
Indeed, write $p(s)=\max\{f(x),0\}$ for $\|x\|^2=s$ and let $B$ be a uniform
bound on its sum over antipodal pairs in a nonzero class modulo $2L$.
Scaling $D_9$ so that a root has squared length $s\ge2$ gives $p(s)\le B$.
For $s\ge4$, scale it instead so that the nine pairs $\{\pm2e_i\}$ have
squared length $s$. They lie in one nonzero class and the lattice minimum
is $s/2\ge2$, so $9p(s)\le B$.

By formal self-duality of $D_9^+$, its average pair sum of $f$ vanishes
\cite[\S VI]{CohnKumarSchuermann2009}. The integer differences below squared
length six have multiplicities $144$ at two and $2034$ at four.
The half-integral differences contribute $256$ at $9/4$ and $2304$ at
$17/4$ after averaging. Thus
\[
 -f(0)\le 400B+4338B/9=882B,
\]
whereas \ResultRef{prop:radial-berge-martinet} requires
$-f(0)>2(2^9-1)B=1022B$.

\begin{proposition}[A census bound in rank nine]\label{prop:dual-gap-nine}
The rank-nine Berg\'e--Martinet constant and the scalar gap satisfy
\[
             \gamma'_9\le\frac{46}{25},\qquad S(9)\le\frac{1058}{625}.
\]
\end{proposition}
\begin{proof}
Suppose a dual pair has minimum product greater than $g=46/25$.
Choose the member with larger Hermite invariant and scale its Gram
matrix $Q$ so that $m(Q)=4$. Its dual has Gram matrix $X=Q^{-1}$,
so the product of the two shortest lengths is $2\sqrt{m(X)}>g$.
Hence $m(X)>g^2/4$. The same product is the geometric mean of the two
Hermite invariants, so the larger one, $4/(\det Q)^{1/9}$, also exceeds
$g$. Thus $\det Q<(4/g)^9$. Write $v=g^2/4$ and $T=(4/g)^9$ for these
two thresholds.

By the census reduction there is a perfect form $P$ of minimum four
with $\tr(XP)\le9$ \cite[Prop.~7]{GeraudStewartNaccache2026}.
For any positive definite $B$ with $\tr(XB)\le9$, AM--GM on the
eigenvalues of $X^{1/2}BX^{1/2}$ gives $\det B\le\det Q<T$.
In particular $\det P<T$. In the rank-nine classification
\cite{DutourSikiricVanWoerden2025}, choose an integral basis in which $P=4G/m(G)$ for the catalog representative $G$, transforming $Q$ by the same congruence and $X=Q^{-1}$ contragrediently. The census screens $P_0=4G/\min_i G_{ii}\preceq P$,
so $\det P_0<T=(50/23)^9$, below the rank-eleven screening cutoff $1136.02\ldots$.
Thus the published list includes every possible case
\cite[\S\S6.1--6.2]{GeraudStewartNaccache2026}.

Our finite check excludes all but three forms by determinant witnesses.
Starting from $P_0$, add nonnegative multiples of $vP_0-9zz^T$ for
nonzero integral $z$. Each addition can only decrease the trace against
$X$, since $X[z]>v$ and $\tr(XP_0)\le9$. A positive definite result
with determinant at least $T$ therefore excludes the form.
The exceptions are the three distinguished forms of
\cite[\S\S5.4--5.5]{GeraudStewartNaccache2026}.
For $P_K$, the exact decomposition $P_K=\sum_{j=1}^{11}z_jz_j^T$ with
$0\ne z_j\in\mathbb Z^9$ gives $9\ge\tr(XP_K)\ge11m(X)>11v>9$.

For the simplex and laminated forms write $P=2C^TC$ and
$Y=C^{-T}QC^{-1}/2=\left(\begin{smallmatrix}A&b\\ b^T&t\end{smallmatrix}\right)$,
with $A$ of size eight. Each nonzero vector of $C\mathbb Z^9$ has
$Y$-squared length at least two. For the simplex form the nine contacts
$u_j=(h_j,\sqrt{10}/3)$ satisfy $\sum_j h_j=0$ and
$\sum_j h_jh_j^T=I_8$. For the laminated form the contacts are
$e_i\pm e_9$, $1\le i\le8$ \cite[\S5.5]{GeraudStewartNaccache2026}.
Thus the two forms require, respectively,
\[
 \sum_{j=1}^9 Y[u_j]=\tr A+10t\ge18,\qquad
 \sum_{i=1}^8\min_{\pm}Y[e_i\pm e_9]=\tr A+8t-2\|b\|_1\ge16.
\]
In these coordinates the constraints are $Y>0$, $\det P\det Y<T$,
$\tr(Y^{-1})\le9$, and $Y^{-1}[C^{-T}z]>2v$ for every nonzero integral $z$.
On this domain rational
interval bounds give upper bounds $17.964$ and $15.999881$ for these
sums, respectively.

This rules out a dual minimum product above $g$.
By \ResultRef{thm:berge-martinet-narain}, $S(9)\le g^2/2$.
\end{proof}

\subsection{Bounds by rank}
\begin{table}[H]
\centering\small
\caption{Values and bounds for the Berg\'e--Martinet constant through rank $48$}
\label{tab:fourier-census-bounds}
\smallskip
\renewcommand{\arraystretch}{1.14}
\setlength{\tabcolsep}{3pt}
\begin{tabular*}{\linewidth}{@{}l@{\extracolsep{\fill}}lll@{}}
\toprule
Rank $n$ & Value or bounds on $\gamma'_n$ & Lower-bound lattice & Source of upper bound\\
\midrule
1 & $1$ & $\Z=\Z^*$ & $(a\Z)^*=a^{-1}\Z$\\
2 & $2/\sqrt3$ & $A_2$ \cite[Table~14.5.1]{MartinetPerfect} & \cite[\S3]{SawataniWatanabeOkuda2010}\\
3 & $\sqrt{3/2}$ & $A_3$ \cite[Table~14.5.1]{MartinetPerfect} & \cite[\S3]{SawataniWatanabeOkuda2010}\\
4 & $\sqrt2$ & $D_4$ \cite[Table~14.5.1]{MartinetPerfect} & \cite[\S3]{SawataniWatanabeOkuda2010}\\
5 & $\sqrt2$ & $D_5$ \cite[\S14.5.C]{MartinetComplements} & \cite{PoorYuen2006}\\
6 & $\sqrt{8/3}$ & $E_6$ \cite[\S14.5.C]{MartinetComplements} & \cite{PoorYuen2006}\\
7 & $\sqrt3$ & $E_7$ \cite[\S14.5.C]{MartinetComplements} & \cite{PoorYuen2006}\\
8 & $2$ & $E_8=E_8^*$ \cite[Table~14.5.1]{MartinetPerfect} & Hermite \cite{Viazovska}\\
9 & $[4/\sqrt5,\,46/25]$ & $A_9^{(2)}$ \cite[\S14.5.C]{MartinetComplements} & \ResultRef{prop:dual-gap-nine}\\
10 & $[2,\,4/768^{1/10}-8\cdot10^{-44})$ & $D_{10}^+$ \cite[\S14.5.C]{MartinetComplements}, \ResultRef{cor:perfect-shape-charge-five} & \ResultRef{prop:hermite-trace}\\
11 & $[2,\,4/972^{1/11}-10^{-54})$ & $A_{11}^{(3)}$ \cite[\S14.5.C]{MartinetComplements} & \ResultRef{prop:hermite-trace}\\
12 & $4/\sqrt3$ & Coxeter--Todd \cite[\S14.5.C]{MartinetComplements} & Hermite \cite[Thm.~17]{GeraudStewartNaccache2026}\\
13 & $[\sqrt{24/5},\,(4/\sqrt3)^{12/11})$ & $Q_{13}(2)$ \cite[Table~I]{ConwaySloaneIsodual1994} & Mordell, \cite{KravatskiyPackingBounds}\\
14 & $[4/\sqrt3,\,\FourierCutoff{14}/(2\pi))$ & $Q_{14}$ \cite[\S14.5.C, p.~21]{MartinetComplements} & \ResultRef{cor:refined-dual-bounds}\\
15 & $[\sqrt6,\,\FourierCutoff{15}/(2\pi))$ & $\Lambda_{15}$ \cite{MartinetLeechSections} & \ResultRef{cor:refined-dual-bounds}\\
16 & $[2\sqrt2,\,\FourierCutoff{16}/(2\pi))$ & Barnes--Wall \cite{BachocDesigns2005} & \ResultRef{cor:refined-dual-bounds}\\
17 & $(\sqrt6,\,\FourierCutoff{17}/(2\pi))$ & $L'_{17}$ \cite[\S14.5.C, p.~21]{MartinetComplements} & \ResultRef{cor:refined-dual-bounds}\\
18 & $[2\sqrt2,\,\FourierCutoff{18}/(2\pi))$ & $K'_{18}$ \cite{MartinetLeechSections} & \ResultRef{cor:refined-dual-bounds}\\
19 & $(\sqrt{48/7},\,\FourierCutoff{19}/(2\pi))$ & $L'_{19}$ \cite[\S14.5.C, p.~21]{MartinetComplements} & \ResultRef{cor:refined-dual-bounds}\\
20 & $[8/\sqrt7,\,\FourierCutoff{20}/(2\pi))$ & Kleinian lattice \cite[\S14.5.C]{MartinetComplements} & \ResultRef{cor:refined-dual-bounds}\\
21 & $[3,\,\FourierCutoff{21}/(2\pi))$ & $K'_{21}$ \cite{MartinetLeechSections} & \ResultRef{cor:refined-dual-bounds}\\
22 & $[\sqrt{32/3},\,\FourierCutoff{22}/(2\pi))$ & $\Lambda_{22}$ \cite{MartinetLeechSections} & \ResultRef{cor:refined-dual-bounds}\\
23 & $[2\sqrt3,\,\FourierCutoff{23}/(2\pi))$ & $\Lambda_{23}$ \cite{MartinetLeechSections} & \ResultRef{cor:refined-dual-bounds}\\
24 & $4$ & Leech \cite[\S14.5.C]{MartinetComplements} & Hermite \cite{CohnKumarLeech}\\
\bottomrule
\end{tabular*}\par\smallskip
\begin{minipage}{\linewidth}\footnotesize
The rank-nine upper bound uses the
census of \cite{DutourSikiricVanWoerden2025} and the exclusions in \ResultRef{prop:dual-gap-nine}.
The rank-$10$--$13$ upper bounds use the Hermite constants of
\cite[Thms.~3, 14, 17]{GeraudStewartNaccache2026}, which rely on the rank-nine
classification and the global and local finite checks specified there and in
\cite{GeraudStewartNaccacheRankEleven}. Rank $13$ uses Mordell's inequality
applied to rank $12$.
\end{minipage}
\end{table}

\begin{table}[H]
\centering\small
Table~\ref{tab:fourier-census-bounds} (continued). Ranks $25$--$48$\par\smallskip
\renewcommand{\arraystretch}{1.12}
\begin{tabular*}{\linewidth}{@{}l@{\extracolsep{\fill}}ll@{}}
\toprule
Rank $n$ & Bounds on $\gamma'_n$ & Lower-bound lattice\\
\midrule
25 & $[3,\,\FourierCutoff{25}/(2\pi))$ & Section of the extremal $3$-modular lattice \cite[\S14.5.C]{MartinetComplements}\\
26 & $[2\sqrt3,\,\FourierCutoff{26}/(2\pi))$ & Extremal $3$-modular lattice \cite[\S14.5.C]{MartinetComplements}\\
27 & $[\sqrt{11},\,\FourierCutoff{27}/(2\pi))$ & Even sublattice of $O_{27a1}$ \cite[\S14.5.C]{MartinetComplements}\\
28 & $[8/\sqrt5,\,\FourierCutoff{28}/(2\pi))$ & \href{https://www.math.rwth-aachen.de/~Gabriele.Nebe/LATTICES/J2dim14.html}{Hall--Janko lattice} \cite[J2dim14]{NebeSloane}\\
29 & $[2\sqrt3,\,\FourierCutoff{29}/(2\pi))$ & Even sublattice of $O_{29}$ \cite[\S14.5.C]{MartinetComplements}\\
30 & $[2\sqrt3,\,\FourierCutoff{30}/(2\pi))$ & $3.U_4(3).2^2$ lattice \cite{NebeSloane}\\
31 & $[3\sqrt{6}/2,\,\FourierCutoff{31}/(2\pi))$ & Section of Bachoc's Hurwitzian lattice \cite[\S14.5.C]{MartinetComplements}\\
32 & $[3\sqrt2,\,\FourierCutoff{32}/(2\pi))$ & Quebbemann $Q_{32}$ \cite{NebeSloane}\\
33 & $[2\sqrt3,\,\FourierCutoff{33}/(2\pi))$ & Even sublattice of the $67$-neighbor \cite{NebeVenkovLongShadow}\\
34 & $[2\sqrt3,\,\FourierCutoff{34}/(2\pi))$ & Bachoc's Eisenstein lattice \cite{NebeSloane}\\
35 & $[3\sqrt{6}/2,\,\FourierCutoff{35}/(2\pi))$ & \hyperref[par:odd-section-bound]{Section} of Bachoc's Hurwitzian lattice \cite{NebeSloane}\\
36 & $[3\sqrt2,\,\FourierCutoff{36}/(2\pi))$ & Bachoc's Hurwitzian lattice \cite{NebeSloane}\\
37 & $[4,\,\FourierCutoff{37}/(2\pi))$ & Kubischta's Cayley lattice \cite{Kubischta37}\\
38 & $[4,\,\FourierCutoff{38}/(2\pi))$ & Gaborit's unimodular lattice \cite{NebeSloane}\\
39 & $[4,\,\FourierCutoff{39}/(2\pi))$ & Gulliver--Harada $GH_{39}$ \cite[GH39]{NebeSloane}\\
40 & $[8/\sqrt3,\,\FourierCutoff{40}/(2\pi))$ & Bachoc--Nebe $L_{40}$ \cite{NebeSloane}\\
41 & $[4,\,\FourierCutoff{41}/(2\pi))$ & Harada's unimodular lattice \cite[Har41]{NebeSloane}\\
42 & $[3\sqrt2,\,\FourierCutoff{42}/(2\pi))$ & Deformed $L(K'_{21})$ \cite{MartinetLeechSections}, \ResultRef{prop:explicit-metric-bounds}\\
43 & $[4,\,\FourierCutoff{43}/(2\pi))$ & Gaborit--Otmani $R_{43}$ \cite[R43]{NebeSloane}\\
44 & $(4000/\sqrt{847119},\,\FourierCutoff{44}/(2\pi))$ & Deformed $L(\Lambda_{22})$ \cite{MartinetLeechSections}, \hyperref[par:oriented-lower-bounds]{\S\ref*{subsec:explicit-gap-lattices}}\\
45 & $[\sqrt{21},\,\FourierCutoff{45}/(2\pi))$ & \hyperref[par:rank46-section]{$P_{48p}\cap(2\sqrt2 A_3^*)^\perp$} \cite{ChenAntipode}\\
46 & $[2\sqrt6,\,\FourierCutoff{46}/(2\pi))$ & $P_{48p}\cap(\sqrt3 A_2)^\perp$ \cite{ConwaySloaneAntipode} (\hyperref[par:rank46-section]{projection argument below})\\
47 & $[3\sqrt3,\,\FourierCutoff{47}/(2\pi))$ & $P_{48p}\cap(\sqrt3 A_1)^\perp$ \cite[Cor.~8]{ConwaySloaneLaminated}\\
48 & $[6,\,\FourierCutoff{48}/(2\pi))$ & $P_{48n}$ \cite{NebeRankFortyEight}, \ResultRef{prop:rank48-narain}\\
\bottomrule
\end{tabular*}

\par\smallskip
\begin{minipage}{\linewidth}\footnotesize
All upper endpoints follow from \ResultRef{cor:refined-dual-bounds}.
\end{minipage}
\end{table}

\begin{proposition}[Strict Berg\'e--Martinet bounds in ranks ten and eleven]\label{prop:hermite-trace}
The dual minimum products satisfy
\[
 \gamma'_{10}<\frac{4}{768^{1/10}}-8\cdot10^{-44},
 \qquad
 \gamma'_{11}<\frac{4}{972^{1/11}}-10^{-54}.
\]
\end{proposition}
\begin{proof}
At squared minimum four the least Gram determinant is $D=768$ in rank
$n=10$ and $D=972$ in rank $n=11$, so $\gamma_n=4/D^{1/n}$
\cite[Theorems~3 and~14]{GeraudStewartNaccache2026}, \cite{GeraudStewartNaccacheRankEleven}.
For a dual pair with minimum product $g$, scale its Gram matrices $Q,R$
in dual bases separately to minimum four. Then $QR=(16/g^2)I$.
Minimize $\operatorname{tr}(QR)$ first over $Q$ and then over $R$, each
time among forms of minimum at least four with the other matrix fixed.
Each linear minimum is attained at an extreme point, hence a perfect form:
the trace bounds the eigenvalues above and the determinant floor bounds
them away from zero. The resulting forms $P,S$ therefore satisfy
\[
 \frac{nD^{2/n}}8\le \frac{\operatorname{tr}(PS)}8\le \frac{2n}{g^2},
\]
where the first inequality is AM--GM on the eigenvalues of $P^{1/2}SP^{1/2}$.

The middle term has bounded denominator. Put $m=n(n+1)/2$ and let $b$ be
the absolute determinant of $m$ independent contact equations $P[v]=4$
in the variables $P_{ii},2P_{ij}$ ($i<j$).
Kravatskiy's \href{https://github.com/alexlegeartis/SpherePackings/blob/46bd543f0408f61d613f1ddb76ca729c1910b1ad/verifications/lattice/perfect_determinant_13/README.md#a-denominator-bound-for-an-optimal-lattice}{Hadamard estimate}
\cite{KravatskiyPackingBounds}, with $m$ contact dyads of norm four in
rank $n$, gives $b\le H=\lfloor4^m/(2^{(m-n)/2}D^{(n+1)/2})\rfloor$.
By Cramer's rule $bP$ has diagonal divisible by four and off-diagonal
entries divisible by two. Applying this also to $S$, and counting each
off-diagonal product twice in the trace, gives denominator at most $H^2$
for $\operatorname{tr}(PS)/8$. Since $nD^{2/n}/8$ is irrational in both
ranks, we may round it up to the next fraction $r/s$ of denominator at most
$H^2$. Applying $g^2\le 2ns/r$ with this rounding in each rank gives the stated inequalities.
\end{proof}

In rank twelve Coxeter--Todd attains the Hermite bound and gives
$2M(6)=\gamma'_{12}$ \cite[Theorem~17]{GeraudStewartNaccache2026}.
In rank thirteen, normalize the squared minimum to four. Mordell's inequality
gives $\det Q\ge(729/4)^{13/11}$ \cite[Remark~22]{GeraudStewartNaccache2026}.
A Hermite maximizer has rational Gram determinant by its independent rational
contact equations, so equality with this irrational floor is impossible. Hence
$\gamma'_{13}\le\gamma_{13}<(4/\sqrt3)^{12/11}$.
Kravatskiy gives an explicit rational improvement to the determinant floor
\cite{KravatskiyPackingBounds}. Independent Fourier
bounds give $S(13)<3.1718$ and $M(6)<1.21$
(\ResultRef{thm:c7-spinning-bound} and \ResultRef{prop:c6-spinning-bound}).

If $v_n$ is the unit-ball volume, a rank-$n$ packing density bound $U_n$ gives
$\gamma'_n\le\gamma_n\le4(U_n/v_n)^{2/n}$.
In every rank from $13$ through $23$, \ResultRef{thm:c7-spinning-bound}
improves on the bound converted from \cite[Table~1]{Zubrilina2026}.
Against the packing estimates of \cite{KravatskiyPackingBounds}, the Fourier
bound is stronger in ranks $14$, $15$, and $19$--$21$.
In ranks $16$--$18$, $22$, and $23$ these parity-only bounds are within
$0.74\%$ of the stronger packing estimates.

Each charge-$c$ construction in Table~\ref{tab:low-charge-gap-optima} also bounds $\gamma'_{2c}$ from below, since $\lambda_1(L)\lambda_1(JL)=2\Delta_1(L)$.

In ranks $17$ and $19$, Martinet's lattices attain the displayed lower
endpoints. Their dual shortest vectors span only twelve dimensions, so a
deformation increases the product \cite[\S14.5.C]{MartinetComplements}.
In rank $44$ the deformed gluing attains the endpoint, and a further deformation
increases it (\hyperref[par:oriented-lower-bounds]{\S\ref*{subsec:explicit-gap-lattices}}).

In rank $33$, the $67$-neighbor $K$ of $\mathbb Z^{33}$ in
\cite{NebeVenkovLongShadow} has squared minimum three and shadow minimum $17/4$.
Its even sublattice $K_0$ has squared minimum at least four, and
$K_0^*$ is the union of $K$ and its shadow, so $m(K_0^*)=3$.

An $N$-modular lattice of squared minimum $m$ gives $\gamma'_n\ge m/\sqrt N$.
\phantomsection\label{par:odd-section-bound}For the sections in
Table~\ref{tab:fourier-census-bounds}, let $K$ be the parent and let $U$
be spanned by a sublattice $A\subset K^*$. The section $S=K\cap U^\perp$
is the kernel on $K$ of the integral pairings with a basis of $A$.
It spans $U^\perp$ and is primitive, so every integral functional on $S$
extends to $K$.
Thus $S^*$ is the orthogonal projection of $K^*$ onto $U^\perp$.
Subtracting an element of $A$ from a lift bounds its component in $U$
by the covering radius $\rho(A)$. Pythagoras gives
\[
 m(S)\ge m(K),\qquad m(S^*)\ge m(K^*)-\rho(A)^2.
\]
For a hyperplane section with $A=\Z v$ and $v$ shortest in $K^*$,
$\rho(A)=\|v\|/2$, so the section has dual minimum product at least
$(\sqrt3/2)\lambda_1(K)\lambda_1(K^*)$.

\phantomsection\label{par:rank46-section}In ranks $45$--$47$, the parent
is the unimodular lattice $P_{48p}$ of squared minimum six, and $A$ is
the sublattice specified in the table.
In rank $45$, Chen et al.\ give the Gram matrix of $A=2\sqrt2 A_3^*$ \cite{ChenAntipode}.
Its squared covering radius is $5/2$: in the body-centered cubic model
of $A_3^*$ the Voronoi vertices are the signed permutations of $(1/2,1/4,0)$.
In ranks $46$ and $47$ the squared covering radii are $2$ and $3/2$.
The rank-$47$ product is exact for this section: in Conway and Sloane's
$\sqrt3 A_3\subset P_{48p}$, take $v=\sqrt3(e_1-e_2)$.
Then $\sqrt3(e_3-e_4)$ lies in $v^\perp$, and $\sqrt3(e_1-e_3)$
projects there with squared length $9/2$.

\subsection{Comparison of methods}
Let $B_n$ be the infimum of the squared-length thresholds $d$ certified by
\ResultRef{prop:radial-berge-martinet}. Let $R_n$ be the corresponding infimum
over real radial Schwartz functions with $\widehat f=-f$, $f(0)<0$, and
$f(x)\le0$ for $\|x\|^2\ge d$. Such a test has parity budget $B=0$.

\begin{theorem}[Comparison of Fourier bounds]\label{cor:dual-packing-lp}
If $b_n$ is the infimum of the Cohn--Elkies center-density bounds from radial Schwartz functions, then
\[
 \gamma'_n\le B_n\le R_n\le 4b_n^{2/n}.
\]
In ranks $12$, $16$, and $20$ the parity bound is strictly stronger than the
radial sign bound. In particular, $B_{12}<2.43538<\sqrt6\le R_{12}$ and
\[
 B_{16}\le\frac{18.26}{2\pi}<3\le R_{16},\qquad
 B_{20}\le\frac{21.59}{2\pi}<2\sqrt3\le R_{20}.
\]
All inequalities are equalities in ranks $8$ and $24$, with common values
$2$ and $4$, respectively.
\end{theorem}
\begin{proof}
The first two inequalities follow from \ResultRef{prop:radial-berge-martinet}.
For a radial Schwartz function $h$ with $\widehat h\ge0$ and
$\widehat h(0)>0$, put $k(x)=h(x/\sqrt d)$ and $f=k-\widehat k$.
Then $\widehat f=-f$ and
\[
 f(0)=h(0)-d^{n/2}\widehat h(0),\qquad f(x)\le h(x/\sqrt d).
\]
For a Cohn--Elkies packing function at unit separation, $h\le0$ outside
the unit ball and the center-density bound is $2^{-n}h(0)/\widehat h(0)$
\cite[Thm.~3.1]{CohnElkies2003}. Hence every $d>(h(0)/\widehat h(0))^{2/n}$
is a strict spinless cutoff. Taking infima gives $R_n\le 4b_n^{2/n}$.

If a tempered measure and its Fourier transform are both nonnegative,
have atoms at the origin, and have first nonzero radii $r,s$,
then $R_n\ge rs$. Indeed, rescale so both radii equal $\sqrt{rs}$.
A test at threshold $rs$ would have negative integral against both measures,
but the two integrals are opposites since $\widehat f=-f$.

For the level-$24$ measures of Cohn and Triantafillou, the product of
the first radii is $2\sqrt{TT'/24}$ \cite[Prop.~2.2 and \S6]{CohnTriantafillou}.
Their data give $(T,T')=(4,9),(6,9),(9,8)$ in ranks $12,16,20$, respectively
\cite{CohnTriantafillouData}.
Thus $R_{12}\ge\sqrt6$, $R_{16}\ge3$, and $R_{20}\ge2\sqrt3$.

For Zubrilina's packing witnesses at unit separation
\cite[Thm.~1 and Table~1]{Zubrilina2026}, the same construction bounds
the positive part of $f$ for $\|x\|\ge\sqrt d$ by the rescaled envelope
$G(\|x\|/\sqrt d)$, which vanishes for $\|x\|\ge2\sqrt d$.
Rescaling to minimum length at least one gives Zubrilina's bound
$\kappa$ for the sum over antipodal pairs in one nonzero parity class.
With $N=2^n-1$ and $U=(h(0)+2N\kappa)/\widehat h(0)$, this yields
\[
 f(0)+2N\kappa=(U-d^{n/2})\widehat h(0)<0\qquad(d>U^{2/n}).
\]
Thus $B_n\le U^{2/n}=4(P/v_n)^{2/n}$, where $P=v_nU/2^n$ is the
packing-density bound.

In ranks $12$, $16$, and $20$ the packing densities in
\cite[Table~1]{Zubrilina2026} give, rounding upward, $B_{12}<2.43538$,
$B_{16}<2.91551$, and $B_{20}<3.45460$. Thus the three strict separations
follow from those witnesses and the dual measures above.
\ResultRef{thm:c7-spinning-bound} improves the last two parity bounds to
$18.26/(2\pi)$ and $21.59/(2\pi)$, using the weighted count in rank $16$.
\ResultRef{cor:refined-dual-bounds} lowers both cutoffs further using
\ResultRef{prop:dual-profile-bounds}, with an additional packing constraint
in rank $16$ and parity constraints alone in rank $20$.
The $E_8$ and Leech lattices attain the sharp packing bounds in ranks
$8$ and $24$ \cite{Viazovska,CKMRV}, giving the equality cases.
\end{proof}

\par\addvspace{\bigskipamount}
\noindent\begin{minipage}{\linewidth}
\small
\textbf{Berg\'e--Martinet constant $\gamma'_n$.}
Arrows point to bounds at least as strong in every rank $n\ge2$.
The dashed converse asks whether $R_n=4b_n^{2/n}$.
Cohn and Elkies conjectured equality of the optimal radii in their
admissible-function formulation \cite[Conjecture~7.2]{CohnElkies2003};
here $R_n$ requires a strict sign at the origin.
\par\medskip
{\setlength{\tabcolsep}{0pt}
\begin{tabular*}{\linewidth}{@{\extracolsep{\fill}}ccccccc@{}}
Cohn--Elkies packing & $\longrightarrow$ & Spinless bootstrap &
$\longrightarrow$ & Lattice parity & $\longrightarrow$ & Dual-pair shell counts \\[2pt]
{\footnotesize $4b_n^{2/n}$ \cite{CohnElkies2003}} & $\dashleftarrow$ &
{\footnotesize $R_n$ \cite{HartmanMazacRastelli,AJCHdLT}} & &
{\footnotesize $B_n$, \ResultRef{prop:radial-berge-martinet}} & &
{\footnotesize \ResultRef{prop:dual-profile-bounds}}
\end{tabular*}}
\par\medskip
\noindent In rank $2c$, half of each bound is an upper bound on $M(c)$.
\end{minipage}\par\addvspace{\bigskipamount}

In rank $17$, compare cutoffs for $2\pi\gamma'_{17}$. The parity test of
\ResultRef{thm:c7-spinning-bound} gives $19.1037$, while converting the
packing density in \cite{KravatskiyPackingBounds} gives $19.0920866564\ldots$.
Using the packing inequality on both members of the dual pair constrains
their weighted shell counts by \ResultRef{prop:dual-profile-bounds} and
lowers the cutoff to $\FourierCutoff{17}$ (\ResultRef{cor:refined-dual-bounds}).
Even the converted packing cutoff is out of reach for parity tests of degree at most $71$
with the tail sign imposed from $2.38d$ or $2.5d$, by \ResultRef{prop:rank17-quadratures}. Whether unrestricted parity beats the converted packing bound remains open.

\begin{corollary}[Finite-degree parity bounds]\label{thm:parity-endpoint}\label{cor:all-parity-endpoints}
For $n\ge2$, let $B_{n,D}$ denote the parity threshold $B_n$ with tests
restricted to a Gaussian times a Laguerre polynomial of degree at most $D$,
with $\inf\varnothing=+\infty$. Then $B_{n,D}\downarrow B_n$ as
$D\to\infty$, and $B_{n,D}>B_n$ for every finite $D$.
\end{corollary}
\begin{proof}
For $d>B_n$, take an unrestricted test at a smaller cutoff. It still works at $d$:
the required tail starts later and fewer lattices enter the parity budget.
This strict test rules out the dual measure
of \ResultRef{lem:parity-endpoint-duality}: its integral would be negative
by the parity budget and zero by Fourier invariance. The lemma therefore
gives a finite-degree test at $d$, proving convergence.

If a fixed degree sufficed arbitrarily close to $B_n$, normalize the
coefficient vectors of such tests to unit norm and take a convergent
subsequence. Its limit $f$ is a nonzero polynomial times a Gaussian
and has the tail sign at $B_n$. It also satisfies the weak parity budget
there. Indeed, scaling a lattice and its selected pairs by
$\sqrt{d_j/B_n}$ preserves their parity class and takes the admissible
annulus at $B_n$ to the one at $d_j$. The budget for each such finite
collection passes to the limit. Against the endpoint measure of
\ResultRef{lem:parity-endpoint-duality}, the origin and parity terms
together have nonpositive integral, as does the tail. Their sum is zero
by Fourier invariance, so $f$ vanishes on the support of the tail measure.
That support has unbounded radii, whereas a nonzero polynomial in the
squared radius has only finitely many roots.
\end{proof}

\section{Spectral upper bounds from integral spin}\label{subsec:integral-spin-bounds}
The spinning bootstrap tests the squared left- and right-moving momenta $\Delta+s$ and $\Delta-s$, where $\Delta$ is the energy and $s\in\Z$ is the spin.
Write $U_{\rm spin}(c)$ for the infimum of the energy cutoffs $g$ in the
spinning-bootstrap criterion of Afkhami-Jeddi, Cohn, Hartman, and Tajdini
\cite[\S2.2]{AJCHT}. Its tests are real Schwartz functions $f$, radial in each
momentum block, with $\widehat f=-f$, $f(0)>0$, and $f\ge0$ at every
integral spin with $\Delta\ge g$. Averaging over block exchange preserves
these conditions. Thus $M(c)\le U_{\rm spin}(c)$.

\begin{corollary}[Spectral-gap bounds from the spinning bootstrap]\label{prop:c12-gap-interval}\label{prop:c6-spinning-bound}
At each listed charge the optimal Narain spectral gap satisfies $M(c)<g$.
\[
 \begin{array}{c|cccccccc}
 c&2&6&8&9&10&11&12&13\\ \hline
 g&27/40&1.21&1.4498&1.5838&1.7125&1.835&1.9638&2.083996
\end{array}
\]
\end{corollary}
\begin{proof}
For each cutoff $g$, the computational data give an odd-degree Laguerre
product expansion \cite[Eq.~(2.17)]{AJCHT} with $f(0)>0$ and certify
$f\ge0$ at every integral spin $s$ and energy $\Delta\ge\max\{g,|s|\}$
by exact polynomial sign checks.
On a Narain lattice of gap at least $g$, the vacuum would contribute
$f(0)>0$ and every other term would be nonnegative, whereas Poisson
summation gives zero. Applying this to a maximizing lattice
(\ResultRef{thm:finite-algebraic-maxima}) gives $M(c)<g$.
\end{proof}

Two sets of certificates improve on the order-$25$ spinning estimates of
\cite[Table~1 and data plotted in Figure~1]{AJCHT}: the integral-spin tests above at
charges $6,8,9,10,11,12,13$, and the shell-count bounds of
\ResultRef{cor:refined-dual-bounds} at charges $7,8$.

At charge two, the squared minima of $D_4$ and $D_4^*$ are two and one,
respectively, so their minimum product gives $\gamma'_4\ge\sqrt2$. The
spinning certificate therefore yields
\[
 M(2)=\frac23\le U_{\rm spin}(2)\le\frac{27}{40}
 <\frac1{\sqrt2}\le\frac{\gamma'_4}{2}\le\frac{B_4}{2}.
\]
The charge-two scalar-gap formula gives $S(2)=2/3$ \cite[Eq.~(3.57)]{BCFMP2021}.
The spectral and scalar gaps agree since every nonzero spin has energy
at least one.

At charges $6,8,10,12$ the certified cutoffs are below the spinless
floors $\sqrt{3/2},3/2,\sqrt3,2$ of \ResultRef{cor:dual-packing-lp}.
At charge $12$ the Leech lattice also gives the parity floor $B_{24}/2=2$.
At charge one the spinning threshold is $1/2$ \cite[\S3.2]{AJCHT},
whereas the triangular lattice gives $B_2/2\ge1/\sqrt3$.

\begin{theorem}[Dual measures for the spinning bootstrap]\label{thm:spinning-duality}
Fix $c\ge1$ and $g>0$, and let $X_g$ consist of momenta in
$\R^c\oplus\R^c$ of integral spin and energy at least $g$.
Exactly one of the following exists: a real block-radial Schwartz function
$f$ with $\widehat f=-f$, $f(0)>0$, and $f\ge0$ on $X_g$, or a positive
tempered block-radial measure $\mu=\widehat\mu=\delta_0+\nu$ with
$\nu\ge0$ supported on $X_g$. Either witness can be chosen invariant
under exchange of the two blocks. If $0<U_{\rm spin}(c)<\infty$, a dual
measure attains that gap.
\end{theorem}
\hyperref[app:spinning-spectra]{Appendix~\ref*{app:spinning-spectra}} proves the alternative by separating the Gaussian test functions and taking a limit of positive measures.

The same cutoffs also compare the strength of the bootstrap methods.
Each test in \ResultRef{prop:c6-spinning-bound} is feasible at its listed
$g$, so $U_{\rm spin}(c)\le g$ by definition. In fact $U_{\rm spin}(c)<g$:
equality would give a Fourier-invariant endpoint measure by
\ResultRef{thm:spinning-duality}. Its integral against the test is positive
from the vacuum contribution, but Fourier invariance and $\widehat f=-f$
force that integral to vanish.

Dymarsky and Kalloor constructed modular spectra with positive integral multiplicities that no Narain lattice realizes \cite{DymarskyKalloorFakeZ}. The explicit charge-ten measure of \ResultRef{prop:spinning-ten-obstruction} has
gap $4/3$, optimal within its coset family. Its $501$ spin-zero states at that energy exclude a lattice realization:
nonzero lattice vectors of a given energy and spin occur in pairs $\{v,-v\}$. Together with
\ResultRef{prop:c6-spinning-bound} this gives $4/3\le U_{\rm spin}(10)<137/80$.
At charge eight, modular spectra supported at half-integral energies have
gap at most one, which excludes a spin assignment for the level-four
Cohn--Triantafillou measure (\ResultRef{prop:charge-eight-spin-refinement}).

\begin{proposition}[Parity criterion with integral spin]\label{prop:parity-integral-spin}
Fix $g>0$, and apply the hypotheses of \ResultRef{prop:radial-berge-martinet}
with $n=2c$ and $d=2g$. Take $f$ radial in each chiral block, impose the
tail sign only at integral spin, and count only integral-spin pairs in
each nonzero parity class. Then $f(0)+2(2^{2c}-1)B<0$ implies $M(c)<g$.
The infimum of the resulting cutoffs is at most
$\min\{B_{2c}/2,U_{\rm spin}(c)\}$.
\end{proposition}
\begin{proof}
On a Narain lattice of gap at least $g$, every vector has integral spin,
so the parity estimate gives $\sum_{v\in L}f(v)<0$. But $L^*=JL$,
$f(Jv)=f(v)$, and $\widehat f=-f$, so Poisson summation gives zero.
Applying this to a maximizer proves the strict bound.
Every radial parity test still qualifies. The negative of a spinning
test qualifies with $B=0$, since every counted vector has energy at
least $g$.
\end{proof}
Whether the combined criterion strictly improves on both methods at any
charge remains open.

\par\addvspace{\bigskipamount}
\noindent\begin{minipage}{\linewidth}
\small
\textbf{Narain spectral gap $M(c)$.} Arrows point to bounds at least as
strong at every charge. The spinless bound is $R_{2c}/2$ with the
strict vacuum sign. Labels give charges of strict improvement.
The dashed converse is the same conjectural equality as in rank $n=2c$
in \ResultRef{cor:dual-packing-lp}, with both bounds divided by two
to express them in energy units.
\par\medskip
{\centering
\setlength{\unitlength}{1pt}
\begin{picture}(390,119)
\small
\put(60,108){\makebox(0,0){Cohn--Elkies packing \cite{CohnElkies2003}}}
\put(119,111){\vector(1,0){42}}
\multiput(122,105)(6,0){7}{\line(1,0){3}}
\put(122,105){\vector(-1,0){3}}
\put(229,108){\makebox(0,0){Spinless bootstrap \cite{HartmanMazacRastelli,AJCHdLT}}}
\put(213,100){\vector(-2,-1){58}}
\put(245,100){\vector(2,-1){58}}
\put(178,88){\makebox(0,0)[r]{\footnotesize $c=6,8,10$ (\ResultRef{cor:dual-packing-lp})}}
\put(280,88){\makebox(0,0)[l]{\footnotesize $c=1,2,6,8,10,12$}}
\put(146,57){\makebox(0,0){\shortstack{Radial Fourier with lattice parity\\[-1pt]{\footnotesize\ResultRef{prop:radial-berge-martinet}}}}}
\put(312,57){\makebox(0,0){Spinning bootstrap \cite{AJCHT}}}
\put(130,43){\vector(-2,-1){44}}
\put(162,43){\vector(2,-1){44}}
\put(296,43){\vector(-2,-1){44}}
\put(77,8){\makebox(0,0){\shortstack{Shell counts\\[-1pt]{\footnotesize\ResultRef{prop:dual-profile-bounds}}}}}
\put(229,8){\makebox(0,0){\shortstack{Hybrid (parity + spin)\\[-1pt]{\footnotesize\ResultRef{prop:parity-integral-spin}}}}}
\end{picture}
\par}\medskip
\noindent Spinning beats unrestricted parity at charges $1,2,12$.
Whether parity beats unrestricted spinning at any charge remains open.
\end{minipage}\par\addvspace{\bigskipamount}

Parity beats spinning through total Laguerre degree $25$ at charge $8$
and degree $19$ at charge $10$: the respective parity bounds
$18.26/(4\pi)$ and $21.59/(4\pi)$ lie below the spinning floors
$1.454$ and $1.720$. Each floor is the first nonvacuum energy of a
positive quadrature with unit vacuum and integral spins annihilating all
exchange-symmetric Fourier-odd products through that degree
\cite[Eq.~(2.17)]{AJCHT}. A spinning test at the floor would give a
strictly positive sum from its vacuum term alone. At charge $8$ the same
argument gives a degree-$43$ floor of $1.443$, above the shell-count bound
of \ResultRef{cor:refined-dual-bounds}. At higher degree the spinning
certificate at $1.4498$ already beats the displayed basic parity bound.

\section{Lower bounds from Narain lattice constructions}

\subsection{Addition and doubling}\label{subsec:charge-addition}

\begin{proposition}[Addition and doubling of charges]\label{prop:strict-gap-addition}
For all positive charges $a,b$,
\[
 M(a+b)>\min\{M(a),M(b)\},\qquad
 S(a+b)\ge\min\{S(a),S(b),2\}.
\]
The scalar inequality is strict if $\min\{S(a),S(b)\}<2$. For $c\ge2$,
$M(2c)>2M(c)/\sqrt3$ and hence $M(2c)>\sqrt{2S(c)/3}$.
\end{proposition}
\begin{proof}
The direct sum of two spectral-gap maximizers has gap $\min\{M(a),M(b)\}$
and, being decomposable, is not locally maximal (\ResultRef{thm:indecomp}).
For the scalar bound take a direct sum of scalar maximizers and put
$g=\min\{S(a),S(b)\}$. A null vector meeting both summands has energy
at least $2g$ if both components are null, and at least two if they have
opposite nonzero spins. This gives the stated lower bound.

If $g<2$, every minimizing null vector lies in one summand and has
nonzero projections to both of its chiral spaces. Choose a positive
unit direction in the first summand and a negative one in the second,
each nonorthogonal to every minimizer in its summand. In the plane they
span, stretch one null line and contract the other reciprocally, fixing
the orthogonal complement. This lengthens both chosen directions, hence
every minimizer, and a sufficiently small stretch preserves the gap to
the next null shell.

For doubling, give two copies of a maximizer opposite split forms $J,-J$
and write $m=2M(c)$. A generic rotation commuting with $J$ makes their
shortest shells disjoint: for $c\ge2$ each nonzero vector has an infinite
orbit. Scale the sum and difference coordinates reciprocally by $\sqrt r$
and $1/\sqrt r$. This preserves the split norm $\langle x+y,J(x-y)\rangle$
and changes the squared length to
\[
 r^{-1}(\|x\|^2+\|y\|^2)+\tfrac12(r-r^{-1})\|x+y\|^2.
\]
The pure minimum is $m(r+r^{-1})/2$. For a mixed vector the first
term alone is at least $2m/r$. These bounds meet at $r=\sqrt3$,
where their common value is $2m/\sqrt3$. Equality for a mixed vector would
require $x=-y$ with both components shortest, which the rotation excludes.
Increasing $r$ slightly raises the pure minimum while the gap to the next
shell keeps the mixed minimum above $2m/\sqrt3$. Dividing by two gives
$M(2c)>2M(c)/\sqrt3$.

For a rank-$c$ lattice $A$, the Narain lattice $tA\oplus t^{-1}A^*$
with spin $x\cdot y$ has squared minimum $\lambda_1(A)\lambda_1(A^*)$
when the two summands have equal shortest length. Thus $2M(c)\ge\gamma'_c$. Since
$(\gamma'_c)^2\ge2S(c)$ by \ResultRef{thm:berge-martinet-narain},
doubling also gives the stated scalar comparison.
\end{proof}

\begin{corollary}\label{cor:reflection-free-gap-optimizers}
For every $c\ge6$, $M(c)>1$ and no global optimizer admits a Euclidean
hyperplane reflection. At $c=5$, the unique optimizer admits one.
\end{corollary}
\begin{proof}
Table~\ref{tab:low-charge-gap-optima} gives $M(4)=M(5)=1$ and
$M(6),M(7)>1$. For $c\ge8$, induction using
\ResultRef{prop:strict-gap-addition} gives
$M(c)>\min\{M(4),M(c-4)\}=1$.
\ResultRef{lem:mirror-gap} therefore excludes a mirror at every
optimizer of charge $c\ge6$.
At charge five the underlying lattice $D_{10}^+$ is preserved by
exchanging two coordinates, a Euclidean hyperplane reflection.
\end{proof}

\paragraph{Doubling the charge-five optimizer.}\label{par:doubled-five}
Rotating one copy of $L(D_5)$ relative to the other reduces the largest
absolute inner product between their roots. This allows a larger stretch
in the doubling construction and gives the gap $g_{10}$ in
Table~\ref{tab:low-charge-gap-optima}, improving on $2/\sqrt3$.
A further small rotation and adjustment of the stretch increase the gap again,
so $S(10)\ge M(10)>g_{10}$. The computational data give the rotation
and the verification of its gap and strict improvement.

\subsection{Explicit lattices at higher charge}\label{subsec:explicit-gap-lattices}
\phantomsection\label{par:gluing-lower-bounds}At charges $13$ and $19$ the bounds in Table~\ref{tab:low-charge-gap-optima}
come from cyclic graph lattices
$\{(x,y)/\sqrt m:x,y\in\Z^c,\ y\equiv Ax\pmod m\}$ with circulant $A$.
For $m=5$ at charge $13$, skewness of $A$ modulo five makes the split
norm $2x\cdot y/5$ even. For $m=4$ at charge $19$, $A$ preserves squared
norm modulo eight, so the split norm $(\|x\|^2-\|y\|^2)/4$ is again even.
The graph has index $m^c$ in $\Z^{2c}$, so scaling by $1/\sqrt m$
gives covolume one. In the specified metrics one enumerates short vectors
by completing squares at charge $13$ and by pairing congruent components
at charge $19$. In the latter case the least metric eigenvalue exceeds
$3/5$, so energy at most $1.85$ requires $\|x\|^2+\|y\|^2\le24$.
In both metrics a spin-zero vector attains the minimum. The enumerations
therefore give the spectral and scalar lower bounds in
Table~\ref{tab:low-charge-gap-optima}.

For each Leech section $R$ in Table~\ref{tab:low-charge-gap-optima}, Martinet
gives its Gram matrix and its dual minimum $t=m(R^*)$ \cite{MartinetLeechSections}.
Since $m(R)=4$, the diagonal gluing $L(R)$ has spectral gap $\min\{2,t\}$ and
scalar gap $t$ by \eqref{eq:diagonal-gluing-gaps}. At charges $21$--$23$ we
have $t>2$. Every shortest vector then lies in one factor, so a deformation
that lengthens all these vectors can improve the spectral gap.

Choose a basis $v_1,v_2,v_3$ of Martinet's $K'_3$ in the Leech lattice,
with squared lengths four and inner products
$\langle v_1,v_2\rangle=\langle v_1,v_3\rangle=2$, $\langle v_2,v_3\rangle=1$
\cite[\S8.7.C]{MartinetComplements} (entry Kp3 in \cite{MartinetLeechSections}).
Each initial segment spans a primitive sublattice: independently rounding
its real coefficients to adjacent integers with the same means gives expected
squared rounding error at most one quarter of the sum of the squared basis
lengths, hence at most three. A Leech vector in a missing coset would
therefore give a nonzero Leech vector of squared length below four.
The Leech vectors perpendicular to $v_1$, to $v_1,v_2$, and to $v_1,v_2,v_3$ form
$\Lambda_{23}$, $\Lambda_{22}$, and $K'_{21}$, respectively.

\begin{proposition}[A common deformation of three Leech gluings]\label{prop:explicit-metric-bounds}
Scaling the diagonal and antidiagonal of $L(R)$ by $2^{1/4}$ and $2^{-1/4}$,
respectively, gives spectral gap $3/\sqrt2$ for
each $R\in\{\Lambda_{23},\Lambda_{22},K'_{21}\}$. For $R=K'_{21}$ this metric is a strict local maximum.
\end{proposition}
\begin{proof}
Put $u=x+y$ and $d=x-y$. The scaling preserves the split norm
$u\cdot d$ and gives energy $(2\|u\|^2+\|d\|^2)/(4\sqrt2)$.
We must therefore show $2\|u\|^2+\|d\|^2\ge12$. A shortest pure
vector attains equality since $m(R)=4$.

For an antidiagonal vector $(x,-x)$, the class of $x$ in $R^*/R$ is
killed by two. Unimodularity of the Leech lattice glues it to such a
class in $S^*/S$, where $S$ is the complementary section spanned by the
listed $v_i$. Each such class has a representative $y$ of squared length
at most one: in rank one take $0$ or $v_1/2$, and in rank two also allow
$v_2/2$ and $(v_1-v_2)/2$. In rank three the odd pairing of $v_2,v_3$
forces their coefficients in $2y$ to be even, leaving the rank-one list.
For $x\ne0$, the Leech vector $x+y$ has squared length at least four,
so $\|x\|^2\ge3$. This gives the required bound since $d=2x$.

When $x,y,u$ are nonzero they have squared lengths at least $9/4$ in $R^*$.
The parallelogram identity gives $\|u\|^2+\|d\|^2\ge9$, so
$2\|u\|^2+\|d\|^2\ge12$ if $\|u\|^2\ge3$. Otherwise $\|d\|^2>6$,
and evenness of $R$ gives $\|d\|^2\ge8$, which suffices since
$\|u\|^2\ge9/4$.

At charge $21$, suppose a tangent matrix $B$ has nonnegative energy
derivative on every shortest vector. The derivatives on pure vectors $(x,0)$ and antidiagonal vectors
$(x,-x)$ give $x^TBx\ge0$ on the first shell and $x^TBx\le0$ on the second.
Both second moments are positive multiples of the identity, so summing gives
$\operatorname{tr}B=0$. Every pure
derivative therefore vanishes. The pure shell is a spherical $4$-design
\cite[entry Kp21]{MartinetLeechSections}, so its squares span the symmetric
matrices and $B$ is skew. On mixed shortest pairs the derivative is then
$2x^TBy$. Exchanging $x,y$ reverses its sign, so it too vanishes.
The wedges $x\wedge y$ of these pairs span the alternating tensors, forcing
$B=0$. The charge-$21$ witness verifies the antidiagonal second moment and the wedge rank $\binom{21}{2}=210$. Thus every nonzero tangent
shortens a shortest vector, as required by \ResultRef{thm:criterion}.
\end{proof}

\paragraph{Rotating one factor.}\label{par:oriented-lower-bounds}
Rotating one factor before stretching gives the bounds in
Table~\ref{tab:low-charge-gap-optima} at charges $17$, $22$, and $23$ and
in Table~\ref{tab:fourier-census-bounds} at rank $44$. At charge $17$ a
spin-zero pair attains the gap above $1.6524$. At charges $22$ and $23$ the
constructed gaps equal the tabulated endpoints, but each shortest vector
has collinear components after rotation, so \ResultRef{thm:criterion}
gives a deformation increasing the gap.

\begin{proposition}[A strict local maximum at charge twenty-four]\label{prop:rank48-narain}
Nebe's $P_{48n}$, an even unimodular Euclidean lattice of rank $48$,
admits a Narain structure of signature $(24,24)$.
Every compatible Narain structure on this lattice is a strict local
maximum of spectral gap three.
\end{proposition}
\begin{proof}
Nebe exhibits an orthogonal involution $J$ of $P_{48n}$ whose fixed lattice
is $F\cong\sqrt2\,\Lambda_{24}$, a scaled copy of the Leech lattice
\cite[Theorem~4.10 and the following table]{NebeRankFortyEight}.
Its fixed space has dimension $24$, so $J$ gives a split form of signature
$(24,24)$. This form is unimodular because $J$ preserves $P_{48n}$.
To check evenness, project $x\in P_{48n}$ to the fixed space. The projection
$x_+$ pairs integrally with $F$, hence lies in $F^*\cong\Lambda_{24}/\sqrt2$
and has integral squared length. Thus
$\langle x,Jx\rangle=2\|x_+\|^2-\|x\|^2$ is even.

The squared minimum six is extremal for an even unimodular lattice of
rank $48$. In this rank Venkov's theorem gives a strict Euclidean local
packing maximum \cite[Corollary~4.2]{NebeVenkovDesigns}. Restricting to
Narain deformations preserves strict local maximality.
\end{proof}

\section{Comparison with Euclidean packing}\label{sec:optimal-density}

\subsection{Arithmetic restrictions and rational packing levels}
At covolume one the packing radius is half the shortest length, so the optimal Narain packing density is
\begin{equation}\label{eq:optimal-density-gap}
 D(c)=\frac{\pi^c}{c!}\left(\frac{M(c)}2\right)^c .
\end{equation}
Since each $M(c)$ is positive and algebraic
(\ResultPair{thm:c1-elementary}{thm:finite-algebraic-maxima}), transcendence
of $\pi$ gives linear independence of the $D(c)$ over the algebraic numbers
and transcendence of $D(c)/D(c')$ for $c\ne c'$.

\Needspace{8\baselineskip}
\begin{proposition}[An arithmetic obstruction to a common packing optimum]
\label{cor:hermite-square-obstruction}
Let $n=2c$. If $\gamma_n^2\notin\Q$, then $2M(c)<\gamma_n$.
\end{proposition}
\begin{proof}
If $2M(c)=\gamma_n$, a Narain maximizer is also Euclidean extreme. Write its Gram matrix as
$hP$, where $h=\gamma_n$ and $P$ has minimum one. By Euclidean
perfection the equations $v^TPv=1$ on its shortest vectors determine
$P$ uniquely, so $P$ is rational. Narain compatibility with the integral
split matrix $K$ gives \cite[Theorem~12]{ChuJung}
\begin{equation}\label{eq:minimum-one-compatibility}
 KP^{-1}K=h^2P.
\end{equation}
Since $P_{11}>0$, the ratio of the first diagonal entries gives $h^2\in\Q$.
\end{proof}

The same compatibility identity constrains the minima of all rational shapes,
those whose Gram matrix in a lattice basis is a positive multiple of a rational matrix.
Below the optimum this constraint is also sufficient.

\begin{theorem}[Rational Narain shapes at interior packing levels]
\label{thm:prescribed-rational-minima}
Fix a charge $c\ge1$, and let $\mu$ be positive and strictly below the
optimal Narain squared minimum. A rational Narain shape of squared
minimum $\mu$ exists if and only if $\mu^2\in\Q$. When it exists, it may
be chosen with a single shortest antipodal pair. For $c\ge2$, there are
infinitely many Euclidean similarity classes with these properties.
\end{theorem}
\begin{proof}
Necessity follows from \eqref{eq:minimum-one-compatibility}. In charge one,
a null basis with squared lengths $\mu,1/\mu$ gives the converse.

For $c\ge2$, join a metric of minimum above $\mu$ to one below it by
contracting a lattice null line. A generic path between the endpoints
crosses the level $\mu$ with a single nonchiral shortest pair $\pm v$.
Indeed, only finitely many vectors can reach this level near the path,
and chirality has codimension $c$. Away from chirality the length
differential is represented, up to scale, by $v_+v_-^T$. Two such
levels therefore meet transversely unless both pairs of projections
are parallel. In that case the two vectors span an invariant
$(1,1)$-plane, a condition of codimension $c^2-1-(c-1)^2=2c-2$.
Thus the path can avoid all double and chiral contacts.

Normalize the crossing metric to $P=H/\mu$, so $P[v]=1$.
In split coordinates $P[(m,n)]=A[m]+\mu^{-2}A^{-1}[n+Bm]$ with
$A$ positive definite and $B$ skew. Since $\mu^2\in\Q$, approximating
$A,B$ by rational matrices gives a rational normalized form $P'$.
The gap to the next pair persists, so it suffices to correct the length of $v$.

Choose a rational null vector $w\in v^{\perp_K}$ with $P(v,w)\ne0$.
Indeed, the split orthogonal contains a rational hyperbolic plane
(extend $v$ to such a plane and take its split complement), so its
rational null vectors span it. Orthogonality to all of them for $P$
would make $v$ chiral. The rational lines through $w$ and its partner $K^{-1}P'w$
are $P'$-orthogonal. Scaling the metric on them reciprocally preserves
compatibility. Since $P'K^{-1}P'=\mu^{-2}K$, $v$ is perpendicular to
the partner. Scaling the first line by $r$ thus adds just
$(r-1)P'(v,w)^2/P'[w]$ to $P'[v]$. The coefficient is rational and
stays positive near $P$, so the unique $r$ restoring $P'[v]=1$ is
rational and tends to one. The orthogonal projections are rational,
hence so is the corrected form.

This approximates every nearby point of the regular level $P[v]=1$
by rational shapes on that level. Its dimension is $c^2-1>0$ and
integral basis changes act discretely, giving infinitely many similarity classes.
\end{proof}

\subsection{The golden lattice near the Leech lattice}
Dymarsky and Shapere obtained a spectral gap of $3/2$ at charge twelve
by twisting stabilizer-code lattices \cite[Section~6.10]{DymarskyShapere}.

\begin{proposition}[The golden lattice at charge twelve]
\label{prop:c12-golden-lower}
Nebe's golden lattice admits a charge-twelve Narain structure of spectral
gap $4/\sqrt5$. Thus the odd Leech local maximum of
\ResultRef{prop:odd-leech-existence}, with gap $3/2$, lies strictly below
the global optimum.
\end{proposition}
\begin{proof}
Put $\varphi=(1+\sqrt5)/2$. On Nebe's rank-twelve $\Z[\varphi]$-lattice
with bilinear form $B$, the trace form $G=\operatorname{Tr}(B/(2+\varphi))$
is the Leech form, and $\operatorname{Tr}(B(x,x)/2)$ has minimum four
\cite[table preceding Proposition~2.8 and \S3.3]{NebeGolden}.

Multiplication by the unit $\varphi$ preserves the underlying module
and is self-adjoint for $G$. Hence $H(x,y)=G(\varphi x,y)$ is integral and unimodular. It is even because
$\varphi^2-1=\varphi$ gives $H(x,x)=G(\varphi x,\varphi x)-G(x,x)$.
The two real embeddings of $\varphi$ have opposite signs. Thus $H$ has
signature $(12,12)$, and reversing its sign on the negative summand gives
the compatible Euclidean form $P=\operatorname{Tr}(B)/\sqrt5$, since
$2+\varphi=\sqrt5\,\varphi$. Its spectral gap is therefore $4/\sqrt5$.
\end{proof}

The global optimum $M(12)$ remains open.
For two covolume-one Euclidean lattices, their \emph{squared-length
distortion} is the least $D\ge 1$ for which their Grams $G,P$ in
identified integral bases satisfy $D^{-1}G\le P\le DG$. The
inequalities are in the positive semidefinite order. The minimum
over basis identifications is attained, since a bound on $D$ bounds
the entries of the integral change-of-basis matrices.

\begin{theorem}[The golden lattice near the Leech lattice]\label{thm:c12-golden-neighborhood}
The least squared-length distortion from the Leech lattice to any
Narain shape is $\varphi=(1+\sqrt5)/2$, attained uniquely by the golden
trace lattice up to Euclidean isometry. Among Narain shapes at distortion
$D<\sqrt{2+\sqrt3}$, this lattice also uniquely maximizes the Narain
spectral gap, with value $4/\sqrt5$.
\end{theorem}

\begin{proof}
Work inside the stated neighborhood, with Leech metric $G$, Narain metric
$P$, and split form $H$. The $G$-self-adjoint integral automorphism
$F=G^{-1}H$ has $D^{-1}\le|\lambda(F)|\le D$: in $P$-orthonormal
coordinates $H$ is orthogonal and $G,G^{-1}\le DI$. Since
$D-D^{-1}<\sqrt2$, the integral operator $T=I-(F-F^{-1})^2$ has
spectrum in $(-1,1]$. The product of its nonzero eigenvalues is a nonzero
integer up to sign, by its characteristic polynomial, so each equals one.
Thus $T$ is an integral orthogonal projection. The Leech lattice is perfect
\cite[Corollary~4.2]{NebeVenkovDesigns} and hence orthogonally indecomposable,
so $T=0$ or $I$. The latter would make $H$ compatible with the Leech metric, excluded by
\cite[Theorem~14]{ChuJung}, so $(F-F^{-1})^2=I$ and $|F|$ has
eigenvalues $\varphi^{\pm1}$.

Now $\vartheta=F^2-2I$ satisfies $\vartheta^2+\vartheta=I$ and gives the
Leech lattice a self-adjoint $\Z[\vartheta]$-structure. The rank-twelve classification identifies the unique golden shape
\cite{CostelloHsia}. Its normalized trace metric is
$P_0=G(3I+\vartheta)/\sqrt5=G|F|$ \cite[Proposition~2.5 and \S3.3]{NebeGolden}.
Use $P_0$-orthonormal coordinates. Then $G+G^{-1}=\sqrt5 I$ and
$J=H=\operatorname{sign}(F)$ commutes with $G$ and exchanges $P$ with
$P^{-1}$. Thus both $K=G$ and $K=G^{-1}$ are within distortion $D$
of $P$. For either, $K+PK^{-1}P\le(D+D^{-1})P$ by applying
$z+z^{-1}\le D+D^{-1}$ to $P^{-1/2}KP^{-1/2}$. Adding gives
\[
 I\le (P+P^{-1})/2\le (D+D^{-1})I/\sqrt5 .
\]
Hence $D\ge\varphi$, with equality only at $P=I$, which attains it.

On the Leech shortest shell put $y=G[Fx]$. Since $F^2+F^{-2}=3I$,
$y+G[F^{-1}x]=12$ and $y\in\{4,6,8\}$. The golden shortest shell
is the part with $y=4$, by $\sqrt5 P_0[x]=G[x]+G[Fx]$ and
\ResultRef{prop:c12-golden-lower}. Its indicator $(y-6)(y-8)/8$ is a
quartic invariant under rotations of the two $|F|$-eigenspaces.
Weighting the Leech $11$-design by this quartic gives rotation-invariant
moments through degree seven \cite[Theorem~4.1]{NebeVenkovDesigns}.
On this shell $G[x]=G[Fx]$ gives equal $P_0$-lengths in the two
summands. Thus the normalized shell has, through degree seven, the
moments of two independent uniform sphere points of radius $1/\sqrt2$
in dimension $c=12$.

Put $A=(P-P^{-1})/2$, $B=(P+P^{-1})/2-I$, and $h=\|B\|<1/7$ by the
distortion bound. If $P$ retains the golden minimum, then
$a=v^TAv$ and $b=v^TBv$ satisfy $a+b\ge0$, $0\le b\le h$ on the
normalized shell. The sphere moments are invariant under $J$, which sends
$(a,b)$ to $(-a,b)$. Apply Cauchy--Schwarz with the nonnegative weight
$a+b$. The odd terms in $a$ vanish, giving
\[
 (\mathbb E a^2)^2
 =\bigl(\mathbb E[(a+b)a]\bigr)^2
 \le \mathbb E b\,\mathbb E[ba^2]
 \le h\,\mathbb E b\,\mathbb E a^2 .
\]
On each eigenspace of $|F|$, conjugation by $J$ negates the diagonal block of $A$, so its trace vanishes. The
second and fourth sphere moments then give $\mathbb E b=\tr B/(2c)$ and
\[
 \mathbb E a^2=
 \frac{\|A_{++}\|_F^2+\|A_{--}\|_F^2}{2c(c+2)}
 +\frac{\|A_{+-}\|_F^2}{c^2}
 \ge \frac{\tr(A^2)}{2c(c+2)} .
\]
If $P\ne I$, then $B\ne0$ and $A^2=2B+B^2$, forcing
$h\ge\mathbb E a^2/\mathbb E b>2/(c+2)=1/7$.
\end{proof}

In particular the golden shape is a strict local maximum, also for every
compatible split form, since its integral basis orbit is discrete.

\subsection{Empty balls and distinct short lengths in high rank}
For the invariant probability measure on Narain moduli space, let $P_c(V)$
be the probability that the open ball of volume $V$ centered at the origin
contains no nonzero lattice vector.

\begin{theorem}[Empty balls in high charge]\label{thm:arithmetic-packing}
There is an absolute \(\kappa>0\) such that, uniformly for \(1\le V\le c/16\) and all sufficiently large \(c\),
\[
 P_c(V)=e^{-V/2}\bigl(1+O(e^{-\kappa c})\bigr).
\]
In particular, in every sufficiently large charge \(c\) there is a covolume-one Narain lattice in \(\mathbb R^{2c}\) of packing density at least \((c/16)2^{-2c}\).
\end{theorem}
\begin{proof}
Count antipodal pairs in the ball, and put $\lambda=V/2$. Let $S_k$ be
the alternating sum over linearly independent sets of at most $k$ pairs,
including the empty set. In an empty ball $S_k=1$. Otherwise fix one
pair $u$. Adding or removing $u$ cancels terms of opposite signs.
An unmatched set either has size $k$ and sign $(-1)^k$, or spans $u$
without containing it. By \ResultRef{lem:arithmetic-span}, the latter
sets have expected count $O(e^{\lambda-0.09c})$ in total. Thus the
even and odd truncations at $\lfloor3c/25\rfloor$ and its predecessor
bound $P_c(V)$ from above and below up to this error.

Both truncations have mean $e^{-\lambda}(1+O(e^{-\kappa c}))$
by \eqref{eq:arithmetic-truncated-mean}. In each Fourier correction, summing over the
pairs outside its support recovers the factor $e^{-\lambda}$ before
the error is bounded. Since $\lambda\le c/32$,
the span error is also exponentially small relative to $e^{-\lambda}$.
This proves the probability estimate. At $V=c/16$ it gives a lattice
with an empty ball. Balls of half its radius about the lattice points
then pack with density $V2^{-2c}$.
\end{proof}

Recording the ball volume $V(\Delta)=(2\pi\Delta)^c/c!$ for each
antipodal pair of energy $\Delta$ gives a point process. On $[0,c/50]$
its law is within $O(e^{-c/1000})$ in total variation of a Poisson
process of intensity $dv/2$ (\ResultRef{cor:arithmetic-packing-poisson}).
Its first point $V(\Delta_1)$ therefore converges in law to an
exponential random variable of rate $1/2$. The empty-ball estimate
controls relative error up to the larger volume $c/16$.

For the Narain ensemble, the first-moment bound of Afkhami-Jeddi et al.\
already gives a spectral gap with leading term $c/(2\pi e)$
\cite[\S4.5, (4.34)]{AJCHT}. Here the admissible empty-ball volume grows
linearly with $c$.

For Haar-random unimodular lattices, S{\"o}dergren proved weak convergence
of the radial process \cite{SodergrenPoissonLengths}, and Kim obtained
sieve estimates at linear volume \cite{KimLinearVolume}. Applying
Klartag's spatial estimate to a half-ball of volume $n/200$ and recording
full-ball volumes gives the analogous total-variation bound on
$[0,n/100]=[0,c/50]$ \cite[Theorem~1.2 and its proof]{KlartagPoissonLattices}.
In the Haar ensemble the independent-tuple mean is exactly Poisson
\cite[Proposition~1.1]{KlartagPoissonLattices}. The Narain mean has the
additional rational-frequency terms estimated above
\cite{MaloneyWittenNarainAverage,CollierMaloney}.

\Needspace{13\baselineskip}
\begin{theorem}[Distinct short lengths]\label{thm:short-energy-levels}
Let $\rho_n$ be the radius of a ball of volume one in $\R^n$.
For every $\varepsilon>0$ there is a $\delta_\varepsilon>0$ such that
every covolume-one lattice in sufficiently large dimension $n$ has at
least $\delta_\varepsilon n$ distinct nonzero squared lengths at most
$(2+\varepsilon)\rho_n^2$.

Consequently every Narain lattice of sufficiently large charge $c$ has
at least $\delta_\varepsilon c$ distinct positive energies at most
$(2+\varepsilon)M(c)$.

If a covolume-one Euclidean lattice has shortest length
$\lambda_1\ge e^{-1/10000}\sqrt{\gamma_n}$, at least $\delta n$ distinct
nonzero lengths lie below $7\lambda_1/5$, for an absolute $\delta>0$
and all sufficiently large $n$. In particular, their squares lie strictly
below twice the lattice's own squared minimum.
\end{theorem}

\begin{proof}
Scale $\rho_n$ to one. For $1<b<\sqrt{1+\varepsilon/2}$, some translate
of the radius-$b$ ball contains at least $b^n$ lattice points, by averaging.
Join points at squared distance greater than $2+\varepsilon$. A clique of
size $k\ge2$ has sum of squared distances greater than
$\binom{k}{2}(2+\varepsilon)$ and at most $k^2b^2$ by the centroid
identity. Thus clique size is bounded in terms of $\varepsilon$, and the
Ramsey bound $R(k,m)\le\binom{k+m-2}{k-1}$ gives an exponentially large
set $Y$ with all squared distances at most $2+\varepsilon$.
Let $s$ run over the $d$ nonzero squared distances in $Y$. For each
$y\in Y$, the polynomial $\prod_s(\|x-y\|^2-s)$ vanishes on $Y$
except at $y$. These $|Y|$ polynomials are linearly independent, so
$|Y|\le\binom{n+2d}{2d}$. This would be subexponential along any
sequence with $d=o(n)$. Each difference of two points of $Y$ is a
lattice vector, proving the first claim. The Narain claim follows by
halving squared lengths, since \ResultRef{thm:arithmetic-packing} gives
$\rho_{2c}^2\le2M(c)$ for large $c$.

For the last claim scale the minimum length to one. Suppose only $d=o(n)$
lengths lie below $R=7/5$ along a sequence of ranks. Near Hermite optimality then forces
exponentially many vectors onto one shell. Put $r=R/\sqrt{2(1-1/20)}$ and let $N$ count the
antipodal pairs shorter than $r$. Since $r<2$, each pair is nonzero modulo
$2L$. A random linear map from $L/2L$ to a binary space of size in
$(N,2N]$ therefore kills fewer than one pair on average. Some kernel
lifts to a sublattice of index at most $2N$ and minimum length at least
$r$. The Hermite bound and the hypothesis give
$2N\ge(re^{-1/10000})^n$. One shell of radius $s<r$ thus contains
at least $N/d$ pairs.

Choose a unit direction from each pair on that shell. An absolute inner
product $b>1/20$ gives a lattice length $s\sqrt{2(1-b)}<R$ by taking
the shorter sum or difference. Hence at most $d$ such values occur.
We use a polynomial that vanishes at those inner products and is small
at all the others. With $k=\lfloor n/500\rfloor$, take
\[
 P(z)=\frac{T_k(20z)}{T_k(20)}\prod_{b>1/20}\frac{z^2-b^2}{1-b^2},
\]
where the product runs over the distinct exceptional values and $T_k$
is the Chebyshev polynomial. Since the minimum length is one,
$b\le1-1/(2r^2)<1/\sqrt2$, so each product factor has modulus at most
one for $|z|\le1/20$.

Let $m$ be the number of these directions. The matrix
$P(\langle u_i,u_j\rangle)$ has diagonal one and off-diagonal entries
of magnitude at most $1/T_k(20)$. Its columns evaluate polynomials of
degree at most $D=k+2d$, so its rank is at most $h=\binom{n+D}{D}$.
The trace--Frobenius inequality therefore gives
\[
 1\le h/m+h/T_k(20)^2 .
\]
Both terms tend to zero. Indeed $h\le(501e+o(1))^k$ since $d=o(n)$,
whereas $m\ge(re^{-1/10000})^n/(2d)$ and
$T_k(20)\ge(20+\sqrt{399})^k/2$.
Both $(re^{-1/10000})^{500}$ and $(20+\sqrt{399})^2$ exceed $501e$.
This contradiction proves the claim.
\end{proof}

\subsection{Packing with alternating-group symmetry}
Permutation symmetry gives a family in which one can quantify the cost
of requiring a compatible split form. In large rank the standard
permutation action forces transposition mirrors, which bound the Narain
minimum. Its fixed line supplies a height parameter for optimizing the
Euclidean packing density over the same symmetry class.
\begin{theorem}\label{thm:alternating-packing}
For all sufficiently large even $n$, there are $n/2+O(\sqrt n)$
Euclidean extreme similarity classes admitting a faithful action of
$\operatorname{Alt}(n)$ by Euclidean lattice isometries. The symmetry
condition is on the underlying lattice alone.
Exactly one, $D_n^+$, admits a Narain structure.
Under this symmetry the optimal Euclidean packing density divided by the
optimal Narain packing density is $\sqrt n/2+O(1)$.
\end{theorem}
\begin{proof}
\hyperref[par:alternating-layers]{Appendix~\ref*{app:alternating-packing}}
puts the action in permutation coordinates and shows that every
transposition preserves the lattice. Its mirror bounds the squared minimum
of a covolume-one Narain lattice by two (\ResultRef{lem:mirror-gap}).
The Euclidean extreme $D_n^+$ attains two and admits a Narain structure
(\ResultPair{lem:dn-root-shell}{prop:dn-compatible-structures}).
The \hyperref[par:alternating-count]{count} and
\hyperref[par:alternating-density]{density comparison} in the appendix
therefore give both asymptotics.

It remains to identify a Euclidean extreme $L$ with this symmetry and a
Narain structure. At covolume one, perfection forces equality in the mirror
bound, giving $R=A_{n-1}\subset L\cap L^*$ in the horizontal hyperplane
(\ResultRef{prop:perfect-mirror}). Perfection also requires a shortest
vector $x$ with both components nonzero, since otherwise all mixed
quadratic terms vanish on the shell. By the layer description its
horizontal projection is that of $e_i$ or $e_i+e_j$, up to sign.

In the first case put $S=R\oplus\Z\mathbf1$. For $y$ in either $L$ or
$L^*$, the sum of its coordinates is the determinant of
$e_1-e_n,\ldots,e_{n-1}-e_n,y$. This is an integer since the lattice
has covolume one. Hence $\mathbf1$ belongs to both lattices, so
$S\subset L\cap L^*$. The horizontal residue of $x$ has order
$n=[L:S]$, since $\covol(S)=n$. Thus $L=S+\Z x$ is integral:
$S$ pairs integrally with $L$ and $\|x\|^2=2$.
Euclidean extremality implies Narain local maximality, so
\ResultRef{prop:integral-root-shapes} gives $L\cong D_n^+$.

In the second case $\|x\|^2=2$ fixes its height up to sign, so reversing
the vertical axis if necessary gives $x=e_i+e_j$. Together with $R$
this generates $D_n$, of index two in $L$. Hence $2L\subset D_n$,
and $R\subset L^*$ makes all coordinate differences integral. Thus
$L\subset D_n^*$. The vector coset contains unit vectors, leaving
only the two isometric spinor extensions $D_n^+$.
\end{proof}

\Needspace{10\baselineskip}
\part{Compatible Narain structures and their stability}\label{part:compatible-structures}
Fix the Euclidean lattice $L$. Its shortest vectors have the same length
for every compatible involution $J$, but the tensors that test local
maximality depend on $J$. We first classify the compatible structures on integral Euclidean lattices
that occur at a local maximum. Root gluings then give the
first example in which two choices of $J$ have different local stability
(\ResultRef{thm:first-mixed-stability}). For binary graph presentations,
the shortest-shell criterion gives a classification of local maxima
in every charge $c\ge4$ (\ResultRef{thm:graphs}).

\section{Narain local maxima with integral Euclidean lattice}\label{sec:integral-classification}
\begin{theorem}[Integral Euclidean lattices underlying Narain local maxima]\label{thm:integral}
Let $c\ge2$, and let $(L,J)$ be a Narain local maximum whose
covolume-one Euclidean lattice $L$ is integral.
\begin{enumerate}
\item If the minimum squared norm of $L$ is at most two, then
$L\cong D_{2c}^+$ for even $c\ge4$, with $D_8^+=E_8$.
Every compatible structure on these lattices is a strict local maximum
of gap one. Up to conjugacy by $\Aut(L)$, there is one such structure
at $c=4$ and exactly two for every even $c\ge6$.
\item For $2\le c\le12$, dropping the minimum-norm condition adds
only the odd Leech lattice at $c=12$. It has one compatible structure up to
conjugacy, a strict local maximum of gap $3/2$.
\end{enumerate}
\end{theorem}
Here $D_n^+=D_n\cup(\tfrac12\mathbf1+D_n)$, where
$D_n=\{z\in\Z^n:\sum_i z_i\text{ is even}\}$.

\begin{proof}
At squared minimum at most two, \ResultRef{prop:integral-root-shapes}
gives the shapes $D_n^+$. Their $D_n$ roots give strict maximality by
\ResultRef{lem:dn-root-shell}. The compatible classes are counted in
\ResultRef{prop:dn-compatible-structures} for $n>8$ and by Chu and Jung
for $E_8$ \cite[Theorem~13]{ChuJung}.

For the rank bound, $L$ is unimodular by integrality and covolume one.
Its squared minimum is at most $2\lfloor n/24\rfloor+2$ in even rank
$n$ \cite[Theorem~1 and Remark~1, p.~360]{RainsSloane}. Thus for
$n\le24$ the only remaining cases have rank $24$. Minimum four gives the
Leech lattice, which admits no compatible form
\cite[Remark~1, p.~360]{RainsSloane}\cite[Theorem~14]{ChuJung}.
Minimum three gives the odd Leech lattice \cite[Table~17.1]{BorcherdsOdd24}.
\ResultRef{prop:odd-leech-existence} gives its
unique compatible class and strict local maximality.
\end{proof}

Every compatible realization on each listed shape is locally maximal, so
\ResultRef{cor:forget-split-form} shows that, under the stated norm
or dimension bound, these are exactly the integral Euclidean shapes
that locally maximize the gap among all admissible shapes.

\subsection{Reduction to irreducible roots}
\begin{proposition}[Integral shapes of minimum at most two]\label{prop:integral-root-shapes}
Let $c\ge2$ and let $(L,J)$ be a Narain local maximum with integral covolume-one Euclidean lattice and minimum squared norm at most two. Then $L$ is isometric to $D_{2c}^+$ with even $c\ge4$, including $D_8^+=E_8$.
\end{proposition}
\begin{proof}
Since $L=L^*$, \ResultRef{stgen:lem:separated} says that the shortest
vectors span and cannot lie in the union of proper orthogonal summands.
This excludes minimum one, since nonproportional unit vectors in $L$ are
orthogonal. At minimum two, integrality makes every shortest-vector
reflection preserve $L$. The shortest vectors thus form an irreducible
simply laced root system of full rank $n=2c$.

In type $A_n$, the involution $J$ permutes $n+1$ coordinates up to an
overall sign. Balance requires $c$ transpositions and one fixed letter.
For a fixed $i$ and a moved $j$, the root $e_i-e_j$ then has odd split
norm $\pm1$. This excludes $A_n$.

For the root lattice $R$ we have $\det R=[L:R]^2$. Thus $E_6$ is
excluded by its determinant three, $E_7$ by its odd rank, and $E_8$
gives $L=E_8=D_8^+$. In type $D_n$, $[L:D_n]=2$. The vector coset
contains a unit vector, so the extension uses one of the two isometric
spinor cosets. This gives $D_n^+$, whose half-sum vector has squared
norm $n/4$. Integrality requires $4\mid n$, and minimum two requires
$n\ge8$.
\end{proof}

\begin{lemma}[Extremality inherited from a sublattice]\label{lem:dn-root-shell}
If $R\subseteq L$ has full rank and $m(R)=m(L)$, strict local packing
maximality of $R$ implies the same for $L$. In particular, if the
shortest shell of $L$ contains a scaled irreducible simply laced root
system of full rank, then $L$ is a strict local packing maximum and
every compatible Narain structure on $L$ is a strict local maximum.
\end{lemma}
\begin{proof}
For every determinant-one deformation $A$, $m(AL)\le m(AR)$, with
equality at the identity. The root-system case follows by taking $R$
to be the lattice generated by the roots, which is extreme
\cite[Theorem~4.7.2]{MartinetPerfect}.
\end{proof}
\subsection{Compatible structures on spinor extensions}
\begin{proposition}[Compatible structures on spinor extensions]
\label{prop:dn-compatible-structures}
Let $n=2c\ge6$, $n\ne8$, and
$L=D_n^+=D_n\cup(h+D_n)$, where $h=\tfrac12\mathbf1$.
The balanced diagonal sign change gives one compatible class in every
charge. For even $c$ there is one further class, represented by $c$ signed
transpositions with $k\equiv c/2\pmod2$ negative blocks. These are all
the classes. Their energy-one sign-pair counts in spin order $(-1,0,1)$
are, respectively,
\[
 (c(c-1),2c^2,c(c-1)),\qquad(c,4c(c-1),c).
\]
For $n\ge10$ the energy-one shell is the shortest shell.
\end{proposition}
\begin{proof}
Both $L$ and $L^*$ contain $D_n$ and lie in $D_n^*$. Their vectors of
squared length two are exactly the roots $\pm e_i\pm e_j$: half-integral
vectors have squared length in $n/4+2\Z_{\ge0}$. Thus $JL=L^*$ makes
$J$ preserve the root lattice and its dual, whose unit vectors are
$\pm e_i$. Hence $J$ is a signed permutation.

Let $F$ be the coordinates fixed by its underlying permutation.
Modulo two, transposed pairs contribute twice, so
$x\cdot Jx\equiv\sum_{i\in F}x_i\pmod2$. This vanishes on the
even-sum lattice $D_n$ exactly when $F$ is empty or full, as one sees
by testing $e_i-e_j$. Only $h\cdot Jh$ remains to be checked:
$Jh\in D_n^*$ gives integral cross pairings, and covolume one gives
unimodularity once the form is even.

In the diagonal case balance fixes the signs up to permutation and gives
$h\cdot Jh=0$. A perfect matching is automatically balanced, and with
$k$ negative blocks it gives $h\cdot Jh=c/2-k$. This is even exactly
under the stated parity condition. All such matchings are conjugate:
permute the pairs, then toggle any two block signs by reversing one
coordinate in each, an isometry of $L$.

A root pair has spin $+1$ or $-1$ precisely when it lies in the
corresponding eigenspace. Each diagonal eigenspace contains
$2\binom c2$ root pairs, whereas each matched block supplies one pair
to each eigenspace. The remaining pairs among the $n(n-1)$ have spin
zero, giving the counts and distinguishing the two classes.
\end{proof}
For $E_8=D_8^+$ the same generator check gives the compatible diagonal
involution with four signs of each kind. Its class is unique
\cite[Theorem~13]{ChuJung}.

\subsection{A common criterion for binary sign shells}
\begin{theorem}[Extremality of a binary sign shell]\label{thm:binary-sign-shell}
Let the complete shortest shell of a Euclidean lattice in $\R^{2c}$ be
$t((-1)^{a_i})_{i=1}^{2c}$, $a\in C$, in orthonormal coordinates,
where $t>0$ and $C$ is a binary linear code whose dual contains no word
of weight two or four. Fix an orthogonal involution $J$ of signature $(c,c)$.
Under deformations preserving $\langle u,Jv\rangle$, the lattice minimum
has a local maximum, strict modulo rotations preserving $J$, exactly when
every component of the graph with edges $ij$ for $J_{ij}\ne0$ contains an
odd cycle (a loop counts). In particular, a signed permutation involution
gives a local maximum exactly when it is diagonal.
\end{theorem}
\begin{proof}
A symmetric tangent $H$ anticommutes with $J$, so it is traceless.
On the sign shell its quadratic form is
$2t^2\sum_{i<j}H_{ij}(-1)^{a_i+a_j}$. These characters of $C$ are
nonconstant and distinct by the dual-code hypothesis. Thus the form has
mean zero and vanishes identically exactly when $H$ is diagonal.
If there is no nonzero diagonal tangent, every unit tangent shortens
some shell vector to first order, uniformly by compactness. This gives
a strict local maximum modulo rotations.

Conversely, for any nonzero diagonal tangent $H$, the compatible metric
$e^{sH}$ gives every shell vector the same squared length
$t^2\operatorname{tr}(e^{sH})>2ct^2$ for $s\ne0$, by strict AM--GM
and $\det(e^{sH})=1$. The gap to the next shell then gives a larger
minimum for small $s\ne0$.

It remains to read off when such a tangent exists. A diagonal
$H=\diag(d_i)$ anticommutes with $J$ exactly when $d_i=-d_j$ on each
edge. An odd cycle forces zero throughout its component, while a
bipartite component supports alternating values $\pm1$, extended by zero.
For a signed permutation involution the components are loops and
transposed pairs, giving the last assertion.
\end{proof}

In $E_8$ the half-sign vectors form only part of the shortest shell.
Swapping four coordinate pairs gives a bipartite graph, yet the $D_8$ roots
give strict maximality (\ResultRef{lem:dn-root-shell}).

For the shell of eight even-parity sign vectors in dimension four, the dual word
$1111$ gives $x_1x_3=x_2x_4$. Although $J=\diag(1,1,-1,-1)$ has a loop at
every vertex, its symmetric tangent $H$ with quadratic form
$2(x_1x_3-x_2x_4)$ satisfies $H^2=I$. Thus $e^{sH}$ multiplies every
shortest squared length by $\cosh s$, increasing the minimum for small $s\ne0$.

The criterion also applies to $D_6^+$: its shortest vectors are the half-sign
vectors of even sign parity, and the dual of the even-weight code is
generated by the all-ones word of weight six.

\subsection{The unique odd Leech realization}\label{sec:odd-leech-uniqueness}
We use the binary Golay model of the odd unimodular lattice $O_{24}$
\cite[Section~2.2]{Okada2025}. Let $C=C^\perp$ be the doubly even Golay
code of length $24$ and minimum weight eight. In this model
\[
 O_{24}=L_0\cup(h+L_0),\qquad h=\frac{\mathbf1}{2\sqrt2},\qquad
 L_0=\{x/\sqrt2:x\in\Z^{24},\ x\bmod2\in C,\ \textstyle\sum_i x_i\equiv0\pmod4\}.
\]
For $a\in C$, let $D_a$ negate the coordinates in its support.
These sign changes preserve $O_{24}$, and the shortest shell is precisely
their orbit of $h$ \cite[Section~2.2 and (5.12)]{Okada2025}.

\begin{proposition}[The odd Leech realization]\label{prop:odd-leech-existence}
Up to lattice isometry, the odd Leech lattice has a unique compatible
structure, given by negating the coordinates of a Golay dodecad.
It is a strict local maximum at charge twelve with spectral gap $3/2$.
\end{proposition}
\begin{proof}
The full isometry group is $C\rtimes M_{24}$ by its order
\cite[Table~1]{Okada2025}. Write a compatible involution as $J=D_eP$,
so $P^2=1$ and $Pe=e$. Let $F$ be the fixed coordinates of $P$.
For a codeword $b$, let $X$ count the transposed pairs on which its
two bits differ. Evenness on $b/\sqrt2\in L_0$ gives
\[
 X\equiv 2|b\cap e\cap F|\pmod4.
\]
Indeed $2Q_J[b/\sqrt2]=|b\cap Pb|-2|e\cap b\cap Pb|$.
The first count is $|b|-X$, with $4\mid |b|$; transposed pairs
contribute evenly to the second.

Take $b$ uniformly in $C$. Any seven of its bits are independent fair
bits, since a relation among them would be a word of $C^\perp$ of
weight below eight. If $P$ has twelve transpositions, $X$ is a sum of
twelve pairwise independent fair bits, so it has mean six and variance
three. Yet $4\mid X$ would give $(X-6)^2\ge4$ for every $b$.

The other nonidentity cycle type has eight transpositions and eight
fixed coordinates \cite{AtlasM24Rep}. Trace zero gives $|e\cap F|=4$.
Condition on $|b\cap e\cap F|$ being odd. The two bits of a transposed
pair and the four bits in $e\cap F$ are independent. Each pair thus
differs with conditional probability $1/2$, giving conditional mean four.
But $X\equiv2\pmod4$, and $X=2$ is impossible: the codeword $b+Pb$
would have weight $2X=4$. Thus $X\ge6$, a contradiction.

Hence $P=1$ and balance makes $e$ a dodecad. Conversely each dodecad
gives a balanced isometry with $Q_J[h]=0$. On $L_0$,
$Q_J[x/\sqrt2]=\|x\|^2/2-\sum_{i\in e}x_i^2$ is even by double
evenness and self-duality of $C$. This gives an even unimodular split
form, unique up to isometry by transitivity on dodecads
\cite[Section~2]{Allcock2005}. Its diagonal involution gives strict
local maximality by \ResultRef{thm:binary-sign-shell}, and the shortest
vector $h$ gives gap $\|h\|^2/2=3/2$.
\end{proof}

\section{Local stability of root gluings}
On a gluing of two $A_5$ factors, two compatible involutions give spin zero
to every shortest vector, yet only one gives a local maximum. We obtain
the example by classifying compatible involutions on gluings of two
$A$-type factors.

\subsection{Compatible forms on two \texorpdfstring{$A$}{A}-type factors}\label{sec:realization-generalizations}
Let $R=A_{n-1}=\mathbf1^\perp\cap\Z^n$ with $n=3$ or $n\ge5$,
and put $V=\mathbf1^\perp\subset\R^n$, $\lambda_i=e_i-\mathbf1/n$.
On $D=R^*/R=\Z/n$ the squared norm is $q(a)=a(n-a)/n\pmod{2\Z}$.
An order-$n$ subgroup $C\subset D^2$ with $q(a)=q(b)$ for all
$(a,b)\in C$ gives the gluing
\begin{equation}\label{stgen:eq:LC}
 L_C=\{(x,y)\in(R^*)^2:([x],[y])\in C\},\qquad J_0=\diag(I,-I).
\end{equation}
The residue condition makes the split form even, and $[L_C:R^2]=n$
gives covolume one. Conversely, every even unimodular gluing of $R^2$
arises this way by reduction modulo $R^2$. For any compatible $J$,
\begin{equation}\label{stgen:eq:dual}JL_C=L_C^*=J_0L_C.\end{equation}
Write $Q_J(v,w)=\langle v,Jw\rangle$, $L_{n,d}$ for the gluing
$b=da$, and $L_n=L_{n,1}$. For the level-one $\mathrm{SU}(n)$ code
construction, see \cite[Sections~2.3 and~3.1]{Angelinos}.

\begin{lemma}[Short vectors and graph isometries]
\label{stgen:lem:arithmetic}\label{stgen:lem:graph-shells}
\label{stgen:lem:graph-automorphisms}
A vector of squared length at most two meeting both factors occurs
exactly for the diagonal gluing, up to negating one factor. On $L_n$
these vectors have squared length $2(n-1)/n$ and form the shell
\begin{equation}\label{stgen:eq:simplexshell}
 \{\pm(\lambda_i,\lambda_j):1\le i,j\le n\}.
\end{equation}
A unit $d$ preserves $q$ exactly when its odd lift satisfies
$d^2\equiv1\pmod{2n}$. The norm-two vectors of $L_{n,d}$ are then
the roots of the two factors. For such units $d,e$,
\begin{equation}\label{stgen:eq:shapeeq}
 L_{n,d}\cong L_{n,e}\ \Longleftrightarrow\ e=\pm d\pmod n.
\end{equation}
The automorphisms are generated by permutations within each factor,
simultaneous negation, and factor exchange.
\end{lemma}
\begin{proof}
The two nonzero components have squared lengths congruent modulo two.
If their sum is at most two, they are equal and at most one.
By \eqref{eq:an-residue-defect} the only such weights are the
$\pm\lambda_i$, since $n=3$ or $n\ge5$. Their residues give a word
$(1,\pm1)$ up to sign, which generates the entire order-$n$ code.
Conversely the diagonal code admits precisely the pairs in
\eqref{stgen:eq:simplexshell} at these lengths.

Since $q(a)=a^2q(1)$, it suffices to test the generator.
For odd $d$, $q(d)-q(1)\equiv-(d^2-1)/n\pmod{2\Z}$, giving the congruence.
In a graph gluing a vector supported on one factor has residue zero,
so the norm-two shell is exactly the two root systems.
An isometry must permute these components. On each, it permutes
the shortest dual weights $\pm\lambda_i$ with a common sign, since
$\langle\lambda_i,\lambda_j\rangle=-1/n$ for $i\ne j$.
A coordinate permutation fixes residues, a sign change on one factor
sends $d$ to $-d$, and factor exchange sends $d$ to $d^{-1}=d$.
This gives \eqref{stgen:eq:shapeeq} and the stated generators.
\end{proof}

\begin{proposition}[Compatible forms on graph gluings]\label{stgen:prop:graph-forms}
On $L_{n,d}$ the compatible operators are $\pm J_0$ and
$\pm\diag(u,-v)$ for fixed-point-free coordinate involutions $u,v$.
Up to equivalence this gives $J_0$ and, for even $n$, one further form
$J_w=\diag(w,-w)$ with $w=(12)(34)\cdots(n-1,n)$.
\end{proposition}
\begin{proof}
By \eqref{stgen:eq:dual}, $J_0J$ is an automorphism of $L_{n,d}$.
If it exchanged the factors, $J^2=I$ and
\ResultRef{stgen:lem:graph-automorphisms} would give $uv=-I$ on $V$
for coordinate permutations $u,v$. But $uv$ preserves the simplex
$\{\lambda_i\}$, which $-I$ sends to its negative. Hence
$J=\pm\diag(u,-v)$ with $u,v$ involutions.

If one permutation fixes $i$ and moves $j$, its pairing on the root
$e_i-e_j$ has absolute value one, violating evenness. Thus $u,v$ are
each the identity or fixed-point-free. Balance makes their traces
equal, so they have the same type. Coordinate permutations bring each
matching to $w$, and exchanging factors reverses the overall sign of
the resulting form. The orbit of $J_0$ consists of $\pm J_0$.

For $J_w$, $J_0J_w=\diag(w,w)$ preserves $L_{n,d}$, so the form is
integral and unimodular. It is balanced and is even on $R^2$, since
$x\cdot wx=2\sum_{i=1}^{n/2}x_{2i-1}x_{2i}$ for $x\in R$. On the
remaining generator $g=(\lambda_1,d\lambda_1)$, we have
$Q_{J_w}(g,g)=(d^2-1)/n$, using
$\langle\lambda_1,w\lambda_1\rangle=-1/n$. This is even for an odd
lift of $d$ by \ResultRef{stgen:lem:arithmetic}.
\end{proof}

\subsection{Local maximality for two \texorpdfstring{$A$}{A}-type factors}
\begin{theorem}[Local maxima of two-factor gluings]
\label{stgen:thm:main}\label{stgen:thm:diagonal}\label{stgen:lem:diagonal-invisible}
For $n=3$ or $n\ge5$, the only locally maximal pair $(L_C,J)$
up to equivalence is $(L_n,J_0)$. It is strict and has gap $(n-1)/n$.
For even $n\ge6$, the other compatible involution $J_w$ on the same Euclidean lattice
also gives spin zero to all $n^2$ shortest sign pairs.
\end{theorem}
\begin{proof}
At a local maximum, \ResultRef{stgen:lem:separated} gives a shortest
vector meeting both factors in $L_C$ or its dual, hence in $L_C$ since
$L_C^*=J_0L_C$. Its squared length is at most two because $L_C$ contains roots.
Thus \ResultRef{stgen:lem:graph-shells} forces the diagonal gluing up to sign.

On $L_n$, \ResultRef{prop:an-local-family} gives strict maximality and
gap $(n-1)/n$ for $J_0$. The only other possibility is $J_w$ for even
$n\ge6$ (\ResultRef{stgen:prop:graph-forms}). In the first factor choose
a unit vector $a$ constant with opposite values on the first two matched
pairs and zero elsewhere. Choose a unit vector $b$ supported on all the
remaining pairs with opposite nonzero entries on each. Then $wa=a$ and
$wb=-b$. Stretch the null lines $\R(a+b)$ and $\R(a-b)$ reciprocally,
fixing their orthogonal complement. This preserves the split form and
lengthens both $a$ and $b$ under any nontrivial stretch. Each $\lambda_i$
projects nontrivially onto exactly one of these two axes $a,b$, since
$\langle\lambda_i,a\rangle=a_i$ and likewise for $b$. Hence every
shortest pair $\pm(\lambda_i,\lambda_j)$ lengthens, and the gap to the
next shell persists for small stretches. Finally, each pair has spin zero
for both forms because $\|\lambda_i\|^2$ and
$\langle\lambda_i,w\lambda_i\rangle=-1/n$ are independent of $i$.
\end{proof}
\subsection{The first change of local maximality}
\begin{theorem}[The first charge at which stability depends on the split form]\label{thm:first-mixed-stability}
At charge $c\le4$, every compatible involution on a locally maximal
$(L,J)$ is conjugate to $\pm J$ by a Euclidean lattice isometry.
Charge five is the first at which changing the split form can destroy
local maximality.
\end{theorem}

\begin{proof}
At charge one, $2\Delta_1=\min(r^2,r^{-2})$ has its only local maximum
at $r=1$ (\ResultRef{thm:c1-elementary}). The resulting square lattice
has a null unit basis, so unimodularity fixes its split pairing up to sign. \ResultRef{thm:low-rank-signed-fibers}
settles charges two and three, and $L_6$ gives the charge-five example
(\ResultRef{stgen:thm:main}).

At charge four the Hermite bound gives squared minimum at most two,
with equality only for $E_8$ \cite{CohnKumarLeech}, whose compatible
class is unique (\ResultRef{thm:integral}). Below two, every compatible
$K$ commutes with $J$ by \ResultRef{prop:common-quadratic-defect} and
its consequence. The summands $V_\pm=\ker(J\mp K)$ are balanced since
both involutions have trace zero. A zero summand gives $K=\pm J$, and
a plane gives conjugacy as in \ResultRef{thm:low-rank-signed-fibers}.
There remains the case of two $(2,2)$ summands. An isometry reversing
the split form on just one summand conjugates $J$ to $\pm K$.

For the split pairing $Q$ of $J$, the dual of $M_\pm=L\cap V_\pm$
consists of the projections $x=(z\pm JKz)/2$ of $z\in L$ by unimodularity.
Thus $2x\in M_\pm$ and $2Q[x]=Q[z]\pm Q(z,JKz)\in2\Z$.
The common discriminant group is therefore binary with nondegenerate
alternating pairing $2Q\bmod2$. Its dimension is two or four, since
dimension zero splits $L$ (\ResultRef{thm:indecomp}). By classification
and lifting \cite[Theorems~3.6.2--3.6.3]{NikulinDiscriminant},
the summands are identical copies of $U(2)^2$ or $U\oplus U(2)$ with
matching discriminant labels, where $U$ is the integral hyperbolic plane.
In the real determinant model \cite{ChuJung} the squared split norm is
$\det X$ and the pairing is half its polarization. In these coordinates $M_\pm$ consists
of integral matrices reducing modulo two to $H=0$ or
$H=\langle e_1e_1^T\rangle$, respectively. The dual reduces to $H^\perp$
for the polarized determinant, so the label lies in $H^\perp/H$.

On a shortest vector $(X,Y)$, the even split norms $\det X\pm\det Y$
have absolute value below two, so both determinants vanish. A mixed
shortest vector thus has $X=uv^T$, $Y=wz^T$ of nonzero common label:
at label zero either component alone is shorter. The compatible norm
$\|gXh^{-1}\|_F^2/2$ factors on rank-one matrices, so each planar
factor is shortest in its parity class.

If a parity class has two shortest lines $\R a,\R b$, their half-sum
and half-difference form an orthogonal lattice basis. Indeed, the
rectangle they span has diagonal $a$, and any other lattice point in it would be closer to $a/2$, contradicting minimality of $a$
modulo two. An axis reflection changes one basis sign, hence acts trivially
modulo two. It preserves all labels and reverses
one determinant, as required.

Otherwise parity determines each shortest planar line. We show this
contradicts relative perfection: the mixed shortest vectors must span
the image of $(I-J_+\otimes J_-)/2$, where $J_\pm=J|_{V_\pm}$.
Each $J_\pm$ has two eigenvectors of each sign, so this image has dimension eight (\ResultRef{thm:criterion}).
Before projection their tensors are $(u\otimes w)\otimes(v\otimes z)$
in the product of the four-dimensional column and row spaces $E,F$.

For $H=\langle e_1e_1^T\rangle$, $X_{22}=0$ modulo two, so rank one
forces the nonzero label $(X_{12},X_{21})$ to be $(1,0)$ or $(0,1)$.
The first fixes the column parity of both matrices to $e_1$, the second
their row parity. All tensors thus lie in $\ell\otimes F+E\otimes\ell'$
for fixed lines $\ell,\ell'$, a space of dimension seven.

For $H=0$, matching rank-one residues match both planar parities.
The three nonzero parities give at most three lines in each factor,
so the tensors lie in $E'\otimes F'$ for hyperplanes $E',F'$.
The determinant involution acts by a quarter-turn on each planar factor.
On each paired factor $E,F$ it therefore has two eigenplanes, and each
hyperplane meets both. Tensoring the two positive intersections and
the two negative intersections gives two independent even directions
in $E'\otimes F'$. Projection onto the odd (mixed tangent) space kills
both, leaving at most $3\cdot3-2=7$ dimensions.
\end{proof}

\subsection{Local stability of signed ADE gluings}
Let $R=\bigoplus_i R_i$ be a sum of irreducible ADE root lattices with
roots of squared length two. Give each factor a sign $\epsilon_i$ so
that each sign has total rank $c$. A code $C\subset R^*/R$ isotropic
for $\sum_i\epsilon_i q_i$ and of order $\sqrt{\det R}$ gives the
covolume-one lattice and standard split involution
\[
 L=\{x\in R^*:[x]\in C\},\qquad J_0=\diag(\epsilon_i I).
\]

\Needspace{5\baselineskip}
\begin{lemma}[The shell dichotomy]\label{stgen:ade:common-shell}
Below squared minimum two, a diagonal pair $L_n$ splits off along
oppositely signed $A_{n-1}$ factors. At squared minimum two, $L$ and
$L^*$ have the same shortest shell, a simply laced root system of full rank.
\end{lemma}
\begin{proof}
Write $p,q$ for the squared lengths of the two sign parts of a shortest
vector. The original roots give $p+q\le2$, and evenness gives
$p-q\in2\Z$. Thus a vector meeting both signs has $p=q\le1$.

The $A_{n-1}$ residue formula \eqref{eq:an-residue-defect} gives only
residues $\pm1$ below squared length one for a nonzero weight, and only
the middle class of $A_3$ at one. In $D_r^*$ ($r\ge4$) the coordinates
are all integral or all half-integral: unit weights are coordinate
vectors or half-sign vectors in $D_4^*$, and their doubles lie in $D_r$.
The exceptional dual minima exceed one (\ResultRef{prop:scalar-gap-six-seven}).
Every nonzero component thus contributes at least $1/2$, with equality
only in $A_1^*$.

Below two, both sign parts are present by evenness. Each is a single
$A_{n-1}$ weight of squared length $1-1/n$, so their ranks agree.
Up to sign their residues generate the diagonal in $(\Z/n)^2$.
This diagonal is its own orthogonal complement for the signed pairing.
Every codeword therefore projects to this diagonal. Its projection
itself belongs to the code, since it is a multiple of the shortest
vector's residue, supported on just these factors. Subtracting the
projection splits the code, and hence splits off $L_n$.

At two, twice any unit sign part lies in $R$ by the same list
(in two factors it consists of two minimal $A_1^*$ weights).
Thus $J_0$ preserves the residue of every mixed shortest vector and
acts by a sign on every pure one. The shortest shell is consequently
also that of $J_0L=L^*$. Its norm-two vectors reflect $L$ into itself
and span because they include the original roots.
\end{proof}

\Needspace{11\baselineskip}
\begin{theorem}[Local stability of signed ADE gluings]\label{stgen:thm:ade-main}
A signed ADE gluing admits both locally maximal and nonmaximal compatible
structures exactly when it is $L_n$ for even $n\ge6$. Every such
presentation is the diagonal gluing of two $A_{n-1}$ factors up to sign,
and only the standard structure is locally maximal up to equivalence.
With three or more factors, local maximality is equivalent to having
squared minimum two and connected shortest shell. In that case every
compatible structure is a strict local maximum.
\end{theorem}

\begin{proof}
At minimum two, every compatible involution takes $L$ to $L^*$ and so
permutes the root components of the common shell. A connected shell gives
strict maximality by \ResultRef{lem:dn-root-shell}; distinct components
exclude a local maximum by \ResultRef{stgen:lem:separated} for $c\ge2$.
At $c=1$ the only gluing is $L_2$, of squared minimum one.

Below two, the diagonal pair in \ResultRef{stgen:ade:common-shell} must be
the whole lattice at a local maximum by \ResultRef{thm:indecomp}.
On $L_n$ the standard structure is strictly maximal by
\ResultRef{prop:an-local-family}. For $n\le4$ it is unique by
\ResultRef{thm:first-mixed-stability}, since exchanging the factors
reverses its sign. For $n\ge5$ apply \ResultRef{stgen:thm:main}.
\end{proof}

\begin{corollary}[Independent factor scales]\label{stgen:thm:independent-main}
Scale the root factors by $t_i>0$ with $\prod_i t_i^{\rank R_i}=1$.
If the resulting lattice supports a local maximum in the full Narain
space, all $t_i=1$.
\end{corollary}
\begin{proof}
Write $T$ for the scaling and suppose $T\ne I$. If the original squared
minimum is two, put $a=\min_i t_i^2$. A root in a least-scaled factor attains the bound
\begin{equation}\label{simp:shortest}
 \|Tv\|^2\ge a\|v\|^2\ge2a.
\end{equation}
Equality in the first inequality forces every shortest vector into the
span of the least-scaled factors. This span is proper since the scales
have weighted product one and $T\ne I$, contradicting \ResultRef{thm:criterion}.

Below two, scaling preserves the splitting of \ResultRef{stgen:ade:common-shell},
so indecomposability leaves only $L_n$ at reciprocal scales.
Every root of the contracted factor has squared length below two, so
its split norm is zero by evenness. The scaled basis roots $e_i-e_n$
and their pairwise differences thus have split norm zero. Polarization
makes the whole factor null, so a compatible involution must exchange
the two orthogonal factors. If $B$ is its isometry from the second to
the first, then
\[
 Q[(t\lambda_i,t^{-1}\lambda_j)]=2\langle\lambda_i,B\lambda_j\rangle.
\]
Evenness makes these inner products integral, and Cauchy--Schwarz
bounds them in absolute value by $(n-1)/n<1$. Their vanishing
contradicts that the $\lambda_i$ span and $B$ is an isometry.
\end{proof}

\section{Binary graph presentations}\label{sec:graph-classification}
Let $B$ be the adjacency matrix over $\F_2$ of a finite simple graph on $c$ vertices. Its code is $C_B=\{(a,Ba):a\in\F_2^c\}$. A coordinate means a vertex together with its two binary entries. Write $d_b$ for the least nonzero binary weight $\operatorname{wt}(a)+\operatorname{wt}(Ba)$; a coordinate occupied in both halves contributes two. The standard construction has integral representatives $(u,v)$ with parity in $C_B$, physical coordinates
\[
 x=(u+v)/2,\qquad y=(u-v)/2.
\]
Thus $\|(x,y)\|^2=(\|u\|^2+\|v\|^2)/2$, and the gap is $\min(d_b,4)/4$; the constant four comes from the nonzero even axis representatives. The code construction and its graph equivalences are established theory \cite{DymarskyShapere}.
Write $U_i=(e_i,0)$, $V_i=(0,e_i)$, and $Y_i=U_i+V_i$. A word gives \emph{same-half coverage} of $i,j$ if it contains $U_i,U_j$ or $V_i,V_j$, and \emph{opposite-half coverage} if it contains $U_i,V_j$ or $V_i,U_j$. A word containing both entries at a coordinate may give both types of coverage.

The quadratic form $q(a,b)=a\cdot b$ vanishes on $C_B$, since $B$ is symmetric with zero diagonal. Its polarization is
\[
 \omega((a,b),(a',b'))=a\cdot b'+a'\cdot b.
\]
Thus the code is \emph{totally singular}, and any two codewords are orthogonal for $\omega$.

\subsection{The finite local test}
\begin{proposition}[Distance and coverage criterion]\label{prop:graph-local-test}
For $c\ge4$, a graph-code point is a full-moduli local maximum if and only if $d_b=4$ and its weight-four words provide both coverage types for every pair of distinct coordinates. Every such point is strict and has gap one.
\end{proposition}
\begin{proof}
In $4xy^T=(u+v)(u-v)^T$, a pair of entries at sites $i,j$ contributes
$\pm(E_{ij}+E_{ji})$ in the same half and $\pm(E_{ij}-E_{ji})$ in
opposite halves. Averaging over signs against the product of the two
entry signs isolates this contribution. Thus the shortest tensors span
off the diagonal exactly when every pair has both coverage types.

If $d_b>4$, only the axes are shortest. At $d_b=4$ the axes supply
$\pm E_{ii}$ at every site. The sum over all sign choices for each
weight-four word is diagonal, so positive axis weights can cancel it.
The criterion of \ResultRef{thm:criterion} now gives strict local
maximality exactly under full coverage, and the gap is $4/4=1$.

For $d_b<4$, all minimum words occupy their sites singly, since $q=0$
requires an even number of doubly occupied sites. Two words giving
opposite coverage on a marked pair $a,b$ disagree at exactly one of those sites. Orthogonality
requires a second disagreement, so both words occupy the same triple
$S$ and their sum is $Y_i+Y_j$ on the two sites of disagreement.
In particular, full coverage requires $d_b=3$ in this case.

On the pair $i,j$ the two words give the same coverage. A word giving
the opposite coverage there produces another switch pair in $S$ by
the same argument. Orthogonality to each switch word $Y_r+Y_s$ forces
every minimum word to occupy both $r,s$ or neither. The two switch
pairs connect $S$, so a minimum word meeting $S$ occupies all of $S$.
Since $c\ge4$, pairs joining $S$ to its complement have no coverage.
\end{proof}

\begin{lemma}[Order bound]\label{lem:graph-order-bound}
Let $C\subseteq\F_2^c\oplus\F_2^c$ be a totally singular linear code
of minimum binary weight at least four, containing no $Y_i+Y_j$.
If its weight-four words give both coverage types on every coordinate
pair, and $c\ge4$, then $c\le6$.
\end{lemma}
\begin{proof}
Suppose $c\ge7$. Mark seven sites including the support of a
weight-four word. Such a word occupies four sites singly, since double
occupancies come in pairs and $Y_i+Y_j$ is excluded. By permuting sites
and swapping their two labels we may start with $U_0+U_1+U_2+U_3$.
Swapping the labels at one site exchanges the two types on each pair
through that site, preserving the requirement that both occur.

We enumerated extensions of its span as follows. Choose a missing coverage
type on a marked pair and adjoin each tetrad that supplies it, retaining
only spans satisfying the hypotheses on singularity, weight and $Y$-pairs.
The tetrad may use previously unseen sites outside the seven. These can
be numbered consecutively and given label $U$, since the current span
vanishes there. Thus any code covering the seven sites supplies a retained
extension at every step. Each step covers a new requirement among the
$2\binom72=42$ possible ones. A tetrad contains the chosen pair and
adds at most two new sites. Thus every branch has depth at most $42$
and uses at most $7+2\cdot42=91$ sites, independently of $c$.

Choosing a requirement with the fewest extensions gave $3789$ distinct
states (the labeled span and its number of sites). Every branch ended at
a required coverage type with no admissible extension. The computational supplement records
the seven-site search under graph classification.
\end{proof}

\subsection{Classifying the presentations}
\begin{theorem}[Classification of locally maximal binary graph presentations]\label{thm:graphs}
For $c\ge4$, the graph presentations giving full-moduli Narain local
maxima are listed below up to vertex relabeling. Each maximum is strict and has gap one.
Write $\vee$ for the graph join.
\begin{enumerate}
\item the complete graph $K_c$;
\item $K_2\vee(mK_2)$, where $c=2m+2$ and $m\ge2$;
\item the wheel with a five-cycle rim and one hub, and the triangular
prism, both at $c=6$.
\end{enumerate}
\end{theorem}
\begin{figure}[!htbp]
\centering
\includegraphics[width=0.92\linewidth]{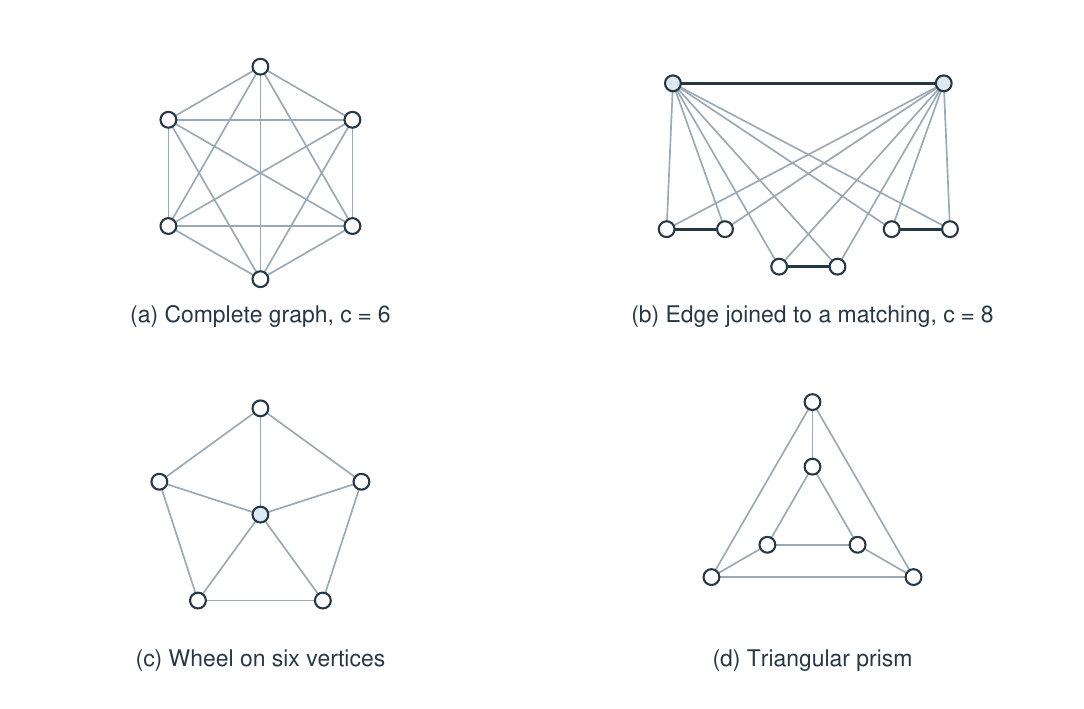}
\caption{Graph presentations in \ResultRef{thm:graphs}, up to vertex relabeling.
Panels (a) and (b) represent the two infinite families. In (b), the shaded
vertices are adjacent to every vertex of the matching. The wheel (c) and prism (d) are the hexacode presentations of
\cite[\S6.6, Fig.~8]{DymarskyShapere}. A pivot on a rim edge takes (c) to (d) and preserves
the Narain theory \cite[\S4.2, equation~(4.46) and the following paragraph]{DymarskyShapere}.}
\label{fig:graph-families}
\end{figure}

\begin{proof}
By \ResultRef{prop:graph-local-test} we need minimum weight four and both
coverage types on every pair. A weight-four word is either a tetrad
(four singly occupied sites) or $Y_i+Y_j$. The latter occurs exactly
when $i,j$ are \emph{true twins}, with identical closed neighborhoods.
Orthogonality to $Y_i+Y_j$ forces a tetrad to contain both twins or neither.
If all vertices are twins, the graph is complete. Its even inputs give
$Ba=a$ and its odd inputs give $Ba=\mathbf1+a$, so its minimum weight
is four and its $Y$-pairs give both coverage types.

Let $T$ be a proper twin class of size at least two. A tetrad covering
a vertex of $T$ and an outsider contains all of $T$, so $|T|\le3$.
If $|T|=3$, tetrads for two distinct outsiders disagree on an even
number of sites in $T$ by orthogonality. An internal $Y$-pair can
therefore make their restrictions agree if needed, leaving a sum of
weight two. With only one outsider, $c=4$ and every vertex has degree
at least three by the singleton inputs. Thus every proper nonsingleton
twin class is a pair.

For an outsider $k$, take a tetrad on $T\cup\{k,l\}$. Unless $k,l$
are twins, opposite coverage on $k,l$ requires a second tetrad differing
at exactly one of those sites. Orthogonality forces it to differ also
at a site of $T$, hence to contain all of $T$. Their sum is a $Y$-pair
joining $T$ to an outsider, a contradiction. Thus all vertices come in
twin pairs.

Contract the pairs to a graph $H$. It is connected since a minimum word
in a disconnected graph lies in one component. Take a tetrad covering
two adjacent pairs. At each of its four sites the bit $a+Ba$ is one:
it is the parity of the input on the closed neighborhood, which contains
all four sites. Thus one pair has odd input and the other even.
No outside vertex can be adjacent to the odd pair, since its bit would
also be one. Every edge of $H$ therefore has a leaf endpoint, so $H$
is a star.

Conversely, in a star one input bit on a leaf pair gives a tetrad on
that pair and the center. One bit on each of two leaf pairs gives a
tetrad on those leaves, since their contributions at the center cancel.
An internal $Y$-pair switches the coverage type between pairs and
itself gives both types within a pair. All vertices of the expanded
star have odd degree, so every word has even weight. A weight-two word
would require a degree-one vertex or two vertices with identical open
neighborhoods, and the expanded star has neither. This gives precisely
$K_2\vee(mK_2)$, with $m=1$ already complete.

It remains to consider a graph without true twins. Its code contains
no $Y_i+Y_j$, so \ResultRef{lem:graph-order-bound} gives $c\le6$.
In the complement $H$,
the weight bound on singleton and two-vertex inputs gives
\[
 \deg_H(u)\le c-4\le2,\qquad
 |N_H[u]\mathbin\triangle N_H[v]|\ge2\quad(u\ne v).
\]
The second inequality excludes leaves and triangles by comparing adjacent
vertices. Two isolates would be true twins in the original graph.
Thus $H$ is a union of cycles of length at least four and at most one
isolate. A cycle forces $c=6$ by the degree bound, leaving only $C_6$
and $C_5\sqcup K_1$. Their complements are the prism and the wheel.

The rim-edge pivot in Figure~\ref{fig:graph-families} lets us check just
the wheel. Its degrees are odd, so all codewords have even weight.
Weight two is impossible since the wheel has neither a leaf nor two
vertices with identical open neighborhoods. Label the rim modulo five
and the hub $h$. The inputs $\{0\}$ and $\{0,2\}$ give
\begin{equation}\label{eq:wheel-tetrads}
 U_0V_1V_4V_h,\qquad U_0U_2V_3V_4.
\end{equation}
The first word covers hub--rim pairs both ways under rotation. The second
contains same-half and opposite-half pairs at both rim distances.
Thus \ResultRef{prop:graph-local-test} gives strict maximality and gap one.
\end{proof}

\subsection{Euclidean shapes of the graph presentations}
\begin{corollary}[Shapes and compatible structures of locally maximal graph presentations]
\label{cor:graph-shapes}
For $c\ge4$, the locally maximal graph presentations have shape
$D_{2c}^+$, except for the wheel and prism at $c=6$, which share a
second shape. Each shape has a unique compatible class except
$D_{2c}^+$ for even $c\ge6$, which has two. All these classes occur in
\ResultRef{thm:graphs}. At fixed $c$, the number of antipodal pairs of
shortest vectors of spin one distinguishes them.
\end{corollary}
\begin{proof}
For $K_c$, even inputs give $D_{2c}$ and odd inputs give its spinor
coset in $(x,y)$ coordinates, up to a sign change. The joined matching
also gives $D_{2c}^+$ by \ResultRef{thm:integral}: its adjacency rows
are orthonormal modulo two, so its lattice is integral. At energy one,
spin one means $u=v$ and $\|u\|^2=2$. Each true-twin pair therefore
gives exactly two antipodal pairs of spin one, and these are all.
The counts are $c(c-1)$ for $K_c$, $c$ for the joined matching and zero
for the wheel and hence the prism. In particular the first two graphs realize the distinct
classes on $D_{2c}^+$ whenever there are two
(\ResultRef{prop:dn-compatible-structures}).

For the wheel, a compatible $J$ exchanges $L$ and $L^*$, so it preserves
their intersection. The residue codes are $C=\{(a,Ba)\}$ and
$C^\perp=\{(Bb,b)\}$. A common word satisfies $B^2a=a$.
The matrix $I+B^2$ is the rim adjacency matrix with a zero row and
column at the hub, by counting common neighbors modulo two. Thus
$a_{i-1}=a_{i+1}$ on the rim, so $a$ is constant there. The common code
is generated by two complementary words. One uses $U$ at every rim
site and $V$ at the hub, and the other exchanges these labels.
In particular $C\ne C^\perp$, and $L$ is nonintegral.

The common code has minimum weight six, so the squared-norm-two vectors
of $L\cap L^*$ are precisely the axes $\pm2e_j$ in $(u,v)$ coordinates.
Hence $J$ is a signed permutation. Every signed lift $z$ of a tetrad
lies outside $L^*$ and has squared norm two. Its even split norm must
vanish, since $\langle z,Jz\rangle=\pm2$ would give $z=\pm Jz\in L^*$.
Varying the signs forbids any transposition between entries of the
tetrad. Let $w_1,w_2$ be the two words in \eqref{eq:wheel-tetrads} and
$w_3=U_0U_1U_hV_3$ (input $\{0,1,h\}$). On the rim, rotations of
$w_2,w_3$ cover $UU$ at both distances, rotations of $w_1,w_2$ cover
$VV$ at both distances, and rotations of $w_1,w_2$ cover $UV$ at all
four nonzero offsets. The words $w_1,w_3$ give all four combinations
with the hub. Thus $J$ preserves each site $\{U_i,V_i\}$.

Now $J$ permutes the two weight-six words of the common code. Each
chooses one entry at every site, so fixing them fixes every entry modulo
two, contrary to $JC=C^\perp$. Exchanging them swaps every site, and
coordinate sign changes conjugate $J$ to the standard swap. The prism
has the same realization by the rim-edge pivot.
\ResultRef{cor:forget-split-form} gives the corresponding classification
of locally maximal Euclidean graph shapes.
\end{proof}

At charge eight, $K_2\vee3K_2$ and $K_4\sqcup K_4$ have the same energy
spectrum with multiplicities \cite[\S6.8]{DymarskyShapere}, but only the first locally
maximizes the gap (\ResultRef{thm:graphs}). For every $c\ge4$, the lattice-vector
multiplicities at each energy and absolute spin through energy $3/2$
determine whether a standard binary graph-code point is locally maximal
\cite[\SpectraGraphRecognition]{NarainSpectraStructures}.

\phantomsection
\part*{Appendices}
\addcontentsline{toc}{part}{Appendices}
\appendix
\section{Empty balls and packing density in high charge}\label{app:arithmetic-packing}
\begin{proposition}[The radial Poisson process]\label{cor:arithmetic-packing-poisson}
Draw a Narain lattice from the invariant probability law. For each nonzero
antipodal pair $\{x,-x\}$, record the volume of the ball of radius $\|x\|$
centered at the origin.
On $[0,c/50]$ this point process is within $O(e^{-c/1000})$ in total
variation of the Poisson process of intensity $dv/2$ for all sufficiently
large $c$.
\end{proposition}
\begin{proof}
Put $V=c/50$, $K=\lfloor3c/25\rfloor$, and $I=[e^{-c/100},V]$.
By
\ResultRef{lem:arithmetic-inversion}, the mean density of ordered
independent signed $j$-tuples on $I^j$ differs from one by
$O(e^{-0.021c})$, uniformly for $j\le K$. Indeed, summing
\eqref{eq:arithmetic-packing-supported-bound} over supports of size
at most $\sqrt c$ and then over larger supports bounds the error by
\[
 e^{O(\sqrt c\log c)}(11/9)^{-0.11c}+2(3.1)^K e^{-c/5}+O(e^{-0.3c}).
\]
The same relative bound holds for counts in balls of volumes in $I$.
In particular, the one-point count at $e^{-c/100}$ shows that discarding
points below $I$ changes either law by at most $O(e^{-c/100})$ in total variation.
By \ResultRef{lem:arithmetic-span}, the expected number of
independent $j$-subsets of pairs in the ball whose span contains another
pair in the ball is $O(e^{-0.09c}(V/2)^j/j!)$.

For any event with indicator $F$ on configurations in $I$, inclusion--exclusion
gives $F(X)=\sum_{S\subseteq X}g(S)$, where
$g(S)=\sum_{T\subseteq S}(-1)^{|S|-|T|}F(T)$ and $|g(S)|\le2^{|S|}$.
Here the subsets select antipodal pairs individually, and $F$ sees
their radii with multiplicity. Retain only independent
subsets of size at most $K$, treating all Poisson subsets as independent.
Dividing the signed tuple density by $2^j j!$ gives the density of these
lattice subsets relative to volume measure, within relative error
$O(e^{-0.021c})$ of the Poisson value $1/(2^j j!)$.
Thus the two truncated expectations differ by at most
$O(e^{-0.021c})\sum_{j\le K}V^j/j!=O(e^{-c/1000})$.

It remains to bound the truncation error. If $X$ itself is independent
and has fewer than $K$ points, the sum is exact. Otherwise, extend each
retained independent subset to size $K$ or to a basis of $X$. In the
latter case a basis of size below $K$ spans an additional point, since
then $X$ is dependent. A covering set of size $j$ accounts for at most
$\sum_{S\subseteq[j]}2^{|S|}=3^j$ in absolute value. Since $|F|\le1$,
the expected error is at most twice the expected sum of these weights.
For sets of size $K$ the count estimate bounds that sum by
$2(3eV/(2K))^K$, whose base tends to $e/4$.
Smaller covering sets occur only for the lattice process; the span
estimate bounds their contribution by $O(e^{-0.09c+3V/2})$.
Both are $O(e^{-c/1000})$, uniformly in the event.
\end{proof}

\subsection{Independent tuples and their radial density}
Write $V$ for the ball volume, $\lambda=V/2$, and $\delta=3/25$.
Let $I_j$ count independent sets of $j$ antipodal pairs in the ball
($I_0=1$), and let $B_j$ count those whose span contains another pair in
the ball.

For $Y>0$ symmetric of size $j$, let $F_j(Y)$ be the mean of
$\sum_X e^{-\pi\operatorname{tr}(YX^{\mathsf T}X)}$ over ordered
independent lattice tuples $X$. Put
$\nu(P)=[\Z^j:\{u\in\Z^j:Pu\in\Z^j\}]$.
For $c>j+1$, the full-rank term of the split Siegel--Weil formula
\cite{MaloneyWittenNarainAverage}\cite[Eqs.~(2.11), (B.20)--(B.22)]{CollierMaloney} gives
\begin{equation}\label{eq:arithmetic-packing-genus}
 F_j(Y)=\sum_{P\in\operatorname{Sym}_j(\mathbb Q)}
        \nu(P)^{-c}\abs{\det(Y+iP)}^{-c}.
\end{equation}
Indeed, group all tuples by the rational row space $E$ of their lattice
coordinates. If the columns of $Q_E$ form a basis of $E\cap\Z^j$,
every tuple in that group is uniquely $WQ_E^{\mathsf T}$ with $W$
independent. Its group contributes $F_{\dim E}(Q_E^{\mathsf T}YQ_E)$.
The Eisenstein expansion in \cite[(B.20)--(B.21)]{CollierMaloney} has
the same grouping, with denominator $\nu(P)$. Subtracting the
lower-rank terms inductively gives \eqref{eq:arithmetic-packing-genus};
the columns of $W$ need not span a primitive sublattice.

To pass from the Gaussian average to a ball, we need a summable bound
for the nonzero frequencies $P$, uniform in $j$. Write \(D(B)=\det(I+B^{\mathsf T}B)\) for a real \(j\times j\) matrix.
\begin{lemma}[Uniform translated grid bound]\label{lem:arithmetic-grid}
Fix \(b_0>0\) and \(s_0>\delta>0\). There is \(\gamma>0\) such that, uniformly for \(b\ge b_0\), \(j\le\delta c\), and \(s\ge s_0c\),
\begin{equation}\label{eq:arithmetic-packing-rowbound}
 \sup_R\sum_{N\in\mathbb Z^{j\times j}}D\bigl(b(N+R)\bigr)^{-s}
 \le 1+O(e^{-\gamma c}),
\end{equation}
where \(R\) ranges over all real matrices.
\end{lemma}
\begin{proof}
Fix the preceding rows and put
$S=I+b^2\sum vv^{\mathsf T}$, writing each row as a column $v$.
Adding a row $w$ multiplies the determinant by $1+b^2w^{\mathsf T}S^{-1}w$.
For a translated Gaussian, Poisson summation bounds the row sum by
$\sqrt{\det S}$ times the unshifted Gaussian sum with $S=I$: the dual
phases have modulus one and $S\succeq I$. Integrating against the gamma
density gives the same comparison for inverse powers. Summing the rows
backwards thus bounds the left side by
\[
 \prod_{h=0}^{j-1} f_{s-h/2},\qquad
 f_u=\sum_{v\in\Z^j}(1+b^2\|v\|^2)^{-u}.
\]

Write $\theta(t)=\sum_{k\in\Z}e^{-b^2tk^2}$. Then $f_u$ is the
average of $\theta(t)^j$ against the gamma density
$t^{u-1}e^{-t}/\Gamma(u)$. For $t\ge T=u/4$, $\theta(t)^j$ is at most $1+O(e^{-\gamma c})$, since $b\ge b_0$,
$j=O(c)$, and $u\ge(s_0-\delta/2)c$. For $t<T$, Poisson summation
makes $\sqrt t\,\theta(t)$ increasing, so this part of the average is at most
\[
 \frac{\theta(T)^jT^{j/2}}{\Gamma(u)}
 \int_0^T t^{u-1-j/2}\,dt
 =\frac{\theta(T)^j T^u}{(u-j/2)\Gamma(u)}
 \ll u^{-1/2}(e/4)^u
\]
by $u-j/2\gg u$ and Stirling's formula. Taking the product of $j=O(c)$
factors proves \eqref{eq:arithmetic-packing-rowbound} after decreasing $\gamma$.
\end{proof}

A rational matrix modulo integral matrices defines a map
$\Z^j\to(\Q/\Z)^j$ whose kernel has index $\nu(P)$. There are at most
$d^{2j}$ kernels of index $d$ by Hermite normal form (at most $d^j$ choices
each for the diagonal and the off-diagonal entries). Each kernel gives a
quotient of order $d$, with $d$ choices for each coordinate character.
Thus at most $d^{3j}$ residue classes have $\nu(P)=d$.

Since $\delta=3/25<1/8$, the grid bound with $s=c/8$ applies to every
residue class. The integral class contributes $1+O(e^{-\gamma c})$,
including $P=0$, and the others contribute
$O(\sum_{d\ge2}d^{3j-c})=O(e^{-\gamma c})$. Hence
\begin{equation}\label{eq:arithmetic-packing-weighted}
 \sum_{0\ne P\in\operatorname{Sym}_j(\mathbb Q)}
 \nu(P)^{-c}D(bP)^{-c/8}=O(e^{-\gamma c}).
\end{equation}
We also need the bound when an invertible matrix $A$ sends $\Z^j$ into a
lattice $U\supseteq\Z^j$ with $[U:\Z^j]=m$. The frequencies in each residue
class are sent injectively by $P\mapsto APA^{\mathsf T}$ into a translate
of $U\otimes U$, which has $m^{2j}$ cosets modulo the integral matrices.
Applying the grid bound to each coset and summing the same residue
weights gives
\begin{equation}\label{eq:arithmetic-packing-enlarged-grid}
 \sum_P\nu(P)^{-c}D(bAPA^{\mathsf T})^{-c/8}\ll m^{2j}.
\end{equation}
Both bounds are uniform for $b$ bounded below by a positive constant.

For real symmetric \(T,B\),
\begin{equation}\label{eq:arithmetic-packing-separate}
 D(T+B)D(T-B)\ge\det(I+2T^2+2B^2)
 \ge\sqrt{D(\sqrt2 T)D(\sqrt2 B)}.
\end{equation}
Indeed, \(\det(I+C+E)\le\det(I+C)\det(I+E)\) for \(C,E\succeq0\):
factor out \(I+C\) and use
\(E^{1/2}(I+C)^{-1}E^{1/2}\preceq E\). Apply this with
\(C=(T+B)^2\) and \(E=(T-B)^2\); their sum dominates both \(2T^2\) and \(2B^2\).

Henceforth $j\le\delta c$. For $Z=Y+iU$ with $Y>0$, continue each summand in
\eqref{eq:arithmetic-packing-genus} as
$\nu(P)^{-c}\det(Z+iP)^{-c/2}\det(Z-iP)^{-c/2}$, using the Gaussian
branches. Factoring out $Y$ and applying \eqref{eq:arithmetic-packing-separate}
with $T=Y^{-1/2}UY^{-1/2}$ and $B=Y^{-1/2}PY^{-1/2}$ bounds its modulus by
\[
 \nu(P)^{-c}(\det Y)^{-c}D\bigl(\sqrt2 P/\|Y\|_{\rm op}\bigr)^{-c/8}.
\]
Indeed $P=Y^{1/2}BY^{1/2}$ gives $\sigma_k(P)\le\|Y\|_{\rm op}\sigma_k(B)$
for every singular value. Equation~\eqref{eq:arithmetic-packing-weighted}
now gives locally uniform convergence. The Gaussian average $F_j$ is
also holomorphic by local Gaussian domination, so equality on real
positive definite matrices extends to the whole tube.

\begin{lemma}[Independent-tuple counts and densities]\label{lem:arithmetic-inversion}
Let $j\le3c/25$ and $e^{-c/100}\le v_i\le c$. For ordered independent tuples, consider either the mean count in balls of volumes $v_i$, divided by $\prod_i v_i$, or its joint density in the volume variables. In either case the zero frequency contributes one and the
nonintegral frequencies contribute $O(e^{-0.3c})$ in total. The integral
frequencies with a given nonempty support depend only on the volumes
in that support. For support size $r$, their total contribution has
absolute value at most
\begin{equation}\label{eq:arithmetic-packing-supported-bound}
 A_r=2(2.1)^r
 \begin{cases}
 (1+2r/9)^{-0.11c},&r\le\sqrt c,\\
 e^{-c/5},&r>\sqrt c .
 \end{cases}
\end{equation}
\end{lemma}
\begin{proof}
Write $w_i=\|x_i\|^2$ and $v_i=\pi^cw_i^c/c!$ for the corresponding
ball volume. The zero frequency gives $\prod_i v_i$ for the cumulative
count and $1$ for the density in volume coordinates. Normalize each by
its zero-frequency value. Set $Z=\operatorname{diag}(z_i)/\pi$, so the
Gaussian factor is $\exp(-\sum_i z_i w_i)$. Invert on the contours $z_i=h_i(1+it_i)$ with $h_i=c/w_i$.
The normalized count and density have the same inversion integral,
\[
 \int_{\R^j} F_j\!\left(\operatorname{diag}(z_i)/\pi\right)
    \prod_i \frac{e^{c(1+it_i)}\,dt_i}{2\pi v_i(1+it_i)^\epsilon},
 \qquad \epsilon=1\ \text{(count)},\quad \epsilon=0\ \text{(density)},
\]
since $dv_i/dw_i=h_iv_i$.

For $e^{-c/100}\le v_i\le c$, Stirling's formula gives
$\pi/\max_i h_i\ge1/3$ for large $c$. Apply
\eqref{eq:arithmetic-packing-separate} with $T=\operatorname{diag}(t_i)$
and $B=\pi H^{-1/2}PH^{-1/2}$, where $H=\operatorname{diag}(h_i)$.
As above, $\sigma_k(B)\ge\sigma_k(P)/3$. Since
$e^c(\pi/h_i)^c/v_i=c!e^c/c^c$, the absolute contribution of frequency
$P$ is at most
\[
 K_c^j\,\nu(P)^{-c}D(\sqrt2 P/3)^{-c/8},\qquad
 K_c=\frac{c!e^c}{2\pi c^c}\int_{\mathbb R}(1+t^2)^{-c/8}\,dt
 =2+o(1)<2.1 .
\]
Here the integral bounds the $T$ factor in each coordinate.
Equation~\eqref{eq:arithmetic-packing-weighted} gives absolute
integrability before inversion, so the tilted measure has a continuous
density. Replacing a ball indicator by $e^{c-h_i\|x_i\|^2}$ gives a factor of $c!e^c/c^c\le3\sqrt c$.

Summing this bound over nonintegral residue
classes gives $O(2.1^j\sum_{d\ge2}d^{3j-c})=O(e^{-0.3c})$, since
$\delta\log 2.1-(1-3\delta)\log 2<-0.3$.
For integral $P$, each zero row and column factors out its exact
zero-frequency contribution. Only the $r$ nonzero rows matter, and
$D(\sqrt2 P/3)\ge1+2\|P\|_F^2/9\ge1+2r/9$.
For $r\le\sqrt c$, reserve $0.11c$ of the determinant exponent for
this bound; the remaining $0.015c$ suffices to sum the $r$-dimensional
grid by \ResultRef{lem:arithmetic-grid}. For $r>\sqrt c$, reserving
$c/250$ already gives $(1+2r/9)^{-c/250}\le e^{-c/5}$ for large $c$.
The remaining $0.121c$ exceeds $r$ by at least $0.001c$, so the grid
sum is again at most two. This proves \eqref{eq:arithmetic-packing-supported-bound}.
\end{proof}

Specialize all the ball volumes to $V$, where $e^{-c/100}\le V\le c$.
After normalization each $r$-element support contributes
the same $E_r$, independent of $j$, with $E_0=1$ and $|E_r|\le A_r$.
Each set gives $2^j j!$ signed orderings, so
\begin{equation}\label{eq:arithmetic-packing-support}
 \mathbb E I_j=\frac{\lambda^j}{j!}
 \left(\sum_{r=0}^j\binom{j}{r}E_r+O(e^{-0.3c})\right).
\end{equation}

\paragraph{Mean of the truncated sum.}
For $K=\lfloor\delta c\rfloor$ or $\lfloor\delta c\rfloor-1$, put
$S_K=\sum_{j=0}^K(-1)^j I_j$. We show that, uniformly for $1\le V\le c/16$,
\begin{equation}\label{eq:arithmetic-truncated-mean}
 \mathbb E S_K=e^{-\lambda}(1+O(e^{-\kappa c})).
\end{equation}
By \eqref{eq:arithmetic-packing-support} and $\binom jr/j!=1/(r!(j-r)!)$,
\[
 \mathbb E S_K=\sum_{r+m\le K}E_r\frac{(-\lambda)^{r+m}}{r!m!}
                +O(e^{\lambda-0.3c}).
\]
Put $C=\sum_{r=1}^K |E_r|(3\lambda)^r/r!$. In
\eqref{eq:arithmetic-packing-supported-bound} the terms with $r\le\sqrt c$
contribute at most $e^{O(\sqrt c\log c)}(11/9)^{-0.11c}$, and
the rest contribute at most $2e^{6.3\lambda-c/5}$. Hence $C$ is exponentially
small for $\lambda\le c/32$, since $6.3/32<1/5$.

Extending the sum over $m$ to infinity for each $r\le K$ gives
$e^{-\lambda}\sum_{r=0}^K E_r(-\lambda)^r/r!
=e^{-\lambda}(1+O(C))$, since $E_0=1$.
On the added terms $r+m>K$, use $1\le3^{r+m-K}$.
Their total absolute value is at most $3^{-K}e^{3\lambda}(1+C)$,
exponentially small relative to $e^{-\lambda}$ since
$\delta\log3>4/32$. The remaining error $O(e^{\lambda-0.3c})$ is
$e^{-\lambda}O(e^{-0.2375c})$ since $2\lambda\le c/16$.
This proves \eqref{eq:arithmetic-truncated-mean}.

\subsection{Short pairs in the span of an independent tuple}
\begin{lemma}[Short pairs in the span]\label{lem:arithmetic-span}
For
$1\le j\le\delta c$ and $e^{-c/100}\le V\le c$, we have
\begin{equation}\label{eq:arithmetic-packing-bad-subsets}
 \mathbb E B_j\ll\frac{\lambda^j}{j!}e^{-0.09c}.
\end{equation}
\end{lemma}
\begin{proof}
Let $R$ be the ball radius, $h=c/R^2$, and $b=\pi/h$. In a lattice basis
$B$, write an ordered independent tuple as $X=BM$ with $M$ integral.
The tuple is primitive if its columns generate the lattice in their real
span. By Smith normal form, this holds exactly when the rows of $M$
generate $\Z^j$.

If the tuple is nonprimitive, the rows of $M$ lie in a prime-index sublattice of $\Z^j$.
At index $p$ there are at most $2p^{j-1}$ such sublattices, the hyperplanes
modulo $p$. If the rows of $H$ form a basis of such a sublattice, write
$X=WH$. The genus formula replaces $Z$ by $HZH^{\mathsf T}$. Factoring
out $H$ contributes $p^{-2c}$ and sends $P$ to $H^{-1}PH^{-\mathsf T}$.
Applying \eqref{eq:arithmetic-packing-enlarged-grid} with $A=H^{-1}$ and
$m=p$, the inversion bound gives an expected count of
\[
 \ll V^j(2.1)^j\sum_{p\ {\rm prime}}p^{-2c+3j-1}
 \ll V^j e^{-0.09c}.
\]

If $X$ is primitive, every additional pair in its span has a representative
$Xa$ with $a\in\mathbb Z^j\setminus\{0,\pm e_1,\ldots,\pm e_j\}$.
For fixed $a$, use the Gaussian majorant at $h/2$ for $Xa$ and at $h$
for its $l=|\operatorname{supp}(a)|$ participating columns.
Set $Y_0=I+aa^{\mathsf T}/2$ and $d=\det Y_0=1+\|a\|^2/2$.
Invert the ball indicators on the remaining $j-l$ columns as in
\ResultRef{lem:arithmetic-inversion}. On those coordinates $Y_0$ is
the identity, so each contour factor is at most $2.1$.
Factoring $Y_0/b$ from the determinant gives $b^{jc}d^{-c}$ and
transforms $P$ to $P'=bY_0^{-1/2}PY_0^{-1/2}$. By
\eqref{eq:arithmetic-packing-separate}, the expected count divided by
$V^j$ is thus at most
\[
 e^{c/2}(3\sqrt c)^l(2.1)^{j-l}d^{-c}
       \sum_P\nu(P)^{-c}D(\sqrt2 P')^{-c/8}.
\]
The Gaussian majorant contributes $e^{c/2}$ for $Xa$ and $3\sqrt c$ for each participating column.
For $d<8$, the transformed singular values dominate those of $bP/d$,
and $b/d\ge1/24$, so the frequency sum is bounded by
\eqref{eq:arithmetic-packing-weighted} and the zero term.
Here $\|a\|^2<14$, giving bounded support and polynomially many choices
of $a$. Since $d\ge2$, their total relative contribution is
$\exp((1/2-\log 2+\delta\log 2.1)c+O(\log c))=O(e^{-0.1c})$.

For $d\ge8$, contract each frequency on both sides by $Y_0^{-1/2}$
once more. This only decreases its singular values, and
$Y_0^{-1}=I-aa^{\mathsf T}/(2d)$ now maps $\mathbb Z^j$ into
$\mathbb Z^j+\mathbb Z a/(2d)$, of index at most $2d$ over $\mathbb Z^j$.
Equation~\eqref{eq:arithmetic-packing-enlarged-grid} with
$A=Y_0^{-1}$ and $m\le 2d$ therefore gives an expected count of
\[
 O\!\left(V^j12^j e^{c/2}c^{l/2}d^{-c+2j}\right).
\]
By concavity of $\log(1+x/2)$ and $l\le\delta c$,
\[
 d^{c/8}\ge (1+l/2)^{c/8}
 \ge (1+\delta c/2)^{l/(8\delta)}\ge c^{l/2}
\]
for large $c$, since $1/(8\delta)>1/2$.
Also $\sum_a d^{-c/8}\le2$ by restricting
\eqref{eq:arithmetic-packing-rowbound} to matrices with first row $a$
and all other rows zero, at $b=1/\sqrt2$.
After using these two bounds the remaining power of $d$ is at most
$-c/2$, since $2j+c/4\le c/2$. The total is
$O(V^j12^{\delta c}e^{c/2}8^{-c/2})=O(V^j e^{-0.09c})$.
Dividing the three tuple counts by $2^j j!$ proves
\eqref{eq:arithmetic-packing-bad-subsets}.
\end{proof}

\section{Lattice layers with alternating-group symmetry}\label{app:alternating-packing}
In \ResultRef{thm:alternating-packing} the alternating group acts by
Euclidean isometries. The compatible involution on a Narain lattice
need not preserve this action.

\subsection{The permutation action and its lattice layers}\label{par:alternating-layers}
For large $n=2c$, a faithful orthogonal $\operatorname{Alt}(n)$-action on $\R^n$ is the coordinate action. Indeed, inducing a complex irreducible constituent to $S_n$ gives degree at most $2n$. By Rasala's classification \cite{RasalaDegrees} and reciprocity, it comes from the trivial or deleted permutation representation, up to sign. Their sign twists restrict identically, and double transitivity makes the deleted representation irreducible. Faithfulness and dimension force one deleted summand and one fixed line.

For an invariant lattice $L$, double transitivity makes $A=\{t:t(e_i-e_j)\in L\}$ independent of $i\ne j$. Every coordinate difference of $x\in L$ lies in $A$: for $y=x-(123)x$, one has $y-(145)y=(x_1-x_3)(e_1-e_4)$. Thus $A$ is nonzero and discrete. Scale it to $\Z$. With $R=A_{n-1}$ and $W=\operatorname{span}R$, we have $R\subseteq L\cap W\subseteq\operatorname{pr}_W L\subseteq R^*$.

Identify $R^*/R$ with $\Z/n\Z$ as in \eqref{eq:an-residue-defect}. Write $(L\cap W)/R=d\Z/n\Z$. The height projection identifies $L/(L\cap W)$ with an infinite cyclic subgroup of the normal line. Let $h$ be its positive generator and $b\bmod d$ the horizontal residue of a lift to $L$. Then
\[
 L=\{(u,lh):l\in\Z,\ u\in R^*,\ [u]\equiv lb\pmod d\}.
\]
Conversely every $d\mid n$, $b\bmod d$, $h>0$ gives such a lattice. Coordinate permutations fix every residue and hence preserve $L$. Reversing height replaces $b$ by $-b$. The horizontal index $n/d$ gives covolume $dh/\sqrt n$. The least squared length at nonzero height $lh$ is $l^2h^2+\min_{i\equiv lb\bmod d}f_i$, where $f_i=i(n-i)/n$ for $0\le i<n$.

\subsection{Counting Euclidean extremes}\label{par:alternating-count}
The horizontal roots have squared length two. Since $f_i>2$ for $3\le i\le n-3$, a shortest vector outside the central layer has residue $0$, $\pm1$, or $\pm2$. For each of these three types, only the smallest attainable absolute height matters. The minimum is therefore the least of at most four affine functions of $h^2$, including the constant contribution from the central layer. If only one branch realizes the minimum $s$, every shortest vector $x$ has the same squared height $a$. The nonzero quadratic form $x\mapsto s\,x_{\rm vert}^2-a\|x\|^2$ then vanishes on the shell. Perfection therefore requires a tie. Two distinct branches meet at most once, so each $(d,b)$ gives at most six candidate heights and $d\le4$ gives only $O(1)$ candidates in all.

For $d\ge5$ the central minimum is two. Perfection requires a shortest vector with both components nonzero to span the mixed terms. Its residue $\pm1$ or $\pm2$ is divisible by $g=\gcd(b,d)$, so $g\le2$. Put $D=d/g$ and choose $1\le u\le D/2$ congruent to
$\pm(b/g)^{-1}\pmod D$. Index these parameters by the integer $j=nu/D$,
which exists since $D\mid n$. For fixed $g$, reducing $j/n$ to lowest
terms recovers $u,D$, hence $d=gD$ and $b$ up to sign modulo $d$.

A shortest vector of residue $\pm2$ must lie close to the central layer.
Indeed, if its height is $kh$, comparison with a root and the vertical
vector of height $Dh$ gives
\begin{equation}\label{eq:alternating-layer-lengths}
 f_2+k^2h^2\le\min\{2,D^2h^2\},
 \qquad \frac{k^2}{D^2}\le1-\frac{f_2}{2}=\frac2n .
\end{equation}
Multiplying the residue congruence $k(b/g)\equiv\pm2/g\pmod D$
by the inverse represented by $\pm u$ gives
$\operatorname{dist}((2/g)j,n\Z)\le n|k|/D\le\sqrt{2n}$.
As $j$ ranges from $1$ to $n/2$ and $g\in\{1,2\}$, this allows
only $O(\sqrt n)$ integers. Outside these exceptions the mixed
shortest vector required by perfection has residue $\pm1$, so $g=1$.

For every nonexceptional $j$, the $n$ type-one lines and the vertical
line are too few for perfection. Thus a horizontal root must tie with
a type-one vector, forcing $h=h_0=\sqrt{2-f_1}/u$. At this height the
vertical length $dh_0$ exceeds $\sqrt2$ since $d/u\ge2$, and
\eqref{eq:alternating-layer-lengths} rules out a lower minimum of type two.
The $n$ type-one vectors at height $uh_0$ have squared length two and
pairwise differences that are horizontal roots. Together with the origin
they form a regular simplex whose edges generate a full-rank $A_n$ of
the same minimum as $L$, giving extremality by \ResultRef{lem:dn-root-shell}.

Every integer $1\le j<n/2$ gives a coprime parameter pair by reducing
$j/n=u/d$ and inverting $u$ modulo $d$. Apart from the exceptions above,
each gives one extreme of squared minimum two and reciprocal covolume
$\sqrt n/(dh_0)=j/\sqrt{n+1}$. Distinct $j$ therefore give distinct
similarity classes. Including the $O(\sqrt n)$ exceptional candidates,
the number of extreme Euclidean similarity classes is $n/2+O(\sqrt n)$.

\subsection{Comparison of packing densities}\label{par:alternating-density}
In the layer normalization a lattice of squared minimum $s$ has density relative to $D_n^+$
\[
 Q=(s/2)^{n/2}\frac{\sqrt n}{dh}.
\]
The vertical vector gives $dh\ge g\sqrt s$, so
$Q\le(\sqrt{n/2}/g)(s/2)^{(n-1)/2}$. Since $s\le2$, this is at most
$\sqrt n/2$ for $g\ge2$ and exponentially smaller for $s\le3/2$.
In the remaining case $g=1$, $s>3/2$, we have $d>1$ since $f_1<1$.
A type-one vector occurs within $d/2$ layers, so $s\le f_1+(dh/2)^2$.
Consequently
\[
 Q\le\frac{\sqrt n}{2}\frac{(s/2)^{n/2}}{\sqrt{s-f_1}}
 \le\frac{\sqrt n}{2\sqrt{2-f_1}}<\frac{\sqrt n}{2},
\]
as $s^n/(s-f_1)$ increases on $[3/2,2]$ for large $n$.
Among the last $O(\sqrt n)+1$ indices below $n/2$, choose the implied
constant large enough to include a nonexceptional $j$. Its density ratio
$j/\sqrt{n+1}=\sqrt n/2-O(1)$ gives the matching lower bound.

\section{Criteria for a common Narain and Euclidean packing optimum}
\label{app:common-packing}
At covolume one in rank $n=2c$, the Euclidean and Narain packing optima
agree exactly when some lattice of squared minimum $\gamma_n$ admits a
compatible split form.

\subsection{Parity classes, covering radii, and lattice neighbors}\label{subsec:spin-residue-neighbors}

Fix a lattice $L$ of shortest length $\lambda_1$. If $y$ is shortest in
a nonzero class modulo $2L$, then $L+\Z(y/2)$ has half the covolume of
$L$ and its new coset has shortest length $\|y\|/2$. Thus
\begin{equation}\label{eq:half-coset-density}
 \frac{D(L+\Z(y/2))}{D(L)}
 =2\min\left\{1,\frac{\|y\|}{2\lambda_1}\right\}^{n}.
\end{equation}

If a covolume-one lattice $L$ of rank $2c$ has more than half the
optimal Euclidean packing density, it suffices to test integral spin
on vectors shorter than $2\lambda_1$. Indeed, fix a balanced orthogonal
involution $J$ and put $s(x)=\langle x,Jx\rangle/2$. A shortest vector
$x$ of nonintegral spin is shortest in its class modulo $2L$: if $y$
were a shorter representative, then $y$ and $(x\pm y)/2$ would all be
shorter, forcing $s(x)=2s((x+y)/2)+2s((x-y)/2)-s(y)$ to be integral.
If $\|x\|\ge2\lambda_1$, adjoining $x/2$ would double the density by
\eqref{eq:half-coset-density}. Thus the finite test detects any
failure of integrality. When it passes, polarization and covolume one
give an even unimodular split form.

\begin{lemma}[A covering-radius obstruction to a common packing optimum]
\label{lem:covering-radius-obstruction}
Let $L$ be a Euclidean lattice of rank $n>2$ with shortest length
$\lambda_1$, covering radius $\rho$, and packing density $D(L)$. Write
$D_{\mathrm E}(n)$ for the optimal Euclidean lattice packing density. Then
\[
  \frac{D_{\mathrm E}(n)}{D(L)}\ge
     2\min\left\{1,\frac{3\rho^2}{4\lambda_1^2}\right\}^{n/2}.
\]
In particular, every Euclidean global packing maximizer satisfies
$\rho/\lambda_1<2^{1-1/n}/\sqrt{3}$.
\end{lemma}
\begin{proof}
Take a deep hole $x$, a lattice point $u$ nearest to $2x$, and a shortest
$y\in u+2L$. Both $(u\pm y)/2$ are lattice points, so each is at distance
at least $\rho$ from $x$. The sum of the two squared distances gives
\[
 4\rho^2\le\|2x-u\|^2+\|y\|^2\le\rho^2+\|y\|^2.
\]
Thus $\|y\|^2\ge3\rho^2$, so $y$ represents a nonzero class and
\eqref{eq:half-coset-density} gives the bound. At a Euclidean optimizer,
the extension cannot improve the density, so
$\|y\|^2/\lambda_1^2\le4^{1-1/n}$. Euclidean perfection makes the
minimum-one Gram matrix rational, as in
\ResultRef{cor:hermite-square-obstruction}. Thus $\|y\|^2/\lambda_1^2$ is rational, whereas
$4^{1-1/n}=4/2^{2/n}$ is irrational for $n>2$. Combining the strict
upper bound with $3\rho^2\le\|y\|^2$ gives the claim.
\end{proof}

Two lattices are 2-neighbors if their intersection has index two in each.
Fix a compatible involution $J$, write $B(x,y)=\langle x,Jy\rangle$,
$s(x)=B(x,x)/2$, and let $m$ be the squared minimum of $L$.
In a nonzero class $a=x+2L$, spin has fixed parity. The two spin
residues modulo four distinguish the two lifts to neighbors with intersection
$K=\{v\in L:B(x,v)\equiv0\pmod2\}$ obtained by adjoining $y/2$ for $y\in a$.

\begin{proposition}[A neighbor from a missing spin residue]\label{prop:missing-spin-neighbor}
Suppose one of these residues is absent among the lifts $y\in a$
of squared length at most $4m$. There is a covolume-one neighbor whose
nonzero vectors of squared length at most $m$ are precisely the shortest vectors $v$
of $L$ with $B(x,v)$ even. If the missing residue is zero, this neighbor
is compatible with the same involution $J$.
\end{proposition}
\begin{proof}
Since $x\notin2L$, unimodularity makes $v\mapsto B(x,v)\bmod2$
surjective on $L$. The identity
\[
 s(x+2v)\equiv s(x)+2B(x,v)\pmod4
\]
lets us choose $y\in x+2L$ with the missing residue. The neighbor is
$K\cup(y/2+K)$: indeed $y\in K$ by evenness, while $y/2\notin L$.
Thus both lattices contain $K$ with index two and have the same covolume.
For $k\in K$, the identity gives $s(y+2k)\equiv s(y)\pmod4$,
so the hypothesis gives $\|y/2+k\|^2>m$. This leaves exactly the
shortest vectors in $K$. If the residue is zero, $s(y/2+k)=s(y+2k)/4$
is integral. The neighbor is therefore even for $B$ and, by covolume one, unimodular.
\end{proof}

At a Narain maximizer, fewer than $n(n+1)/2$ surviving pairs force a
strictly larger Euclidean optimum: the neighbor either improves the
minimum or ties it with too few pairs for perfection. If the optima
coincide, start with a Narain maximizer having the fewest shortest pairs.
A neighbor losing even one pair is then Euclidean optimal and admits
no Narain structure.

\paragraph{Covering radius of a Narain maximizer.}
Among the charge-$c$ Narain maximizers, choose one with the fewest shortest
pairs. For $c\ge2$ its covering radius satisfies $3\rho^2\le8m$.
Let $U\subseteq L/2L$ be the span of its shortest-vector classes and put
$q=s\bmod2$. Every even-spin class outside $U^\perp$ has a lift of
squared length at most $4m$: otherwise its residue-zero neighbor would
lose a shortest pair while remaining compatible with $J$.

Fix $a\ne0$ in $L/2L$. In hyperbolic coordinates $q(x,y)=x\cdot y$,
so more than half the classes have even spin. The affine functional
$q(u+a)-q(u)=B(a,u)+q(a)$ is nonconstant. Translation by $a$ pairs the
even and odd classes on the half where this functional is one.
Consequently more than a quarter of the classes satisfy
$q(u)=q(u+a)=0$. Relative perfection and positive balance give at
least $c^2+1$ shortest pairs, with distinct classes by the parallelogram
identity. Hence $\dim U\ge3$, and $U^\perp$ and $a+U^\perp$ together
cover at most a quarter of the classes. We may therefore choose $u$
with $u,u+a$ both even and both outside $U^\perp$.

Take lifts $v,w$ of these two classes of squared length at most $4m$.
Both $v+w$ and $v-w$ represent $a$, and their average squared length is
at most $8m$. Thus every nonzero class has a lift of squared length at
most $8m$. The deep-hole argument in
\ResultRef{lem:covering-radius-obstruction} gives a class whose shortest
lift has squared length at least $3\rho^2$, so $3\rho^2\le8m$.

\subsection{Gap bounds from lattice endomorphisms}

The rank bound below uses the trace--determinant argument of
Ivanyos, Lelkes, and R\'onyai \cite[proof of Theorem~3]{IvanyosLelkesRonyai}.

\begin{proposition}[Complementary rank bound]\label{prop:packing-short-endomorphisms}
Let $T$ preserve a rank-$n$ lattice $L$ in the sense that $T(L)\subseteq L$,
with $0<r=\operatorname{rank}T<n$ and $t=n-r$. Divide the product of
the nonzero singular values of $T$ by the index $[L\cap\operatorname{im}T:T(L)]$,
and denote the quotient by $H$. Then
\[
 \lambda_1(L)\lambda_1(L^*)\le
 \min\{\gamma_r H^{1/r},\ \gamma_t H^{1/t}\}.
\]
In particular $H\le(\|T\|_{\mathrm F}/\sqrt r)^r$.
\end{proposition}
\begin{proof}
Rescale $L$ to covolume one, which preserves the index and the dual
minimum product. Put $A=L\cap\ker T$ and $B=L\cap\operatorname{im}T$.
The projection of $L$ onto $(\ker T)^\perp$ has covolume
$1/\covol(A)$. Its image under $T$ has covolume
$[B:T(L)]\covol(B)$. The volume multiplier is the product of the
nonzero singular values, so $H=\covol(A)\covol(B)$.

Pair $B$ with $L^*\cap A^\perp$ in rank $r$, and $A$ with
$L^*\cap B^\perp$ in rank $t$. For each primitive section $S=A,B$,
$L^*\cap S^\perp$ is dual to the projection of $L$ onto $S^\perp$
and has covolume $\covol(S)$. Hence each pair has covolume product
$H$. Multiplying its two Hermite bounds gives the asserted inequality
in that rank. AM--GM on the squared singular values gives the final estimate.
\end{proof}

For a Narain lattice, $L^*=JL$ makes the product $\lambda_1(L)^2$.
Apply the proposition to $T=I-g$ for a symmetry $g$. A reflection gives $T$ rank one and singular value two, so
$2\Delta_1=\lambda_1(L)^2\le2$, recovering \ResultRef{lem:mirror-gap}. For a rotation through $\theta$ in a single
plane ($n>2$), both nonzero singular values are $2|\sin(\theta/2)|$, so
\[
 \lambda_1(L)^2\le\frac{4}{\sqrt3}|\sin(\theta/2)|
 \qquad(\gamma_2=2/\sqrt3).
\]
If the rotation has order $k\ge3$, some power has angle $2\pi/k$ and gives
$\lambda_1(L)^2\le2$. This excludes such rotations at a Narain optimizer
for $c\ge6$ by \ResultRef{cor:reflection-free-gap-optimizers}.

\subsection{Arithmetic restrictions on spin}

Let $r(L)$ be the largest rank of a subgroup on which some balanced
orthogonal involution gives integral spin. Perfection makes the following
criterion applicable to every Euclidean optimizer.

\begin{proposition}[Rank of integral spin]\label{prop:common-packing-spin-rank}
Let $L$ have covolume one, rank $2c$, and Gram matrix $hP$, where $h$
is its squared minimum and $P$ is rational. Then $r(L)=c$ if
$h^2\notin\Q$, and $r(L)=2c$ otherwise.
\end{proposition}
\begin{proof}
Exchanging a rational $c$-plane isometrically with its orthogonal
complement gives spin zero on a subgroup of rank $c$. If integral spin
holds on a subgroup of larger rank, its span $W$ meets the positive
eigenspace of $J$. Thus the compression of $hJ$ to $W$ has eigenvalue
$h$. In a subgroup basis its matrix is $P_W^{-1}H_W$, where $P_W$ is
the restricted Gram matrix of $P$ and $H_W=(\langle e_i,Je_j\rangle)$
is integral by polarization. This rational self-adjoint compression has only real eigenvalues,
including every conjugate of $h$. Since $h^{2c}=1/\det P\in\Q$,
its real conjugates lie in $\{h,-h\}$. All conjugates of $h^2$ therefore
equal $h^2$, so $h^2\in\Q$.

Conversely, suppose $t=h^2\in\Q$. It suffices to find a rational
$P$-self-adjoint map $T$ with eigenvalues $\pm h$ of equal multiplicity.
Then $J=T/h$ is a balanced involution with rational split Gram matrix
$PT$, so the spin is integral on $mL$ for some positive integer $m$. For rational $h$ take signs
$\pm h$ in a rational orthogonal basis.

For irrational $h$, the same construction works on each plane spanned
by nonzero rational $e,f$ with $P[f]=tP[e]$: set $Te=f$ and $Tf=te$.
The norm identity gives self-adjointness even when $e,f$ are not
orthogonal. In dimension at least six, choose $e\ne0$ and take $f$
in $e^\perp$, then split off their plane. This is possible because a
positive definite rational form of dimension at least four represents every
positive rational number, by Meyer's theorem applied after adjoining
its negative \cite[Corollary~6.3]{SchulzePillotQuadraticNotes}.

The determinant starts in squareclass $t^c$ since $\det P=t^{-c}$.
Each orthogonal plane removed has determinant $tP[e]^2$, so a remainder
of dimension $2k$ has determinant in squareclass $t^k$. In dimension
two, diagonalization therefore gives a form similar over $\Q$ to
$\langle1,t\rangle$, on which we can exchange the two basis lines as
above. In dimension four the determinant is a square. Choose $e,f$ as above, now allowing $f$ anywhere in the space.
They are independent since $t$ is nonsquare. Their plane and its
orthogonal complement have the same determinant squareclass, so they
are rationally similar: any binary form $\langle a,b\rangle$ is similar
to $\langle1,ab\rangle$. Transporting $T$ across this similarity
completes the construction.
\end{proof}

For $E_6$, $\gamma_6^2=4/\sqrt[3]{3}$ is irrational, so $r(E_6)=3$.

\begin{proposition}[Packing with spins in a real quadratic order]\label{prop:common-packing-relaxed}
Let $R\subset\R$ be an order in a real quadratic field. Among covolume-one
lattices admitting a balanced orthogonal involution $J$ with
$\langle x,Jx\rangle/2\in R$ for every lattice vector $x$, the supremal
packing density in each charge is the Euclidean lattice packing optimum. On any such
lattice whose Gram matrix is rational up to scale, every such $J$
already defines a Narain structure. The supremum is attained exactly when
some Euclidean lattice packing optimizer admits a Narain structure.
\end{proposition}
\begin{proof}
For the split spin $(u,v)\mapsto u\cdot v$, each lattice $A\Z^{2c}$ with
$A\in\mathrm{SL}_{2c}(R)$ has spins in $R$. These lattices are dense
among covolume-one lattices: $R$ is dense in $\R$, and elementary shears
generate $\mathrm{SL}_{2c}(\R)$. Continuity of the minimum gives the supremum.

Now suppose $G=hP$ with $h>0$ and $P$ rational. In this lattice basis the split Gram matrix $H=GJ$ has entries
in $R$, diagonal in $2R$, and determinant $(-1)^c$. Compatibility gives
$HP^{-1}H=tP$ for $t=h^2$. Thus $t$ lies in the quadratic field.
Writing a prime for conjugation, the conjugate identity gives $t'>0$,
and $t^c=1/\det P\in\Q$ gives $t'=t$. Hence $H$ and $H'$ are both
isometries from $tP$ to $P^{-1}$.

Write $R=\Z+\Z\omega$ and $\delta=\omega-\omega'$. The discriminant
$\delta^2$ is a positive nonsquare integer congruent to zero or one
modulo four, so $|\delta|\ge\sqrt5>2$. For every $a\in R$,
$(a-a')/\delta$ is its integral $\omega$-coefficient. Thus
$B=(H-H')/\delta$ is integral and has operator norm at most
$2/|\delta|<1$. For the domain metric $tP$ and target metric $P^{-1}$, its adjoint is
\[
 B^*=(tP)^{-1}B^TP^{-1}=(H^{-1}-(H')^{-1})/\delta.
\]
This is integral since $\det H=(-1)^c$. The eigenvalues of $B^*B$ lie in $[0,1)$, so
$\det(I-B^*B)$ is a positive integer at most one. Its eigenvalue factors
are all at most one, hence all equal one and $B=0$. Now $H=H'$, and its entries and
half-diagonal entries belong to $R\cap\Q=\Z$. This gives the required
even unimodular split form. Every Euclidean lattice packing optimizer is perfect,
hence rational up to scale. Conversely, an optimizer admitting a Narain
structure qualifies because $\Z\subset R$.
\end{proof}

\section{Finite-degree parity bounds}\label{sec:parity-endpoint}
\subsection{Quadrature bounds in rank seventeen}
Write $n=17$, $N=2^n-1$, $t=2\pi r^2$, and $C=2\pi d$.
For $1<h\le4$, let $C_{D,h}$ be the infimum of the cutoffs $C$
certified by \ResultRef{prop:radial-berge-martinet} using
$f(r)=e^{-t/2}P(t)$, where $P$ is a linear combination of
$L_j^{15/2}$ for odd $j\le D$ and $P(t)\le0$ for $t\ge hC$.

\begin{proposition}[Rank-seventeen quadrature bounds]\label{prop:rank17-quadratures}
\[
 C_{71,2.38}\ge19.101,\qquad C_{71,2.5}\ge19.09209.
\]
\end{proposition}
\begin{proof}
Let $b$ be the supremum of the sum of $\max(f,0)$ over antipodal pairs in one nonzero parity class of a lattice of squared minimum at least $d$. At any $t_i\ge C$ a rectangular lattice can realize
that radius as its minimum. At $t_i\ge2C$ a scaled $D_{17}$ realizes
$17$ pairs there in one class (the vectors $\pm2e_j$), with squared
minimum $t_i/(4\pi)\ge d$. Thus $P(t_i)\le b e^{t_i/2}/k_i$,
where $k_i=1$ below $2C$ and $17$ thereafter.

At each stated cutoff the quadrature data in the computational archive
give positive rational weights $w_i$ at rational nodes $t_i\ge C$ with
$P(0)+\sum_iw_iP(t_i)=0$ on the specified odd Laguerre space.
Discarding the nonpositive tail gives
\[
 0\le f(0)+b\sum_{t_i<hC}w_i e^{t_i/2}/k_i\le f(0)+2Nb .
\]
The last inequality follows by rational Taylor bounds at the listed
nodes, whereas a certificate requires $f(0)+2Nb<0$. A test at any
smaller cutoff would also work here: increasing $C$ restricts the
lattices in the parity budget and shortens the required tail $[hC,\infty)$.
\end{proof}

\subsection{Dual measures and finite-degree convergence}
Fix $n\ge2$, put $p=n/2$, $N=2^n-1$, and $t=2\pi |x|^2$,
and let $B=B_n$ be the infimum of the
thresholds in \ResultRef{prop:radial-berge-martinet}. Averaging over
rotations allows us to use real radial test functions throughout. Write
$b_d(f)$ for the supremum, over lattices of squared minimum at least
$d$ and their nonzero parity classes, of the sum of $\max(f(v),0)$ over
the antipodal pairs in one class. A strict test at $d$ satisfies
\[
 \widehat f=-f,\qquad f(x)\le0\quad(|x|^2\ge4d),\qquad
 f(0)+2N b_d(f)<0.
\]

\begin{lemma}[Dual measure for the parity bound]\label{lem:parity-endpoint-duality}
If $8\pi d>p$, either a finite-degree Laguerre test certifies $d$ or there is a positive tempered radial measure
\[
 \widehat\mu=\mu=\delta_0+2N\sigma+\tau,
 \qquad \operatorname{supp}\tau\subseteq\{|x|^2\ge4d\},\qquad \tau\ge0 .
\]
Here $\sigma$ belongs to the closed convex hull of the following measures.
Choose any subset of the antipodal pairs in one admissible nonzero
parity class with radii in $[\sqrt d,2\sqrt d]$, and put unit mass
uniformly on each corresponding sphere, counting multiplicities.
At $d=B$ the measure exists and $\operatorname{supp}\tau$ is unbounded.
\end{lemma}
\begin{proof}
Let $H_d$ be the closed convex hull in the statement. It is weakly
compact because its measures are supported on the fixed annulus and
have mass at most $5^n$. Indeed, the selected lattice points are
at pairwise distance at most $4\sqrt d$, whereas a nonzero difference
in $5L$ has length at least $5\sqrt d$. Thus their residues are distinct. For $f$ with the tail sign, selecting exactly the pairs
with positive $f$ in each class gives
\[
 b_d(f)=\max_{\sigma\in H_d}\int f\,d\sigma.
\]
A strict test would therefore give $\int f\,d\mu\le f(0)+2Nb_d(f)<0$,
whereas Fourier invariance makes this integral zero.

Consider the measures $\mu=\delta_0+2N\sigma+\tau$ with $\sigma\in H_d$
and $\tau$ a finite positive sum of uniform tail sphere measures.
On the first $j$ odd Laguerre functions, their integrals form a convex
set in $\mathbb R^j$. If zero is outside its closure, strict separation gives a Laguerre test $f$ whose integral is uniformly negative.
Arbitrary mass on any tail sphere forces $f\le0$ there, and taking $\tau=0$
gives $f(0)+2Nb_d(f)<0$. Hence, if no finite-degree test exists, we can
choose $\mu_j$ with its first $j$ integrals all smaller than $1/j$ in
absolute value.

To pass to a limit, weight $\mu_j$ by the Gaussian $G(x)=e^{-\pi|x|^2}$.
The resulting measures $\nu_j$ have bounded mass: the first odd polynomial
$t-p$ has integral tending to zero and satisfies $t-p\ge8\pi d-p>0$ on the
tail, while the part off the tail has bounded mass. Each monic odd Laguerre
polynomial likewise has bounded integral and grows like its leading power
of $t$. The odd moments bound the intervening even moments. Take a weak limit
of $\nu_j$ along a subsequence on which $\sigma_j$ converges in $H_d$.
The higher moment bounds give convergence of each polynomial integral,
and the Gaussian-weighted tail parts stay positive and supported on
the closed tail. Dividing the limit by $G$ gives a measure of the stated
form that annihilates all odd Laguerre functions. By
\ResultRef{lem:parity-gaussian-invariance} it is tempered and Fourier invariant.

To apply the alternative at $B$, take $r^2=p/(4\pi)$. The ball of radius
$r$ has volume at most $e^p\int_{\R^n} e^{-4\pi |x|^2}\,dx=(e/4)^p<1$.
By Siegel's mean value theorem \cite{SiegelMean1945} and invariance of Haar
probability under duality, the expected total number of antipodal pairs
in the ball, counted in $L$ and $L^*$ together, equals its volume.
This is less than one, so some dual pair avoids the ball away from zero. Consequently
$B\ge\gamma'_n\ge r^2$ and $8\pi B\ge2p>p$.
The threshold $B$ is finite: a positive multiple of $L_3^{p-1}$ minus
a sufficiently large multiple of $L_1^{p-1}$ is negative at zero and
at all sufficiently large $t$. Its Gaussian multiple has zero parity
budget for all sufficiently large $d$.

A strict test at $B$ would persist just below $B$. Indeed, adding a
small positive multiple of $G(p-t)$ keeps the budget strict and makes
$f$ negative at $|x|^2=4B$. For $d$ just below $B$ the tail sign thus
persists. Scaling a lattice of squared minimum at least $d$ by $\sqrt{B/d}$
moves each contributing pair by $o(1)$ uniformly, and the same bound modulo $5L$ applies to their number. The budget remains strict, contradicting the
definition of $B$. The measure therefore exists at $B$. Its tail must
have unbounded support: otherwise $\widehat\mu$ would be continuous,
whereas $\mu$ has an atom at zero.
\end{proof}

\begin{lemma}[Gaussian moments and translation bounds]\label{lem:parity-gaussian-invariance}
Let $\mu$ be a positive radial measure on $\R^n$. Suppose that
$\nu=G\mu$, $G(x)=e^{-\pi |x|^2}$, has finite polynomial moments
and $\int L_k^{p-1}(t)\,d\nu=0$ for each odd $k$.
Then $\int e^{\epsilon t}\,d\nu<\infty$ for some $\epsilon>0$,
$\sup_y\mu(B(y,1))<\infty$, and $\widehat\mu=\mu$ as tempered distributions.
\end{lemma}
\begin{proof}
The roots of the degree-$k$ Laguerre polynomial lie in
$[0,b_k]$, $b_k=4k+2p+2$, by the row sums of its Jacobi matrix
(diagonal $2j+p$, off-diagonal $\sqrt{(j+1)(j+p)}$).
For odd $k$ the monic polynomial has integral zero, is everywhere at least
$-b_k^k$, and is at least $(t/2)^k$ for $t\ge2b_k$. Consequently
$\int t^k\,d\nu\le 2(2b_k)^k\nu(\mathbb R^n)$. Interpolating the even
moments gives factorial growth by Stirling's formula, hence
$\int e^{\epsilon t}\,d\nu<\infty$ for some $\epsilon>0$.

For any $y$, expand $G(x-sy)$ and its Fourier transform
$G(x)e^{-2\pi i s x\cdot y}$ in the real parameter $s$. Corresponding
Taylor coefficients are Fourier transforms of one another. After rotation
averaging, their difference is a Fourier-odd polynomial times $G$, so it
integrates to zero against $\mu$. The exponential moment justifies termwise
integration for every $s$: on bounded $s$-intervals the absolute series
after removing $G$ grow at most as $e^{O(1+|x|)}$. At $s=1$ this gives
\[
 (G*\mu)(y)=\int e^{-2\pi i x\cdot y}\,d\nu(x).
\]
The right side is bounded by $\nu(\mathbb R^n)$. The left side therefore
bounds the mass of every unit ball uniformly, so $\mu$ is tempered.
Taking Fourier transforms gives $G\widehat\mu=G\mu$ by radial symmetry.
Since $G$ is everywhere positive, $\widehat\mu=\mu$.
\end{proof}

\section{Positive spectra for the spinning bootstrap}\label{app:spinning-spectra}
\subsection{Duality and attainment}
The image of a block-radial measure under the energy and spin map gives
its spectrum. A compact Narain theory has discrete primary energies and
integral multiplicities. The spinning bootstrap also allows continuous
energy spectra and arbitrary positive weights.
For constrained sphere packing, Cohn, de Laat, and Salmon prove strong
duality with a positive measure whose Fourier transform dominates a vacuum
atom \cite[Thm.~3.1]{CohnDeLaatSalmon}. Here the measure is Fourier
invariant and its nonzero support has integral spin.

\begin{proof}[Proof of \ResultRef{thm:spinning-duality}]
The alternatives are exclusive because $\int f\,d\mu\ge f(0)>0$ for
a strict test, whereas Fourier invariance gives $\int f\,d\mu=0$.

Enumerate the Gaussian differences $G_{ab}=K_{ab}-\widehat K_{ab}$ for
positive rational $a,b$, where $K_{ab}=e^{-\pi(a\|x\|^2+b\|y\|^2)}$
\cite[\S2.2]{AJCHT}. For the first $m$ differences form the convex set
of vectors $(\int G_i\,d(\delta_0+\nu))_{i=1}^m$, where $\nu$
ranges over finite positive combinations of rotation-orbit probabilities
on $X_g$. If the closure excludes zero for some $m$, a separating linear
functional gives a combination $f$ of the $G_i$ whose integral is
strictly positive throughout this set. Taking $\nu=0$ gives $f(0)>0$.
Allowing arbitrarily large mass on a single orbit gives $f\ge0$ on that
orbit. Averaging $f$ with its block exchange preserves both inequalities.

Otherwise, for every $m$ choose $\mu_m=\delta_0+\nu_m$ whose first $m$
Gaussian differences all have integrals of absolute value at most $1/m$. For each sufficiently small rational $t>0$, $t^{-c}e^{-2\pi g(1/t-t)}\le1/2$, so $G_{tt}\ge K_{tt}/2$ on $X_g$. Once this test is included,
\[
 \int K_{tt}\,d\nu_m\le2(t^{-c}-1+1/m).
\]

The Gaussian estimate bounds mass on compact sets. A subsequence thus
converges vaguely to $\mu=\delta_0+\nu$ with $\nu\ge0$ supported on $X_g$.
The estimate passes to $\nu$ by truncation, and choosing $t\asymp R^{-2}$
gives $\mu(B(0,R))=O(R^{2c})$. For fixed $a,b$, choose $t$ below
$a,b,a^{-1},b^{-1}$. Both Gaussians in $G_{ab}$ then decay faster than
$K_{tt}$, so the estimate gives uniform control of the tails of their
integrals. Hence $\int G_{ab}\,d\mu=0$, first for rational $a,b$ and by
continuity for all real $a,b>0$. Differentiating at $(1,1)$ gives
Fourier invariance on polynomial Gaussians in the two squared radii.
Their span is dense in the block-radial Schwartz space by the Hermite
expansion and rotation averaging. Thus $\widehat\mu=\mu$ on all
Schwartz functions. Averaging with its block exchange preserves the gap.

Finally take $g_i\uparrow U_{\rm spin}(c)$ from below with $g_i\ge g_0>0$.
The dual measures at $g_i$ satisfy the Gaussian estimate at $g_0$ with
zero error. The same compactness and tail argument gives an invariant limit.
The uniform gap $g_0$ isolates its unit atom at zero. Integral spin
is a closed condition, and every compact set of positive energies
below $U_{\rm spin}(c)$ eventually lies below $g_i$. Thus the
nonvacuum part is supported on $X_{U_{\rm spin}(c)}$.
A larger gap would admit a strict test by the definition of $U_{\rm spin}(c)$,
contradicting exclusivity.
\end{proof}

\subsection{A radial spectrum without a modular spin assignment}
\begin{proposition}[Half-integral energies at charge eight]\label{prop:charge-eight-spin-refinement}
A positive tempered charge-eight spectrum with unit vacuum, modular
invariance, support on $\Delta\ge |s|$, integral spins, and energies in $\tfrac12\Z$ has gap at most
one. The lattice $E_8\oplus E_8$, with one copy in each chiral block,
attains equality. In particular the level-four radial measure of Cohn
and Triantafillou with $T=3$ in rank sixteen \cite[\S3]{CohnTriantafillou} admits
no modular assignment of integral spins to its shell masses.
\end{proposition}
\begin{proof}
The charge-eight test of \ResultRef{prop:c6-spinning-bound} is positive
at the vacuum and nonnegative at all integral spins from energy $3/2$
onward. Its pairing vanishes by modular inversion for the two chiral
Gaussian parameters and differentiation, as in \ResultRef{thm:spinning-duality}.
Thus a nonvacuum energy lies below $3/2$, hence at most one by
half-integrality. The chiral $E_8$ roots attain one, while the cited
radial measure starts at $3/2$.
\end{proof}

\subsection{A charge-ten obstruction from lattice cosets}

\begin{proposition}[A charge-ten spectrum of gap $4/3$]\label{prop:spinning-ten-obstruction}
At charge ten the spinning bootstrap admits a spectrum of gap $4/3$ with
integral spins and integer primary multiplicities. No Narain lattice realizes this spectrum. In particular,
$4/3\le U_{\rm spin}(10)<137/80$.
Among positive Fourier-invariant measures constant on each coset of
$K\oplus K$ in $K^*\oplus K^*$, where $K=\sqrt3 D_{10}$, the largest
gap consistent with integral spin and unit vacuum mass is $4/3$.
\end{proposition}
\begin{proof}
Let $O_i$ be the $34$ orbits of signed coordinate permutations on
$A=K^*/K$, and let $X_i$ be the average of the counting measures of
the cosets in $O_i$. For $x_i\in O_i$, Poisson summation gives
\[
 M_{ij}=\sum_{y\in O_j}e^{-2\pi i\langle x_i,y\rangle},\qquad
 \widehat X_i=|A|^{-1/2}\sum_j M_{ij}X_j .
\]
Counting the same character sum over $O_i\times O_j$ in either order
gives $|O_i|M_{ij}=|O_j|M_{ji}$, which accounts for the orbit normalization
in the transform. Since $2\langle D_{10}^*,D_{10}^*\rangle\subseteq\Z$,
the characters are sixth roots of unity, and each negation orbit
contributes an integer. Negation also acts trivially on the $X_i$,
so $M^2=|A|I$ with $|A|=4\cdot3^{10}$.
Thus $\sum_{ij}C_{ij}X_i\otimes X_j$ is Fourier invariant exactly when
$CM=M^tC$. Each coset in an orbit has the same theta series, so
each orbit average $X_i$ has the same energy multiplicities as one
coset. Thus nonnegative integer $C_{ij}$ give integral multiplicities
at each energy and spin.

The computational archive gives a symmetric nonnegative integer
matrix $C$ with $C_{00}=1$ and $CM=M^tC$. Put
$a_i=12\min_{z\in x_i+K}\|z\|^2$. Chiral energies on this coset are
congruent to $a_i/24$ modulo one since $K$ is even and $x_i\in K^*$.
Every occupied position has $a_i\equiv a_j\pmod{24}$, giving integral spin.
Outside $(0,0)$ the least occupied sum $a_i+a_j$ is $32$. The first
positive energy of the vacuum coset is three, so the gap is $32/24=4/3$.
The spin-zero multiplicity there is $501$, while in a Narain lattice
nonzero vectors of the same energy and spin occur in pairs $\{v,-v\}$.
Averaging over the two rotation groups preserves the energy and spin
multiplicities and gives a block-radial measure. Fourier invariance
excludes a strict test at gap $4/3$. For the strict upper bound, apply
the endpoint argument following \ResultRef{thm:spinning-duality} to
the charge-ten test of \ResultRef{prop:c6-spinning-bound}.

For optimality in this family, average over independent signed
permutations and block exchange to obtain a symmetric matrix $C$.
Positive averaging preserves the vacuum and cannot introduce a lower
energy. A larger gap would therefore restrict its support to $(0,0)$ and the positions with
$a_i\equiv a_j\pmod{24}$ and $a_i+a_j>32$. Exact row reduction modulo
$101$ shows that the $72$ matrices $EM-M^tE$, one for each symmetric
matrix unit $E$ on this support, are linearly independent. They are
therefore independent over $\R$, forcing $C=0$ in contradiction to
$C_{00}=1$.
\end{proof}

\addtocontents{toc}{\protect\addvspace{.85\baselineskip}}

\paragraph{Acknowledgments.}
I thank Henry Cohn for posing the question that first drew me to the
spectral gaps of Narain lattices and for his mentorship as I began
this work in 2020.

\section*{Computational resources and use of AI tools}
\addcontentsline{toc}{section}{Computational resources and use of AI tools}
The computational supplement~\cite{MehraGeometryComputations} indexes the witnesses and verification
commands by result. Its source repository is
\href{https://github.com/pihart/extremal-geometry-computations}{pihart/extremal-geometry-computations} on GitHub.
The rank-nine calculation also uses matrices and a report
deposited by G\'eraud-Stewart and Naccache on
\href{https://doi.org/10.5281/zenodo.23979316}{Zenodo}.

\paragraph{Use of AI tools.}
The author developed the mathematical arguments largely independently of AI
assistance. AI tools helped develop, review, and simplify proofs, implement
and check finite computations, locate and check references, and draft and revise the
manuscript.

\begingroup\small
\ExplSyntaxOn
\cs_new_eq:NN \GeometryOriginalUrl \url
\NewDocumentCommand{\GeometryBibUrl}{m}{
  \regex_match:nnTF { \.(pdf|json|gp)\Z } {#1}
    { \href{\detokenize{#1}}{\str_case_e:nnF {\str_lowercase:f{\str_range:nnn{#1}{-3}{-1}}}
      {{pdf}{Full~text}{.gp}{Lattice~data}}{Data~table}} }
    { \GeometryOriginalUrl{#1} }
}
\ExplSyntaxOff
\apptocmd{\thebibliography}{\let\url\GeometryBibUrl}{}{}
\apptocmd{\thebibliography}{\addtolength{\itemsep}{-1pt}}{}{}
\bibliographystyle{plainurl}
\bibliography{references}

\begin{thebibliography}{10}

\bibitem{AJCHdLT}
Nima Afkhami-Jeddi, Henry Cohn, Thomas Hartman, David de~Laat, and Amirhossein
  Tajdini.
\newblock High-dimensional sphere packing and the modular bootstrap.
\newblock {\em Journal of High Energy Physics}, 2020(12):066, 2020.
\newblock \href {https://arxiv.org/abs/2006.02560} {\path{arXiv:2006.02560}},
  \href {https://doi.org/10.1007/JHEP12(2020)066}
  {\path{doi:10.1007/JHEP12(2020)066}}.

\bibitem{AJCHT}
Nima Afkhami-Jeddi, Henry Cohn, Thomas Hartman, and Amirhossein Tajdini.
\newblock Free partition functions and an averaged holographic duality.
\newblock {\em Journal of High Energy Physics}, 2021(1):130, 2021.
\newblock \href {https://arxiv.org/abs/2006.04839} {\path{arXiv:2006.04839}},
  \href {https://doi.org/10.1007/JHEP01(2021)130}
  {\path{doi:10.1007/JHEP01(2021)130}}.

\bibitem{Akrout2002}
H.~Akrout.
\newblock Théorème de {Voronoï} dans les espaces symétriques.
\newblock {\em Canadian Journal of Mathematics}, 54(3):449--467, 2002.
\newblock \href {https://doi.org/10.4153/CJM-2002-015-1}
  {\path{doi:10.4153/CJM-2002-015-1}}.

\bibitem{Allcock2005}
Daniel Allcock.
\newblock Orbits in the {Leech} lattice.
\newblock {\em Experimental Mathematics}, 14(4):491--509, 2005.
\newblock URL:
  \url{https://web.ma.utexas.edu/users/allcock/research/algor.pdf}, \href
  {https://doi.org/10.1080/10586458.2005.10128938}
  {\path{doi:10.1080/10586458.2005.10128938}}.

\bibitem{Angelinos}
Nikolaos Angelinos.
\newblock Code construction and ensemble holography of simply-laced {WZW}
  models at level 1.
\newblock {\em Journal of High Energy Physics}, 2025(6):2, 2025.
\newblock Version cited for numbered references: arXiv:2503.04055v2, Section
  3.1.
\newblock URL: \url{https://arxiv.org/abs/2503.04055v2}, \href
  {https://doi.org/10.1007/JHEP06(2025)002}
  {\path{doi:10.1007/JHEP06(2025)002}}.

\bibitem{AtlasM24Rep}
{ATLAS of Finite Group Representations}.
\newblock {M24}: Permutation representation on 24 points.
\newblock Version 3, representation M24G1-p24B0, table ``On conjugacy
  classes''; consulted 20 November 2026.
\newblock URL:
  \url{https://brauer.maths.qmul.ac.uk/Atlas/v3/permrep/M24G1-p24B0}.

\bibitem{BachocDesigns2005}
Christine Bachoc.
\newblock Designs, groups and lattices.
\newblock {\em Journal de Th\'eorie des Nombres de Bordeaux}, 17:25--44, 2005.
\newblock \href {https://doi.org/10.5802/jtnb.474}
  {\path{doi:10.5802/jtnb.474}}.

\bibitem{BaeLeeSong2017}
Jin-Beom Bae, Sungjay Lee, and Jaewon Song.
\newblock Modular constraints on conformal field theories with currents.
\newblock {\em Journal of High Energy Physics}, 2017(12):45, 2017.
\newblock \href {https://doi.org/10.1007/JHEP12(2017)045}
  {\path{doi:10.1007/JHEP12(2017)045}}.

\bibitem{BangertKatz2004}
Victor Bangert and Mikhail Katz.
\newblock An optimal {Loewner}-type systolic inequality and harmonic one-forms
  of constant norm.
\newblock {\em Communications in Analysis and Geometry}, 12(3):703--732, 2004.
\newblock URL:
  \url{https://www.intlpress.com/site/pub/files/_fulltext/journals/cag/2004/0012/0003/CAG-2004-0012-0003-a008.pdf}.

\bibitem{BasuSurvey}
Saugata Basu.
\newblock Algorithms in real algebraic geometry: A survey.
\newblock In {\em Real Algebraic Geometry}, volume~51 of {\em Panoramas et
  Synth\`eses}, pages 107--153. Soci\'et\'e Math\'ematique de France, 2017.
\newblock \href {https://arxiv.org/abs/1409.1534} {\path{arXiv:1409.1534}}.

\bibitem{Bavard}
Christophe Bavard.
\newblock Th\'eorie de {Vorono\"i} g\'eom\'etrique. {P}ropri\'et\'es de
  finitude pour les familles de r\'eseaux et analogues.
\newblock {\em Bulletin de la Soci\'et\'e Math\'ematique de France},
  133(2):205--257, 2005.
\newblock \href {https://doi.org/10.24033/bsmf.2485}
  {\path{doi:10.24033/bsmf.2485}}.

\bibitem{Bavard2007}
Christophe Bavard.
\newblock Invariant d'{Hermite} isotrope et densit{\'e} des r{\'e}seaux
  orthogonaux lorentziens.
\newblock {\em Commentarii Mathematici Helvetici}, 82:39--60, 2007.
\newblock URL: \url{https://ems.press/content/serial-article-files/43115}.

\bibitem{BavardIsodual}
Christophe Bavard.
\newblock Isodualit{\'e} des r{\'e}seaux euclidiens en petite dimension, 2014.
\newblock arXiv:1411.2142.
\newblock URL: \url{https://arxiv.org/abs/1411.2142}.

\bibitem{BenjaminChang2022}
Nathan Benjamin and Cyuan-Han Chang.
\newblock Scalar modular bootstrap and zeros of the {Riemann} zeta function.
\newblock {\em Journal of High Energy Physics}, 2022(11):143, 2022.
\newblock \href {https://doi.org/10.1007/JHEP11(2022)143}
  {\path{doi:10.1007/JHEP11(2022)143}}.

\bibitem{BCFMP2021}
Nathan Benjamin, Scott Collier, A.~Liam Fitzpatrick, Alexander Maloney, and
  Eric Perlmutter.
\newblock Harmonic analysis of 2d {CFT} partition functions.
\newblock {\em Journal of High Energy Physics}, 2021(9):174, 2021.
\newblock \href {https://doi.org/10.1007/JHEP09(2021)174}
  {\path{doi:10.1007/JHEP09(2021)174}}.

\bibitem{BergeMartinet1995}
Anne-Marie Berg{\'e} and Jacques Martinet.
\newblock Densit{\'e} dans des familles de r{\'e}seaux. application aux
  r{\'e}seaux isoduaux.
\newblock {\em L'Enseignement Math{\'e}matique}, 41:335--365, 1995.
\newblock \href {https://doi.org/10.5169/seals-61830}
  {\path{doi:10.5169/seals-61830}}.

\bibitem{Blichfeldt1929}
H.~F. Blichfeldt.
\newblock The minimum value of quadratic forms, and the closest packing of
  spheres.
\newblock {\em Mathematische Annalen}, 101:605--608, 1929.
\newblock \href {https://doi.org/10.1007/BF01454863}
  {\path{doi:10.1007/BF01454863}}.

\bibitem{BorcherdsOdd24}
Richard~E. Borcherds.
\newblock The 24-dimensional odd unimodular lattices.
\newblock In {\em Sphere Packings, Lattices and Groups}, chapter~17. Springer,
  3rd edition, 1999.
\newblock URL: \url{https://math.berkeley.edu/~reb/papers/splag/splag.pdf}.

\bibitem{ChenAntipode}
Ruitao Chen, Jiachen Hu, Binghui Li, Liwei Wang, and Tianyi Wu.
\newblock New sphere packings from the antipode construction, 2025.
\newblock arXiv:2505.02394.
\newblock URL: \url{https://arxiv.org/abs/2505.02394}.

\bibitem{ChuJung}
Hyeongjoe Chu and Yuchan Jung.
\newblock Maximizing the spectral gap for free bosonic {CFTs}, 2026.
\newblock arXiv:2610.22633v1.
\newblock URL: \url{https://arxiv.org/html/2610.22633v1}.

\bibitem{CohnDeLaatSalmon}
Henry Cohn, David de~Laat, and Andrew Salmon.
\newblock Three-point bounds for sphere packing, 2022.
\newblock \href {https://arxiv.org/abs/2206.15373} {\path{arXiv:2206.15373}}.

\bibitem{CohnElkies2003}
Henry Cohn and Noam Elkies.
\newblock New upper bounds on sphere packings {I}.
\newblock {\em Annals of Mathematics}, 157(2):689--714, 2003.
\newblock \href {https://doi.org/10.4007/annals.2003.157.689}
  {\path{doi:10.4007/annals.2003.157.689}}.

\bibitem{CohnKumarLeech}
Henry Cohn and Abhinav Kumar.
\newblock Optimality and uniqueness of the {Leech} lattice among lattices.
\newblock {\em Annals of Mathematics}, 170(3):1003--1050, 2009.
\newblock \href {https://doi.org/10.4007/annals.2009.170.1003}
  {\path{doi:10.4007/annals.2009.170.1003}}.

\bibitem{CKMRV}
Henry Cohn, Abhinav Kumar, Stephen~D. Miller, Danylo Radchenko, and Maryna
  Viazovska.
\newblock The sphere packing problem in dimension 24.
\newblock {\em Annals of Mathematics}, 185(3):1017--1033, 2017.
\newblock \href {https://doi.org/10.4007/annals.2017.185.3.8}
  {\path{doi:10.4007/annals.2017.185.3.8}}.

\bibitem{CohnKumarSchuermann2009}
Henry Cohn, Abhinav Kumar, and Achill Sch{\"u}rmann.
\newblock Ground states and formal duality relations in the {Gaussian} core
  model.
\newblock {\em Physical Review E}, 80:061116, 2009.
\newblock \href {https://doi.org/10.1103/PhysRevE.80.061116}
  {\path{doi:10.1103/PhysRevE.80.061116}}.

\bibitem{CohnTriantafillouData}
Henry Cohn and Nicholas Triantafillou.
\newblock Data for \emph{Dual linear programming bounds for sphere packing via
  modular forms}.
\newblock DSpace@MIT, 2021.
\newblock URL:
  \url{https://dspace.mit.edu/entities/product/7bade0f5-dcae-44bd-9364-7502724bed00}.

\bibitem{CohnTriantafillou}
Henry Cohn and Nicholas Triantafillou.
\newblock Dual linear programming bounds for sphere packing via modular forms.
\newblock {\em Mathematics of Computation}, 91(333):491--508, 2022.
\newblock \href {https://doi.org/10.1090/mcom/3662}
  {\path{doi:10.1090/mcom/3662}}.

\bibitem{CollierLinYin2018}
Scott Collier, Ying-Hsuan Lin, and Xi~Yin.
\newblock Modular bootstrap revisited.
\newblock {\em Journal of High Energy Physics}, 2018(9):61, 2018.
\newblock \href {https://doi.org/10.1007/JHEP09(2018)061}
  {\path{doi:10.1007/JHEP09(2018)061}}.

\bibitem{CollierMaloney}
Scott Collier and Alexander Maloney.
\newblock Wormholes and spectral statistics in the {Narain} ensemble.
\newblock {\em Journal of High Energy Physics}, 2022(3):004, 2022.
\newblock URL: \url{https://arxiv.org/abs/2106.12760}, \href
  {https://doi.org/10.1007/JHEP03(2022)004}
  {\path{doi:10.1007/JHEP03(2022)004}}.

\bibitem{ConwaySloaneLaminated}
J.~H. Conway and N.~J.~A. Sloane.
\newblock Laminated lattices.
\newblock {\em Annals of Mathematics}, 116:593--620, 1982.
\newblock \href {https://doi.org/10.2307/2007025} {\path{doi:10.2307/2007025}}.

\bibitem{ConwaySloaneIsodual1994}
J.~H. Conway and N.~J.~A. Sloane.
\newblock On lattices equivalent to their duals.
\newblock {\em Journal of Number Theory}, 48:373--382, 1994.

\bibitem{ConwaySloaneAntipode}
J.~H. Conway and N.~J.~A. Sloane.
\newblock The antipode construction for sphere packings.
\newblock {\em Inventiones Mathematicae}, 123:309--313, 1996.
\newblock \href {https://doi.org/10.1007/BF01232378}
  {\path{doi:10.1007/BF01232378}}.

\bibitem{CostelloHsia}
Patrick~J. Costello and John~S. Hsia.
\newblock Even unimodular 12-dimensional quadratic forms over {$\mathbb
  Q(\sqrt5)$}.
\newblock {\em Advances in Mathematics}, 64:241--278, 1987.
\newblock \href {https://doi.org/10.1016/0001-8708(87)90009-0}
  {\path{doi:10.1016/0001-8708(87)90009-0}}.

\bibitem{Coulangeon}
Renaud Coulangeon.
\newblock R\'eseaux $k$-extr\^emes.
\newblock {\em Proceedings of the London Mathematical Society}, 73(3):555--574,
  1996.
\newblock \href {https://doi.org/10.1112/plms/s3-73.3.555}
  {\path{doi:10.1112/plms/s3-73.3.555}}.

\bibitem{Coulangeon1997}
Renaud Coulangeon.
\newblock Minimal vectors in the second exterior power of a lattice.
\newblock {\em Journal of Algebra}, 194:467--476, 1997.
\newblock \href {https://doi.org/10.1006/jabr.1997.7039}
  {\path{doi:10.1006/jabr.1997.7039}}.

\bibitem{DutourSchurmannVallentin}
Mathieu Dutour~Sikiri{\'c}, Achill Sch\"urmann, and Frank Vallentin.
\newblock Inhomogeneous extreme forms.
\newblock {\em Annales de l'Institut Fourier}, 62(6):2227--2255, 2012.
\newblock URL: \url{https://www.numdam.org/article/AIF_2012__62_6_2227_0.pdf}.

\bibitem{DutourSikiricVanWoerden2025}
Mathieu Dutour~Sikiri{\'c} and Wessel van Woerden.
\newblock The lattice packing problem in dimension 9 by {Voronoi}'s algorithm,
  2025.
\newblock Version 2, February 2026.
\newblock \href {https://arxiv.org/abs/2508.20719} {\path{arXiv:2508.20719}},
  \href {https://doi.org/10.48550/arXiv.2508.20719}
  {\path{doi:10.48550/arXiv.2508.20719}}.

\bibitem{DymarskyKalloorFakeZ}
Anatoly Dymarsky and Rohit~R. Kalloor.
\newblock Fake {$Z$}.
\newblock {\em Journal of High Energy Physics}, 2023(6):043, 2023.
\newblock \href {https://doi.org/10.1007/JHEP06(2023)043}
  {\path{doi:10.1007/JHEP06(2023)043}}.

\bibitem{DymarskyShapere}
Anatoly Dymarsky and Alfred Shapere.
\newblock Quantum stabilizer codes, lattices, and {CFTs}.
\newblock {\em Journal of High Energy Physics}, 2021(3):160, 2021.
\newblock Version cited for numbered references: arXiv:2009.01244v1 (2020).
\newblock URL: \url{https://arxiv.org/abs/2009.01244v1}, \href
  {https://doi.org/10.1007/JHEP03(2021)160}
  {\path{doi:10.1007/JHEP03(2021)160}}.

\bibitem{DymarskySharon}
Anatoly Dymarsky and Adar Sharon.
\newblock Non-rational {Narain CFTs} from codes over {$F_4$}.
\newblock {\em Journal of High Energy Physics}, 11:016, 2021.
\newblock \href {https://arxiv.org/abs/2107.02816} {\path{arXiv:2107.02816}},
  \href {https://doi.org/10.1007/JHEP11(2021)016}
  {\path{doi:10.1007/JHEP11(2021)016}}.

\bibitem{GeraudStewartNaccacheRankEleven}
R\'emi G\'eraud-Stewart and David Naccache.
\newblock A focus on {Hermite} constant 11.
\newblock Cryptology ePrint Archive, Paper 2026/2826, 2026.
\newblock URL: \url{https://eprint.iacr.org/2026/2826}.

\bibitem{GeraudStewartNaccache2026}
R{\'e}mi G{\'e}raud-Stewart and David Naccache.
\newblock The {Hermite} constants in dimensions 10, 11 and 12.
\newblock Open Cryptology, paper 2026/2825, 2026.
\newblock URL: \url{https://opencryptology.org/2026/2825.pdf}.

\bibitem{HartmanMazacRastelli}
Thomas Hartman, Dalimil Maz{\'a}{\v c}, and Leonardo Rastelli.
\newblock Sphere packing and quantum gravity.
\newblock {\em Journal of High Energy Physics}, 2019(12):048, 2019.
\newblock \href {https://arxiv.org/abs/1905.01319} {\path{arXiv:1905.01319}},
  \href {https://doi.org/10.1007/JHEP12(2019)048}
  {\path{doi:10.1007/JHEP12(2019)048}}.

\bibitem{IvanyosLelkesRonyai}
G{\'a}bor Ivanyos, {\'A}d{\'a}m~D. Lelkes, and Lajos R{\'o}nyai.
\newblock Improved algorithms for splitting full matrix algebras.
\newblock {\em JP Journal of Algebra, Number Theory and Applications},
  28(2):141--156, 2013.
\newblock \href {https://arxiv.org/abs/1211.1356} {\path{arXiv:1211.1356}}.

\bibitem{KimLinearVolume}
Seungki Kim.
\newblock Random lattice vectors in a set of size {$O(n)$}.
\newblock {\em International Mathematics Research Notices}, (5):1385--1416,
  2020.
\newblock \href {https://doi.org/10.1093/imrn/rny060}
  {\path{doi:10.1093/imrn/rny060}}.

\bibitem{KlartagPoissonLattices}
Boaz Klartag.
\newblock {Poisson} approximation of random lattices, 2026.
\newblock arXiv:2605.10479.
\newblock URL: \url{https://arxiv.org/abs/2605.10479}.

\bibitem{KravatskiyPackingBounds}
A.~Kravatskiy.
\newblock Sphere-packing density bounds and constructions, 2026.
\newblock Lattice upper bounds in dimensions 9--48, November 30 snapshot.
\newblock URL:
  \url{https://github.com/alexlegeartis/SpherePackings/blob/46bd543f0408f61d613f1ddb76ca729c1910b1ad/LATTICE_UPPER_BOUNDS_9_48.json}.

\bibitem{Kubischta37}
Eric Kubischta.
\newblock An extremal unimodular lattice of rank 37, 2026.
\newblock arXiv:2611.07138.
\newblock URL: \url{https://arxiv.org/abs/2611.07138}.

\bibitem{LLL1982}
A.~K. Lenstra, H.~W. Lenstra, Jr., and L.~Lov{\'a}sz.
\newblock Factoring polynomials with rational coefficients.
\newblock {\em Mathematische Annalen}, 261:515--534, 1982.
\newblock \href {https://doi.org/10.1007/BF01457454}
  {\path{doi:10.1007/BF01457454}}.

\bibitem{MaloneyWittenNarainAverage}
Alexander Maloney and Edward Witten.
\newblock Averaging over {Narain} moduli space.
\newblock {\em Journal of High Energy Physics}, 2020(10):187, 2020.
\newblock \href {https://doi.org/10.1007/JHEP10(2020)187}
  {\path{doi:10.1007/JHEP10(2020)187}}.

\bibitem{MartinetModTwo}
Jacques Martinet.
\newblock Reduction modulo 2 and 3 of euclidean lattices.
\newblock {\em Journal of Algebra}, 251:864--887, 2002.
\newblock URL:
  \url{https://www.sciencedirect.com/science/article/pii/S0021869301990180}.

\bibitem{MartinetPerfect}
Jacques Martinet.
\newblock {\em Perfect Lattices in Euclidean Spaces}.
\newblock Springer, 2003.
\newblock \href {https://doi.org/10.1007/978-3-662-05167-2}
  {\path{doi:10.1007/978-3-662-05167-2}}.

\bibitem{MartinetProblems}
Jacques Martinet.
\newblock Some problems in the theory of euclidean lattices.
\newblock Author's online notes, 2015.
\newblock URL: \url{https://jamartin.perso.math.cnrs.fr/problat.pdf}.

\bibitem{MartinetLeechSections}
Jacques Martinet.
\newblock Some lattices contained in the {Leech} lattice, 2023.
\newblock Lattice tables, Part 3, August 19, 2023.
\newblock URL: \url{https://jamartin.perso.math.cnrs.fr/Lattices/Lambda.gp}.

\bibitem{MartinetComplements}
Jacques Martinet.
\newblock Complements to {Perfect Lattices in Euclidean Spaces}, 2025.
\newblock August 30, 2025 update.
\newblock URL:
  \url{https://jamartin.perso.math.cnrs.fr/Publications/complements.pdf}.

\bibitem{MehraGeometryComputations}
Avi Mehra.
\newblock Computational supplement to {Extremal Geometry of Narain Lattices}.
\newblock Zenodo, 2026.
\newblock \href {https://doi.org/10.5281/zenodo.24727515}
  {\path{doi:10.5281/zenodo.24727515}}.

\bibitem{RankFourMinimumPlanes}
Avi Mehra.
\newblock Local maxima of the rank-two {Rankin} invariant in dimension four,
  2026.
\newblock \href {https://arxiv.org/abs/2611.38482v1}
  {\path{arXiv:2611.38482v1}}.

\bibitem{NarainSpectraStructures}
Avi Mehra.
\newblock Spectra and compatible structures of {Narain} lattices.
\newblock Unpublished manuscript, 2026.

\bibitem{Original2020}
Avi Mehra, Andrew Weinfeld, and Anca Badiu.
\newblock {Narain Lattices and Sphere Packings}.
\newblock Unpublished manuscript dated July 23, 2020.

\bibitem{MondalBezout}
Pinaki Mondal.
\newblock {\em How Many Zeroes? Counting Solutions of Systems of Polynomials
  via Toric Geometry at Infinity}.
\newblock Springer, 2021.
\newblock \href {https://doi.org/10.1007/978-3-030-75174-6}
  {\path{doi:10.1007/978-3-030-75174-6}}.

\bibitem{NebeVenkovDesigns}
Gabriele Nebe.
\newblock {Boris Venkov}'s theory of lattices and spherical designs.
\newblock In {\em Diophantine Methods, Lattices, and Arithmetic Theory of
  Quadratic Forms}, volume 587 of {\em Contemporary Mathematics}, pages 1--19.
  American Mathematical Society, 2013.
\newblock \href {https://doi.org/10.1090/conm/587/11672}
  {\path{doi:10.1090/conm/587/11672}}.

\bibitem{NebeGolden}
Gabriele Nebe.
\newblock Golden lattices.
\newblock In {\em Diophantine Methods, Lattices, and Arithmetic Theory of
  Quadratic Forms}, volume 587 of {\em Contemporary Mathematics}, pages
  157--165. American Mathematical Society, 2013.
\newblock \href {https://doi.org/10.1090/conm/587/11676}
  {\path{doi:10.1090/conm/587/11676}}.

\bibitem{NebeRankFortyEight}
Gabriele Nebe.
\newblock On automorphisms of extremal even unimodular lattices.
\newblock {\em International Journal of Number Theory}, 9:1933--1959, 2013.
\newblock \href {https://arxiv.org/abs/1212.0865} {\path{arXiv:1212.0865}},
  \href {https://doi.org/10.1142/S179304211350067X}
  {\path{doi:10.1142/S179304211350067X}}.

\bibitem{NebeSloane}
Gabriele Nebe and N.~J.~A. Sloane.
\newblock A catalogue of lattices.
\newblock See the tables of modular and unimodular lattices and the individual
  lattice entries.
\newblock URL: \url{https://www.math.rwth-aachen.de/~Gabriele.Nebe/LATTICES/}.

\bibitem{NebeVenkovLongShadow}
Gabriele Nebe and Boris Venkov.
\newblock Unimodular lattices with long shadow.
\newblock {\em Journal of Number Theory}, 99:307--317, 2003.
\newblock URL:
  \url{https://www.sciencedirect.com/science/article/pii/S0022314X02000793}.

\bibitem{NebeVenkov14}
Gabriele Nebe and Boris Venkov.
\newblock Low dimensional strongly perfect lattices. {III}: Dual strongly
  perfect lattices of dimension 14.
\newblock {\em International Journal of Number Theory}, 6(2):387--409, 2010.
\newblock Author manuscript:
  \url{https://www.math.rwth-aachen.de/~Gabriele.Nebe/papers/stperfdim14.pdf}.
\newblock URL: \url{https://arxiv.org/abs/0809.0593}, \href
  {https://arxiv.org/abs/0809.0593} {\path{arXiv:0809.0593}}.

\bibitem{NikulinDiscriminant}
V.~V. Nikulin.
\newblock Integral symmetric bilinear forms and some of their applications.
\newblock {\em Mathematics of the USSR-Izvestiya}, 14(1):103--167, 1980.
\newblock URL: \url{https://www.mathnet.ru/eng/im1677}.

\bibitem{Okada2025}
Masaki Okada.
\newblock On the symmetry of odd {Leech} lattice {CFT}.
\newblock {\em Journal of High Energy Physics}, 06:208, 2025.
\newblock \href {https://doi.org/10.1007/JHEP06(2025)208}
  {\path{doi:10.1007/JHEP06(2025)208}}.

\bibitem{PetersSterk}
Chris Peters and Hans Sterk.
\newblock Symmetric and quadratic forms, with applications to coding theory,
  algebraic geometry and topology, 2024.
\newblock June 2024 version.
\newblock URL:
  \url{https://www-fourier.univ-grenoble-alpes.fr/~peters/Books/QuadraticForms/QuadForms.pdf}.

\bibitem{PoorYuen2006}
Cris Poor and David~S. Yuen.
\newblock The {Berg\'e--Martinet} constant and slopes of {Siegel} cusp forms.
\newblock {\em Bulletin of the London Mathematical Society}, 38(6):913--924,
  2006.
\newblock \href {https://doi.org/10.1112/S0024609306019138}
  {\path{doi:10.1112/S0024609306019138}}.

\bibitem{RainsSloane}
E.~M. Rains and N.~J.~A. Sloane.
\newblock The shadow theory of modular and unimodular lattices.
\newblock {\em Journal of Number Theory}, 73:359--389, 1998.
\newblock URL: \url{https://neilsloane.com/doc/Me231.pdf}.

\bibitem{Rankin}
R.~A. Rankin.
\newblock On positive definite quadratic forms.
\newblock {\em Journal of the London Mathematical Society}, 28:309--314, 1953.
\newblock \href {https://doi.org/10.1112/jlms/s1-28.3.309}
  {\path{doi:10.1112/jlms/s1-28.3.309}}.

\bibitem{RasalaDegrees}
Richard Rasala.
\newblock On the minimal degrees of characters of {$S_n$}.
\newblock {\em Journal of Algebra}, 45:132--181, 1977.
\newblock \href {https://doi.org/10.1016/0021-8693(77)90366-0}
  {\path{doi:10.1016/0021-8693(77)90366-0}}.

\bibitem{RienerExtremeEight}
Cordian Riener.
\newblock On extreme forms in dimension 8.
\newblock {\em Journal de Th\'eorie des Nombres de Bordeaux}, 18(3):677--682,
  2006.
\newblock URL: \url{https://www.numdam.org/item/JTNB_2006__18_3_677_0/}.

\bibitem{SawataniWatanabeOkuda2010}
Kazuomi Sawatani, Takao Watanabe, and Kenji Okuda.
\newblock A note on the {Hermite--Rankin} constant.
\newblock {\em Journal de Th\'eorie des Nombres de Bordeaux}, 22(1):209--217,
  2010.
\newblock URL: \url{https://www.numdam.org/article/JTNB_2010__22_1_209_0.pdf}.

\bibitem{SchulzePillotQuadraticNotes}
Rainer Schulze-Pillot.
\newblock Lecture notes on quadratic forms and their arithmetic, 2021.
\newblock URL: \url{https://arxiv.org/abs/2008.12847}.

\bibitem{SiegelMean1945}
Carl~Ludwig Siegel.
\newblock A mean value theorem in geometry of numbers.
\newblock {\em Annals of Mathematics}, 46:340--347, 1945.
\newblock \href {https://doi.org/10.2307/1969027} {\path{doi:10.2307/1969027}}.

\bibitem{SodergrenPoissonLengths}
Anders S{\"o}dergren.
\newblock On the {Poisson} distribution of lengths of lattice vectors in a
  random lattice.
\newblock {\em Mathematische Zeitschrift}, 269:945--954, 2011.
\newblock URL: \url{https://arxiv.org/abs/1001.3623}.

\bibitem{Viazovska}
Maryna~S. Viazovska.
\newblock The sphere packing problem in dimension 8.
\newblock {\em Annals of Mathematics}, 185(3):991--1015, 2017.
\newblock \href {https://doi.org/10.4007/annals.2017.185.3.7}
  {\path{doi:10.4007/annals.2017.185.3.7}}.

\bibitem{Welch1974}
Lloyd~R. Welch.
\newblock Lower bounds on the maximum cross correlation of signals.
\newblock {\em IEEE Transactions on Information Theory}, 20(3):397--399, 1974.
\newblock \href {https://doi.org/10.1109/TIT.1974.1055219}
  {\path{doi:10.1109/TIT.1974.1055219}}.

\bibitem{Zubrilina2026}
Nina Zubrilina.
\newblock Improved lattice-packing bounds in small dimensions, 2026.
\newblock \href {https://arxiv.org/abs/2610.35830} {\path{arXiv:2610.35830}},
  \href {https://doi.org/10.48550/arXiv.2610.35830}
  {\path{doi:10.48550/arXiv.2610.35830}}.

\end{thebibliography}
\endgroup
\end{document}